\documentclass{amsart}
\usepackage[a4paper,margin=24mm]{geometry}
\usepackage{graphicx}
\graphicspath{{figures/}{./}}
\usepackage{amssymb}
\usepackage{amsmath}
\usepackage{amsthm}
\usepackage{array,longtable}
\usepackage{enumerate}
\usepackage{lmodern}
\usepackage{xcolor}
\usepackage{upgreek}
\usepackage[hidelinks]{hyperref}
\hypersetup{pdfauthor={Wojciech Domitrz and Michal Zwierzynski},pdftitle={Reconstruction of Two-Dimensional Indefinite Improper Affine Spheres from Singular Curves}}
\makeatletter
\g@addto@macro\@setauthors{\par\vspace{4pt}\begin{center}\footnotesize Faculty of Mathematics and Information Science\\Warsaw University of Technology\\ul. Koszykowa 75, 00-662 Warsaw, Poland\end{center}}
\makeatother

\newtheorem{thm}{Theorem}[section]
\newtheorem{cor}[thm]{Corollary}

\newtheorem{lem}[thm]{Lemma}
\newtheorem{prop}[thm]{Proposition}
\theoremstyle{definition}
\newtheorem{defn}[thm]{Definition}
\newtheorem{rem}[thm]{Remark}

\newcommand{\doi}[1]{\href{https://doi.org/#1}{\nolinkurl{doi:#1}}}

\numberwithin{equation}{section}
\numberwithin{table}{section}

\newcommand{\Real}{\mathbb R}

\newcommand{\sgn}{\operatorname{sgn}}
\newcommand{\dd}{\mathrm{d}}

\newcommand{\rank}{\mathrm{rank}}

\newcommand{\OO}{\mathcal O}
\newcommand{\W}{\mathcal W}
\newcommand{\Ram}{\mathcal R}
\newcommand{\Jac}{\mathcal J}
\newcommand{\Ut}{\widetilde U}
\newcommand{\Vt}{\widetilde V}
\newcommand{\ord}{\operatorname{ord}}
\newcommand{\acell}[1]{$\begin{aligned}[t]#1\end{aligned}$}

\begin{document}

\title[Indefinite Improper Affine Spheres]{Reconstruction of Two-Dimensional Indefinite Improper Affine Spheres from Singular Curves}
\author[Wojciech Domitrz, Micha\l{} Zwierzy\'nski]{Wojciech Domitrz$^{\bigstar}$, Micha\l{} Zwierzy\'nski}
\thanks{Wojciech Domitrz: \href{mailto:Wojciech.Domitrz@pw.edu.pl}{\nolinkurl{Wojciech.Domitrz@pw.edu.pl}}. ORCID: \href{https://orcid.org/0000-0003-3979-7101}{0000-0003-3979-7101}.}

\thanks{Micha\l{} Zwierzy\'nski: \href{mailto:Michal.Zwierzynski@pw.edu.pl}{\nolinkurl{Michal.Zwierzynski@pw.edu.pl}}. ORCID: \href{https://orcid.org/0000-0002-9627-1563}{0000-0002-9627-1563}.}
\thanks{$^{\bigstar}$ Corresponding author}

\begin{abstract}
We study the~geometry and singularities of two-dimensional indefinite improper affine spheres through their center-chord representation by pairs of planar curves. We characterize $(2,3)$ and $(2,5)$ cuspidal edges, swallowtails, Shcherbak singularities, and pseudo~$D_4^+$ singularities in terms of the~generators. For generic admissible singular curves, the~reconstructed map has a~dense regular locus and every singularity belongs to this list. We establish a~smooth normal form for the~pseudo~$D_4^+$ singularity and derive reconstruction formulas for singular curves, allowing isolated zeros of finite order in the~denominator. We also give compatibility conditions for reconstructing a~surface from two singular curves. We distinguish uniqueness for a~fixed parametrized singular diagonal from the~possible nonuniqueness of a~surface containing the~same singular image.
\end{abstract}

\maketitle
\raggedbottom

\setcounter{tocdepth}{1}

\tableofcontents

\section{Introduction}\label{sec:introduction}

\noindent Improper affine spheres are surfaces whose affine Blaschke normal vectors are parallel. In the~indefinite case, after normalizing the~affine normal to $e_3=(0,0,1)$, their regular parts are locally graphs of solutions of the~Monge--Amp\`ere equation
\begin{align*}
\partial_{xx}F \, \partial_{yy}F -(\partial_{xy}F) ^2&=-1.
\end{align*}
We study singular indefinite improper affine spheres and their reconstruction from prescribed singular curves. Our aim is to describe the~singularities that arise in this reconstruction and to determine how their geometry is encoded by the~prescribed data.

Monge--Amp\`ere equations arise in prescribed-curvature problems, optimal transportation and semigeostrophic models in meteorology~\cite{DePhilippisFigalli}. These applications mainly concern convex solutions in the~elliptic case. The~equation considered here is hyperbolic. A~direct connection with computer vision is provided by area distances of convex plane curves, whose graphs give definite and indefinite improper affine spheres~\cite{CraizerAreaDistance}.

Ishikawa and Machida classified the~generic singularities of geometric solutions with immersive Legendrian lifts, obtaining cuspidal edges and swallowtails~\cite[Theorem~1.1]{IshikawaMachida}. Craizer, Teixeira and da~Silva represented singular indefinite improper affine spheres by pairs of planar curves and related their singular sets to the~area evolute~\cite{MarcosIAS}, known here as the~Wigner caustic. The~center-chord construction was extended to arbitrary even dimensions in~\cite{CDR1}, and canonical singular improper affine spheres associated with a~given Lagrangian submanifold were studied in~\cite{CDR2}.

A~classical starting point is the~affine Bj\"orling problem, which asks for an~indefinite improper affine sphere containing a~prescribed curve $\alpha$, with prescribed affine conormal $U$ along it. A~pair of real analytic curves $\alpha,U\colon I\to\mathbb{R}^3$ is admissible for a~fixed nonzero vector $\xi$ if
\begin{align*}
\langle\alpha',U\rangle=0,
\qquad
\langle\xi,U\rangle=1.
\end{align*}
Set
\begin{align*}
\lambda&=\langle\alpha'',U\rangle=-\langle\alpha',U'\rangle.
\end{align*}
Mil\'an studied this problem in~\cite{MilanAdv} and established a~formulation allowing singularities in~\cite{MilanSing}. Specifically, if $\lambda$ is not identically zero, an~admissible analytic pair determines a~unique indefinite improper affine map with affine normal $\xi$ and affine conormal $U$ along $\alpha$. Parameters with $\lambda=0$ map to singular points of this solution~\cite[Theorem~3.1]{MilanSing}.

Here and in the~next theorem, uniqueness refers to the~local analytic solution in Mil\'an's split-complex coordinates with the~given parametrization along the~real axis.

A~related problem consists in prescribing $\alpha$ as a~singular curve of the~map. To recall two results of Mil\'an~concerning this problem, write
\begin{align*}
\Delta_\alpha(t)=\det\bigl(\alpha'(t),\alpha''(t),e_3\bigr)\quad\text{and}\quad
\tau_\alpha(t)=\det\bigl(\alpha'(t),\alpha''(t),\alpha'''(t)\bigr).
\end{align*}
The~following theorem combines Mil\'an's criteria for the~occurrence of cuspidal edges and swallowtails~\cite[Theorems~3.2 and~3.4]{MilanSing}.

\begin{thm}\label{thm:MilanIntro}
Let $\alpha\colon I\to\mathbb{R}^3$ be a~real analytic curve.
\begin{enumerate}[(i)]
\item If
\begin{align*}
\Delta_\alpha(t)\neq0,
\qquad
\tau_\alpha(t)^2\neq\Delta_\alpha(t)^4
\end{align*}
for every $t\in I$, then there exists a~unique indefinite improper affine map with affine normal $e_3$ containing $\alpha$ as a~singular curve, and this map has a~$(2,3)$ cuspidal edge along $\alpha$.

\item Suppose that $0\in I$, the~same inequalities hold on $I\setminus\{0\}$, and the~orders of vanishing at $0$ of
\begin{align*}
\alpha',
\qquad
\alpha'\times\alpha'',
\qquad
\Delta_\alpha,
\qquad
\tau_\alpha
\end{align*}
are $1$, $2$, $2$, and $3$, respectively. Then there exists a~unique indefinite improper affine map with affine normal $e_3$ containing $\alpha$ as a~singular curve, and this map has a~swallowtail at the~point corresponding to $\alpha(0)$.
\end{enumerate}
\end{thm}

\begin{figure}
    \centering
    \includegraphics[width=0.75\linewidth]{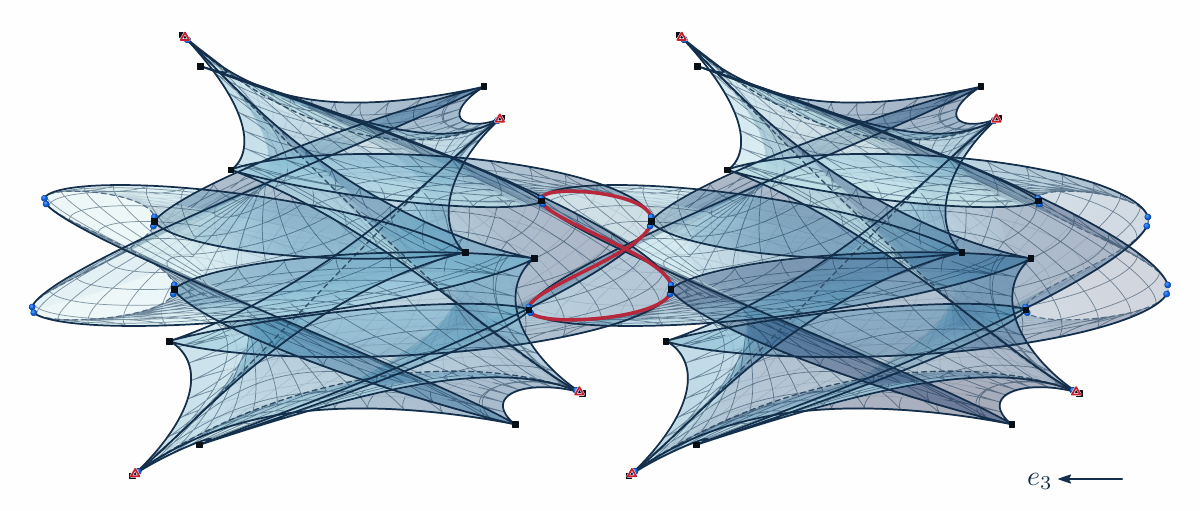}
\caption{Mil\'an's surface and the~image of its singular set over the~displayed parameter domain. The~thick solid curve is the~given singular curve $\alpha$. The~other solid curves mark $(2,5)$ cuspidal edges. Dots mark Shcherbak points, squares mark pseudo~$D_4^+$ points, and triangles mark swallowtails}
    \label{fig:MilanOverview}
\end{figure}

The~nondegeneracy assumption in Theorem~\ref{thm:MilanIntro}\textup{(i)} excludes parameters at which
\begin{align*}
\tau_\alpha^2&=\Delta_\alpha^4
\neq 0.
\end{align*}
For generic admissible data, each such parameter gives a~Shcherbak singularity on the~prescribed diagonal. At such a~parameter one generator has an~ordinary cusp. Pairing it with a~regular point of the~other generator whose tangent is not parallel to the~limiting tangent gives a~$(2,5)$ cuspidal edge. Two ordinary cusps, one on each generator, with nonparallel limiting tangents give a~pseudo~$D_4^+$ singularity (Definition~\ref{defPseudoD4PSingularity}). Mil\'an's example~\cite[Example~6.2]{MilanAdv} illustrates these distinctions. The~closed analytic curve
\begin{align}\label{eq:ExampleMilan}
\alpha(t)&=\bigl(\cos t,\sin t,\cos 2t\bigr),
\qquad t\in[0,2\uppi],
\end{align}
generates the~indefinite improper affine map in Figure~\ref{fig:MilanOverview}. Its singular image contains branches besides the~prescribed curve. Figure~\ref{Fig-ExampleMilanAffine} displays the~individual branches, and Remark~\ref{rem:MilanExampleCalculated} gives their parametrizations and singularity types.

Our approach uses the~center-chord representation of indefinite improper affine spheres in terms of two planar curves $\gamma$ and $\beta$~\cite{MarcosIAS}. In this representation, the~projection of the~surface onto the~first two coordinates is
\begin{align*}
(u,v)&\mapsto\frac{\gamma(u)+\beta(v)}{2},
\end{align*}
and its singular set is determined by
\begin{align*}
\det\bigl(\gamma'(u),\beta'(v)\bigr)&=0.
\end{align*}
Theorem~\ref{thm:AllSingularitiesFromGenerators} gives necessary and sufficient conditions on the~generators for each of the~five singularity types. Under the~stated nondegeneracy assumptions, regular parallel pairs give $(2,3)$ cuspidal edges or swallowtails according to whether the~corresponding Wigner caustic is regular or has an~ordinary cusp. A~pair consisting of an~ordinary cusp and a~regular point gives a~$(2,5)$ cuspidal edge when the~tangent lines are nonparallel, and a~Shcherbak singularity when they are parallel and the~regular generator has nonzero curvature. Finally, pairs of ordinary cusps with nonparallel tangent lines give pseudo~$D_4^+$ singularities.

We also study pseudo~$D_4^+$ singularities as openings of sharksfin singularities and obtain a~normal-form description of the~relevant class of openings in Theorem~\ref{thm:pseudoD4PlusAsOpening}. Theorem~\ref{thm:PseudoD4PlusFrontalRecognition} gives a~recognition criterion for frontals that are not fronts along their singular sets, using derivatives through order five and without requiring a~normalized closing. Corollary~\ref{thm:PseudoD4PlusRecognitionRealization} gives its scalar form in normalized coordinates and an~explicit polynomial realization by a~center-chord improper affine sphere.

We then turn to reconstruction from a~prescribed singular curve. For a~smooth curve $\alpha$ satisfying $\Delta_\alpha\neq0$, Proposition~\ref{prop:BetaGammaCondDependentAlpha} recovers the~ordered planar generators of the~map whose singular diagonal parametrizes $\alpha$ in the~given center-chord coordinates. We call such a~curve admissible. For a~residual subset of admissible curves in the~Whitney $C^\infty$ topology, the~reconstructed surfaces have only $(2,3)$ cuspidal edges, $(2,5)$ cuspidal edges, swallowtails, Shcherbak singularities, and pseudo~$D_4^+$ singularities. The~genericity conditions are established in Theorem~\ref{thm:iasGenericPD4Shch}. Combined with the~geometric classification in Theorem~\ref{thm:AllSingularitiesFromGenerators}, they give this list of possible singularities.

The~reconstruction problem also extends beyond admissible curves. In Theorem~\ref{ThmIASSingularReconstruction}, we establish a~smooth reconstruction result allowing isolated degeneracies of $\Delta_\alpha$, subject to finite-order compatibility conditions. It gives a~unique normalized representation on the~prescribed singular diagonal. The~same theorem gives a~necessary and sufficient condition for the~regular locus to be dense. At a~simple zero of $\Delta_\alpha$ with $\tau_\alpha\ne0$, the~reconstruction is discontinuous and the~set of its finite cluster values is exactly the~tangent line to $\alpha$ (Theorem~\ref{thm:discontinuousIAS}). Finally, we treat two configurations of prescribed singular curves. The~first consists of two cuspidal curves meeting at a~pseudo~$D_4^+$ point. The~second consists of two regular curves meeting at a~Shcherbak point. See Theorems~\ref{thm:twoCuspCurvesPseudoD4} and~\ref{thm:twoRegularCurvesShcherbak}. In both cases a~single explicit formula, given in~\eqref{eq:tracePairReconstruction}, recovers the~map from the~two parametrized traces.

The~local criteria of Section~\ref{sec:center-chord} are applied to reconstruction in Section~\ref{sec:construction}. We defer the~proof of the~smooth normal form to Section~\ref{secAppendix}.

\section{Center-Chord Improper Affine Spheres}\label{sec:center-chord}

\noindent Let $\phi\colon U\to\mathbb{R}^3$ be a~nondegenerate immersion, where $U$ is an~open subset of $\mathbb{R}^2$. Let $D$ be the~canonical affine connection on $\mathbb R^{3}$, and let $\xi\colon U\to \mathbb R^{3}$ be a~smooth vector field transverse to $\dd\phi_p(T_pU)$ at each $p\in U$. The~vector field $\xi$ defines a~connection $\nabla$ on $U$ and a~symmetric bilinear form $h$ on $TU$ by
\begin{align}
\label{eq:blaschkeequation}D_{X}\phi_*{Y}=\phi_*(\nabla_{X}{Y})+h(X,Y)\xi,
\end{align}
for all smooth vector fields $X,Y$ on $U$. The~nondegenerate form $h$ defines an~area density $\omega_h$ on $U$, and $\xi$ defines a~volume form $\phi^*\Theta_\xi$, where $\bigl(\phi^*\Theta_\xi\bigr)(X,Y)=\det\bigl(\phi_*X,\phi_*Y,\xi\bigr)$.

The~Blaschke normalization theorem states the~following (see~\cite{Loftin}).
\begin{thm}
There exists a~transversal vector field $\xi$, unique up to sign on each connected component of~$U$, satisfying $\omega_h=|\phi^*\Theta_\xi|$ and $\nabla(\phi^*\Theta_\xi)=0$.
\end{thm}

The~vector field $\xi$ is called the~affine normal or Blaschke normal. The~connection $\nabla$ and the~metric $h$ are the~Blaschke connection and Blaschke metric of the~surface $\phi(U)\subset\mathbb R^{3}$ (for details see~\cite{Loftin}).

\begin{defn}
A~surface $\phi(U)\subset\mathbb R^3$ is an~\textit{affine sphere} if its affine normal lines pass through a~common point or are mutually parallel. In the~first case the~sphere is \textit{proper} and the~common point is its \textit{center}. In the~parallel case it is \textit{improper} and its center is at infinity. If the~Blaschke metric $h$ is indefinite (resp. definite), then the~improper affine sphere is called \textit{indefinite} (resp. \textit{definite}).
\end{defn}

A~vector field $\nu\colon U\to\mathbb{R}^3$ such that $\dd\phi_p(v)\cdot\nu(p)=0$ for all $p\in U$ and $v\in T_pU$ and $\nu\cdot\xi\equiv 1$ is called an~\textit{affine conormal}.

We now describe the~center-chord representation of an~indefinite improper affine sphere.

\begin{thm}\label{thm:parameterizationIAS}
Let $\phi\colon U\to\mathbb{R}^3$ parametrize an~indefinite improper affine sphere with affine normal $e_3=(0,0,1)$, and let $p\in U$. Near~$p$ there are asymptotic coordinates $(u,v)$ in which
\begin{align}\label{eq:iasparameterization}
\phi(u,v)=\left(\frac{\gamma(u)+\beta(v)}{2}, f(u,v)\right),
\end{align}
for smooth planar curves $\gamma\colon I_1\to\mathbb R^2$ and $\beta\colon I_2\to\mathbb R^2$. If $(u_0,v_0)$ are the~coordinates of~$p$, the~height is
\begin{align}\label{eq:definitionf}
f(u,v)&=z_0+\frac{1}{4}\left(\det\bigl(\beta(v),\gamma(u)\bigr)-\det\bigl(\beta(v_0),\gamma(u_0)\bigr)\right)\notag\\
&\quad+\frac{1}{4}\left(\int_{u_0}^{u}\det\bigl(\gamma'(t),\gamma(t)\bigr)\,\dd t-\int_{v_0}^{v}\det\bigl(\beta'(t),\beta(t)\bigr)\,\dd t\right).
\end{align}
Here $z_0$ is fixed by the~initial value
\begin{align}
\label{eq:z0u0v0definition}
\phi(p)=\left(\frac{\gamma(u_0)+\beta(v_0)}{2},z_0\right).
\end{align}
Conversely, any ordered pair of smooth planar curves $\gamma,\beta$, an~initial pair $(u_0,v_0)$ and an~initial height $z_0$ define a~smooth map on $I_1\times I_2$ by~\eqref{eq:iasparameterization}--\eqref{eq:definitionf}. On the~open set where $\det\bigl(\gamma'(u),\beta'(v)\bigr)\neq0$, this map parametrizes an~indefinite improper affine sphere with affine normal~$e_3$.
\end{thm}

\begin{proof}
We recall the~argument of~\cite[Proposition~3.3]{MarcosIAS} to fix the~sign conventions. Write $\phi=(X,F(X))$ locally, with $X$ the~planar projection, and put $J(a,b)=(-b,a)$. In the~coordinates $X$ the~Blaschke metric has matrix $H=\operatorname{Hess}F$, with $\det H=-1$. Thus $(JH)^2=I$, and its two eigenlines are precisely the~asymptotic directions, since $\det(w,JHw)=w^{\mathsf T}Hw$. Choose local coordinates $(u,v)$ such that $JHX_u=X_u$ and $JHX_v=-X_v$. Then $X+J\nabla F(X)$ is independent of~$v$ and $X-J\nabla F(X)$ is independent of~$u$. Calling these two curves $\gamma(u)$ and $\beta(v)$, respectively, gives $X=(\gamma+\beta)/2$. The~height $f=F(X)$ satisfies
\begin{align}
\label{eq:dfdu}
\partial_u f (u,v)=\frac{1}{4}\det\bigl(\gamma'(u),\gamma(u)-\beta(v)\bigr)
\quad\text{and}\quad
\partial_v f (u,v)=\frac{1}{4}\det\bigl(\beta'(v),\gamma(u)-\beta(v)\bigr).
\end{align}
Both mixed derivatives are $-\det(\gamma',\beta')/4$. Integration with the~initial value~\eqref{eq:z0u0v0definition} gives~\eqref{eq:definitionf}. Conversely, for arbitrary generators, the~height in~\eqref{eq:definitionf} satisfies~\eqref{eq:dfdu}. Where $\det(\gamma',\beta')\neq0$, the~planar projection has rank two and $e_3$ is transverse. The~affine conormal there is the~restriction of the~smooth field
\begin{align}\label{eq:conormal}
\nu(u,v)&=\left(\frac{\beta_2(v)-\gamma_2(u)}{2},\frac{\gamma_1(u)-\beta_1(v)}{2},1\right).
\end{align}
Indeed, $\nu\cdot\partial_u \phi=\nu\cdot\partial_v \phi=0$ and $\nu\cdot e_3=1$. Since $h_{ij}=-\partial_i\nu\cdot\partial_j\phi$, the~affine metric on the~regular locus has matrix
\begin{align}\label{eq:blaschkeMetric}
h&=-\frac{1}{4}\det\bigl(\gamma'(u),\beta'(v)\bigr)\begin{pmatrix}0&1\\1&0\end{pmatrix}.
\end{align}
Its area density is therefore
\begin{align}\label{eq:blaschkeMetricEq}
\omega_h&=\frac{1}{4}\left|\det\bigl(\gamma'(u),\beta'(v)\bigr)\right|\,\dd u\,\dd v=\left|\det(\partial_u \phi,\partial_v \phi,e_3)\right|\,\dd u\,\dd v.
\end{align}
The~metric in~\eqref{eq:blaschkeMetric} is indefinite wherever the~determinant is nonzero. The~constant transversal $e_3$ is equiaffine, and~\eqref{eq:blaschkeMetricEq} gives the~Blaschke normalization for this choice of sign.
\end{proof}

We use the~following terminology for the~center-chord construction~\cite{CDR1,CDR2}.
\begin{defn}\label{def:centerChordMap}
For any ordered pair of smooth planar curves $(\gamma,\beta)$, the~map given by~\eqref{eq:iasparameterization}--\eqref{eq:definitionf}, with its initial height fixed, is called the~\textit{center-chord map} $\Psi_{(\gamma,\beta)}$. We call $\Psi_{(\gamma,\beta)}$ the~\textit{center-chord improper affine sphere generated by $(\gamma,\beta)$} if the~set
\begin{align*}
\Bigl\{(u,v)\in I_1\times I_2\colon\det\bigl(\gamma'(u),\beta'(v)\bigr)\neq0\Bigr\}
\end{align*}
is dense in $I_1\times I_2$. By Proposition~\ref{PropSingIAS}, its singular locus is the~complement of this set.
\end{defn}

\begin{prop}\cite[Section~4]{MarcosIAS}\label{PropSingIAS}
For any smooth generators $\gamma,\beta$, the~center-chord map $\Psi_{(\gamma,\beta)}$ is singular at~$(u,v)$ if and only if $\gamma'(u)$ and $\beta'(v)$ are linearly dependent.
\end{prop}
\begin{proof}
By~\eqref{eq:conormal}, the~third row of $\dd\Psi_{(\gamma,\beta)}$ is a~linear combination of its first two rows. These form the~matrix $\tfrac12\bigl(\gamma'(u)\ \beta'(v)\bigr)$, whose determinant vanishes precisely when the~two velocity vectors are linearly dependent.
\end{proof}

Thus the~determinant condition in Definition~\ref{def:centerChordMap} is exactly the~density of the~regular locus of the~map in its parameter domain. This condition already forces the~regular points of each generator to be dense. Indeed, an~open interval $J$ on which $\gamma'=0$ would give an~open strip of singular points in $J\times I_2$, and the~same argument applies to $\beta$. The~converse fails for the~two regular lines $\gamma(u)=(u,0)$ and $\beta(v)=(v,1)$, whose tangent vectors are parallel for every parameter pair.

\begin{defn}
Let $\gamma$ and $\beta$ be smooth planar curves. We call $(\gamma(u),\beta(v))$ a~\textit{parallel pair} if the~derivatives $\gamma'(u)$ and $\beta'(v)$ are linearly dependent. The~midpoints of all such pairs form the~\textit{Wigner caustic} of~$(\gamma,\beta)$.
\end{defn}

\begin{rem}
Let $\pi\colon\mathbb R^3\to\mathbb R^2$ be the~projection onto the~first two coordinates. By Proposition~\ref{PropSingIAS}, $\pi$ maps the~singular image of $\Psi_{(\gamma,\beta)}$ onto the~Wigner caustic of~$(\gamma,\beta)$.
\end{rem}

\begin{rem}
At a~singular parameter of either generator, the~zero velocity is linearly dependent with every velocity of the~other generator. Hence all the~corresponding midpoints belong to the~Wigner caustic. Conditions involving the~limiting tangent line at an~ordinary cusp, as in Theorem~\ref{thm:AllSingularitiesFromGenerators}, are stated separately.
\end{rem}

\begin{rem}
The~Wigner caustic, originating in semiclassical mechanics~\cite{B1}, is the~$\lambda=\frac12$ member of the~family of affine $\lambda$-equidistants, whose singularities, bifurcations and global geometry have been studied in~\cite{DR1,DZ-singular,DZ-decomp,GWZ1}. For convex plane curves, this midpoint locus is also known as the~area evolute or midpoint parallel tangent locus~\cite{MarcosIAS}. The~centre symmetry set is the~envelope of lines joining parallel tangent pairs. Its generic regular branches are swept out by ordinary cusps of affine equidistants as $\lambda$ varies~\cite{GH1,GR1,GZ2002,GZ1,Janeczko1996,MZ2026}. The~same midpoint map underlies algebraic symmetry-defect sets, which concern its bifurcation values and may include asymptotic values in addition to critical values~\cite{DFJ2024,JJR2014}. Extensions of the~Wigner caustic and the~centre symmetry set to planar frontals are developed in~\cite{ZwierzynskiFrontals2026}.

For a~single regular curve, the~classical Wigner caustic is the~closure of the~set of midpoints of pairs of distinct points with parallel tangent lines~\cite[Definitions~2.2 and~2.4]{DZ-decomp}. When the~two generators coincide, our convention for pairs also includes the~diagonal, whose midpoint image is the~curve itself. For a~smooth strictly convex closed curve the~classical Wigner caustic coincides with the~middle hedgehog~\cite{SchneiderReflections,S3}. For polygons see~\cite{CraizerTeixeiraSilva,KonicerEtAl2026}. The~oriented area of the~Wigner caustic appears in refinements of classical and reverse isoperimetric inequalities~\cite{CGR-Hurwitz-ineq,dosSantosCraizer2022,Z2,ZwierRosettes,ZwierCWMS,ZwierMixedVolumes}, bounds for mixed isoperimetric deficits~\cite{Zhang2021}, and Chernoff-type inequalities~\cite{YangLiu2022}. Higher-order analogues give further isoperimetric-type inequalities~\cite{SZ2026}. Connections with curves of constant width and Zindler curves through offsets and front tire tracks are studied in~\cite{Rochera2022}.
\end{rem}

\begin{rem}
For a~center-chord improper affine sphere, formula~\eqref{eq:blaschkeMetric} extends the~Blaschke metric smoothly across the~singular locus. The~extension has rank zero at every singular point.
\end{rem}

\begin{defn}
A~smooth map $\phi\colon U\to\mathbb{R}^3$, where $U\subset\mathbb{R}^2$ is open, is called a~\textit{frontal} if it admits a~smooth unit normal field $\mathbf{n}\colon U\to S^2$ satisfying
\begin{align*}
\dd\phi_p(v)\cdot\mathbf{n}(p)=0
\end{align*}
for every $p\in U$ and $v\in T_pU$. A~frontal is called a~\textit{front} if it admits a~choice of unit normal field for which the~lift $(\phi,\mathbf{n})\colon U\to\mathbb{R}^3\times S^2$ is an~immersion. It is a~front at~$p$ if it has such a~lift on a~neighbourhood of~$p$. For a~chosen unit normal, the~\textit{signed area density function} is $\lambda(u,v)=\det(\partial_u\phi,\partial_v\phi,\mathbf{n})$. Its zero set is the~singular set of~$\phi$. A~singular point~$p$ is \textit{nondegenerate} if $\dd\lambda_p\ne0$. Near such a~point the~singular set is a~regular curve, locally parametrized by~$\sigma(t)$. The~line spanned by $\sigma'(t)$ is the~\textit{singular direction}, and the~kernel of $\dd\phi_{\sigma(t)}$ is the~\textit{null direction}, spanned by~$\eta(t)$. A~nondegenerate singular point is an~\textit{$A_2$-point} if these two directions are transverse.
\end{defn}

Frontals and fronts provide a~natural framework for studying geometric invariants in the~presence of singularities~\cite{Ishikawa}. Fundamental developments include singular curvature and Gauss--Bonnet formulas~\cite{DomitrzZwierGaussBonnet,SUY-Annals,SUY-2,ZwierzSES2022}, the~global geometry of flat fronts~\cite{MU-flat}, and the~singularities of maximal surfaces~\cite{FSUY-maximal}. Further developments concern recognition criteria for frontal singularities~\cite{GooRecognition} and, in the~complex analytic setting, classification problems for corank-one frontal surfaces~\cite{MNO-surfaces}, as well as stability, versal deformations and the~classification of stable frontal singularities~\cite{MNO-frontals}.

\begin{prop}\label{prop:frontFromGenerators}
For any smooth generators $\gamma,\beta$, the~map $\Psi_{(\gamma,\beta)}$ is a~frontal. Its canonical lift $(\Psi_{(\gamma,\beta)},\mathbf{n}_{\mathrm{can}})$, with $\mathbf{n}_{\mathrm{can}}=\nu/\|\nu\|$ from~\eqref{eq:conormal}, is immersive at~$(u,v)$ if and only if $\gamma'(u)\neq0$ and $\beta'(v)\neq0$. If the~regular locus of the~map is dense in a~neighbourhood of~$(u,v)$, the~same condition is equivalent to $\Psi_{(\gamma,\beta)}$ being a~front at~$(u,v)$. In particular, this equivalence holds at every point of a~center-chord improper affine sphere in the~sense of Definition~\ref{def:centerChordMap}.
\end{prop}
\begin{proof}
The~field~\eqref{eq:conormal} is nowhere zero and normal to both partial derivatives of the~map, so $\mathbf{n}_{\mathrm{can}}$ is a~smooth unit normal. Normalization is a~diffeomorphism from the~plane $\nu_3=1$ onto the~upper hemisphere, so the~ranks of $\dd(\Psi_{(\gamma,\beta)},\mathbf{n}_{\mathrm{can}})$ and $\dd(\Psi_{(\gamma,\beta)},\nu)$ agree. The~linear map
\begin{align*}
(\gamma,\beta)&\mapsto\left(\frac{\gamma+\beta}{2},\frac{\beta_2-\gamma_2}{2},\frac{\gamma_1-\beta_1}{2}\right)
\end{align*}
is invertible. Writing $X=(\gamma+\beta)/2$, we see that the~differential of $(X,\nu_1,\nu_2)$ has rank $2$ precisely when both $\gamma'(u)$ and $\beta'(v)$ are nonzero. If either derivative vanishes, the~corresponding column of $\dd(\Psi_{(\gamma,\beta)},\nu)$ also vanishes. This proves the~rank criterion for the~canonical lift. At every regular point any other unit normal spans the~same line as $\mathbf{n}_{\mathrm{can}}$. If the~regular points are dense in a~connected neighbourhood, continuity gives equality of the~normal lines throughout that neighbourhood. The~two unit normals then differ by a~constant sign, so their lifts have the~same rank.
\end{proof}

The~density hypothesis matters for the~choice of lift. For $\gamma\equiv0$ and $\beta(v)=(2v,0)$, choose zero initial height. The~map $\Psi(u,v)=(v,0,0)$ has a~canonical lift independent of~$u$. The~unit normal field $(0,\sin u,\cos u)$ gives an~immersive lift, since its derivative in the~$u$-direction and the~spatial derivative of $\Psi$ in the~$v$-direction are linearly independent in the~product tangent space.

The~following transformation rule will be used to normalize the~generators. Two map germs $f,g$ are $\mathcal A$-equivalent if $\tau\circ f=g\circ\sigma$ for diffeomorphism germs $\sigma$ in the~source and $\tau$ in the~target.

\begin{lem}\label{lem:generatorAffineChanges}
Let $A\in M_{2\times2}(\mathbb R)$ and $c,d\in\mathbb R^2$. Set $\widetilde\gamma=A\gamma+c$ and $\widetilde\beta=A\beta+d$. If $\Psi_{(\gamma,\beta)}=(X,f)$, then
\begin{align*}
\Psi_{(\widetilde\gamma,\widetilde\beta)}
=\left(AX+\frac{c+d}{2},\,
(\det A)f+\frac12\det(AX,c-d)+C\right),
\end{align*}
where $C$ is fixed by the~chosen initial height. If $A$ is nonsingular, the~target transformation is an~affine diffeomorphism, so it preserves the~$\mathcal A$-class.

In particular, if $c=d$ and both height functions have the~same initial value $f_0$ at the~same parameter pair, then $\widetilde f=f_0+(\det A)(f-f_0)$. Thus a~common affine transformation of the~generators with $\det A=1$ leaves the~height unchanged.
\end{lem}
\begin{proof}
The~planar formula follows from $X=(\gamma+\beta)/2$. By~\eqref{eq:dfdu}, the~differential of the~new height is $(\det A)\,\dd f+\frac12\det(A\,\dd X,c-d)$, which integrates to the~stated formula.
\end{proof}

For a~regular planar curve $\gamma$ we use the~signed curvature $\kappa_\gamma=\det(\gamma',\gamma'')/|\gamma'|^3$. A~zero of $\kappa_\gamma$ is an~\textit{inflection point}. A~simple zero is an~\textit{ordinary inflection point}. A~smooth planar curve $\gamma$ has an~\textit{ordinary cusp} at $p$ if its germ there is $\mathcal{A}$-equivalent to $t\mapsto(t^2,t^3)$ at~$0$, or equivalently, if $\gamma'(p)=0$ and $\det\bigl(\gamma''(p),\gamma'''(p)\bigr)\ne0$.

\begin{figure}[htbp]
\centering
\includegraphics[width=0.3\textwidth]{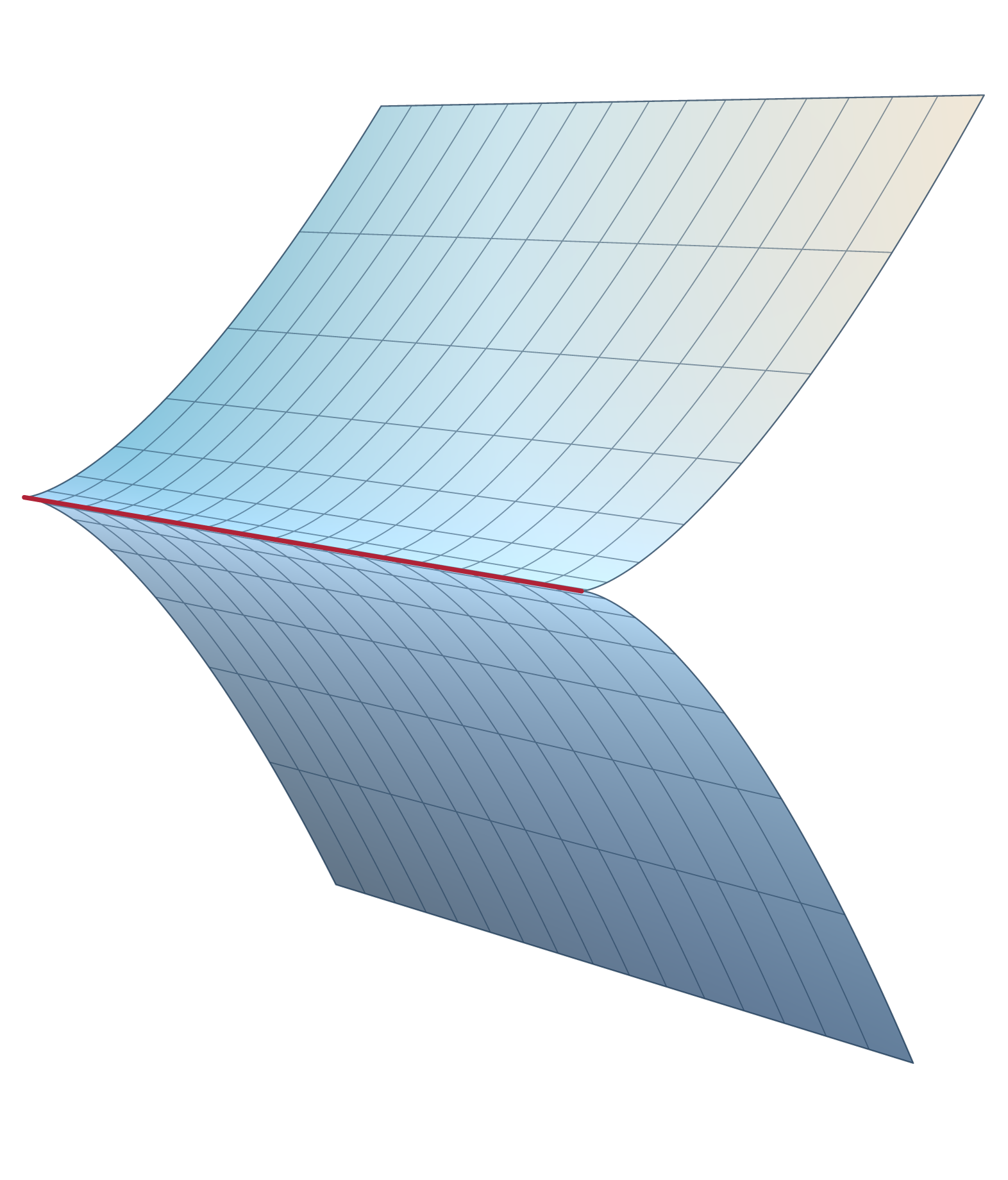}
\includegraphics[width=0.3\textwidth]{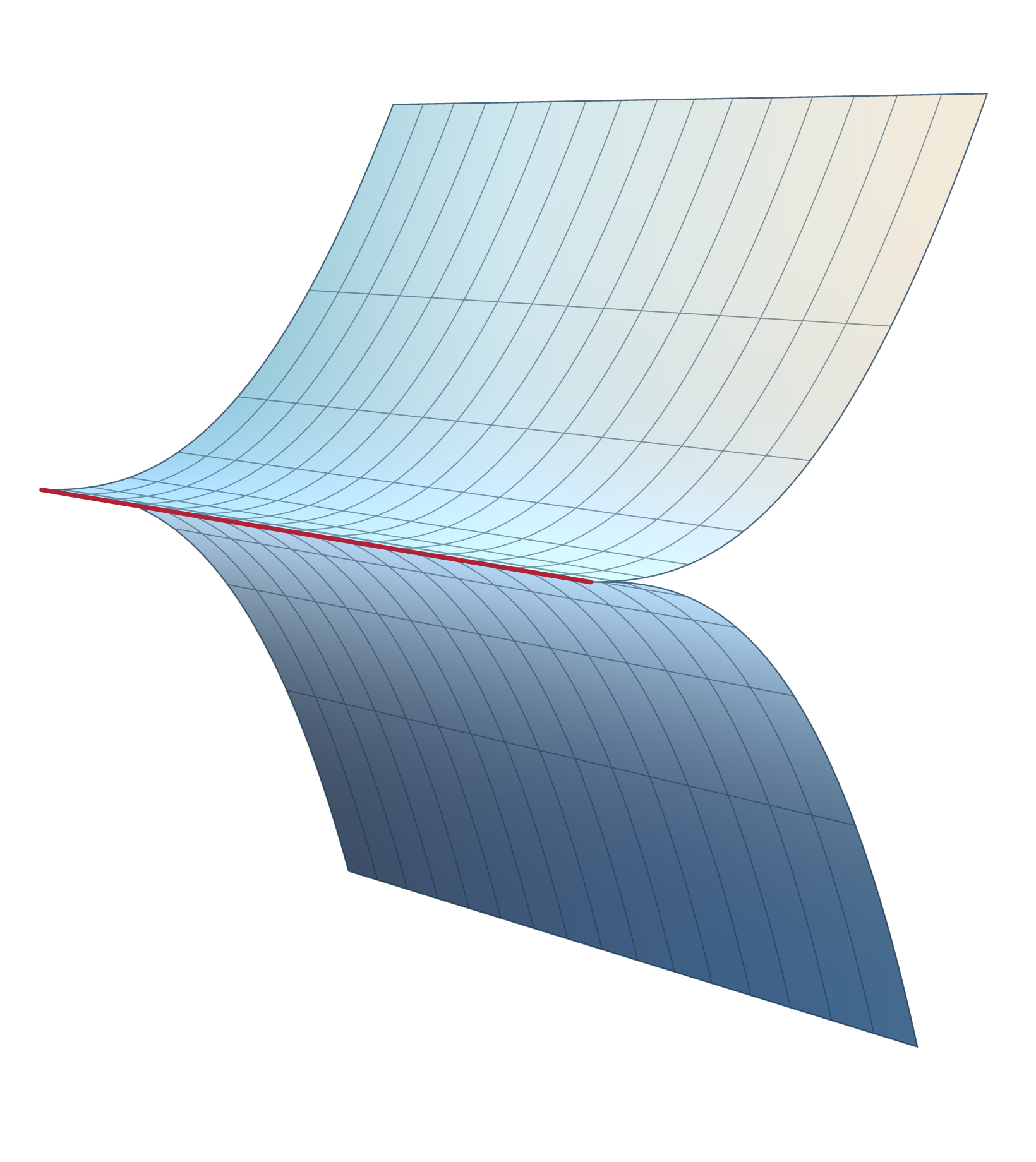}\\
\includegraphics[width=0.35\textwidth]{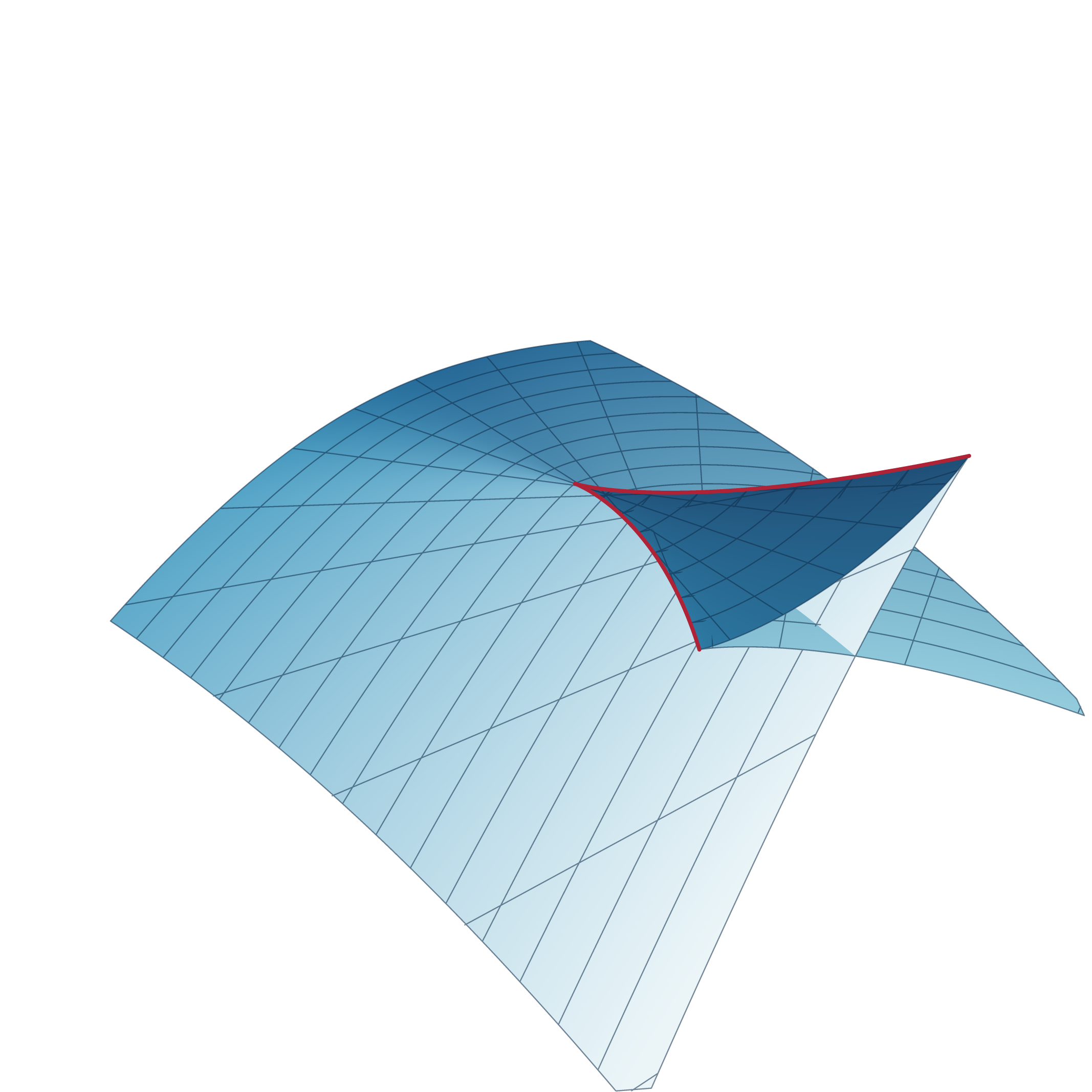}
\includegraphics[width=0.35\textwidth]{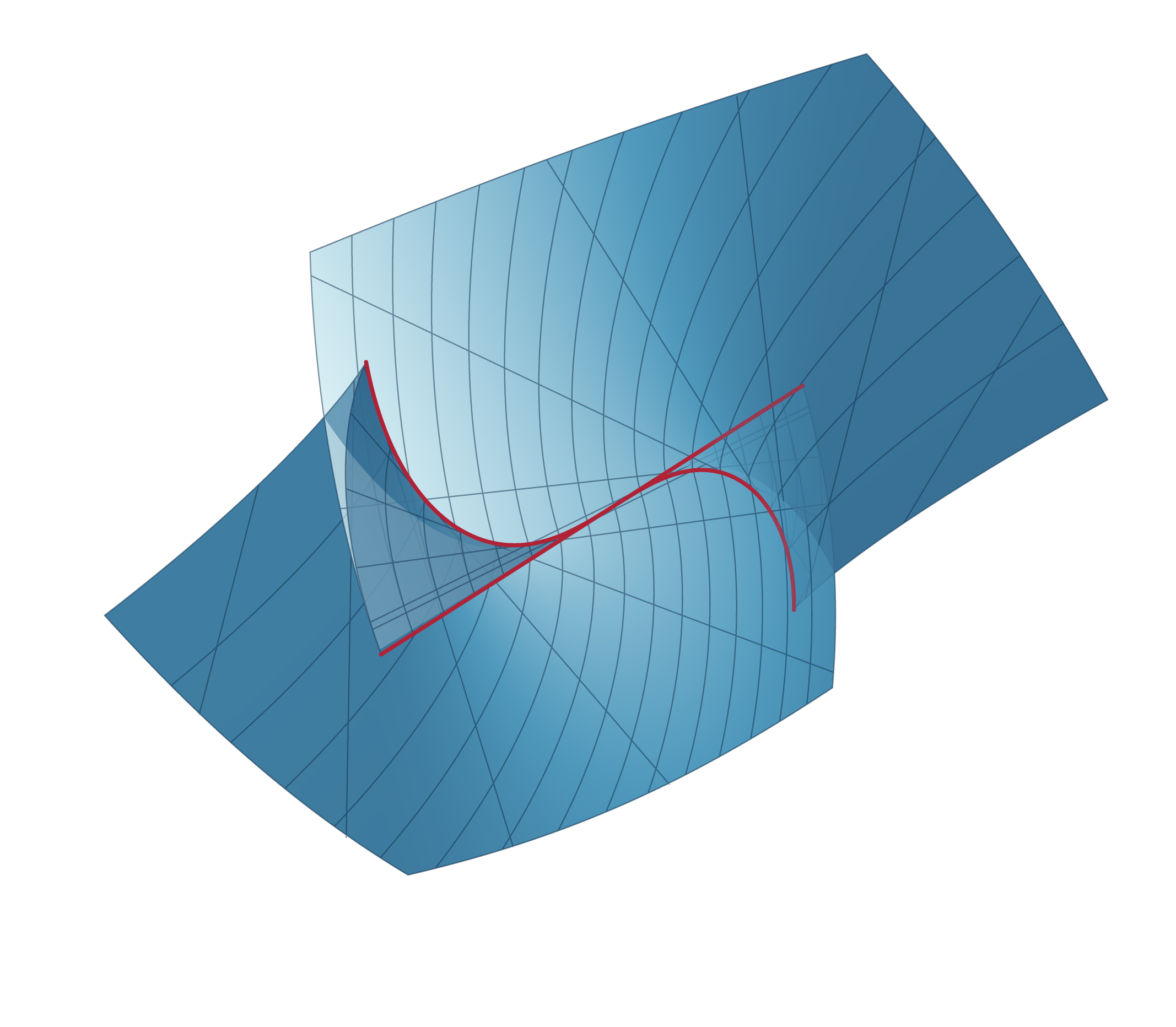}
\caption{The~$(2,3)$ and $(2,5)$ cuspidal edges (top), a~swallowtail and a~Shcherbak singularity (bottom)}
\label{fig:ceswshch}
\end{figure}

\begin{defn}
Let $f\colon M\to\mathbb{R}^3$ be a~smooth map from an~oriented two-dimensional manifold. A~point $p\in M$ is singular if $\rank\dd f_p<2$. The~map $f$ has a~\textit{$(2,3)$ cuspidal edge}, a~\textit{$(2,5)$ cuspidal edge}, a~\textit{swallowtail} or a~\textit{Shcherbak singularity} at~$p$ if its germ is $\mathcal{A}$-equivalent to one of the~following germs at the~origin, respectively,
\begin{align}
f(u,v)&=(u^2,u^3,v),\\
f(u,v)&=(u^2,u^5,v),\\
f(u,v)&=(3u^4+u^2v,4u^3+2uv,v),\\
f(u,v)&=\left(u, v^3+uv^2, \frac{3}{5}v^5+\frac{1}{2}uv^4\right).
\end{align}
Figure~\ref{fig:ceswshch} shows these four singularities. The~singular locus of the~Shcherbak normal form is given by $v(3v+2u)=0$.
\end{defn}

We first recall the~criteria of Craizer, Teixeira and da~Silva~\cite[Corollaries~4.3 and~4.5]{MarcosIAS} for regular generators. We spell out the~signs for arbitrary orientations of the~two curves.

\begin{prop}\label{propCe23SWMarcos}
Let $\gamma$ and $\beta$ be regular planar curves with signed curvatures $\kappa_\gamma$ and $\kappa_\beta$. At a~singular point $(u,v)$ of $\Psi_{(\gamma,\beta)}$, set $\varepsilon=\sgn\bigl(\gamma'(u)\cdot\beta'(v)\bigr)$. Let $s$ and $t$ denote arc lengths increasing with $u$ and $v$, respectively.
\begin{enumerate}[(a)]
\item If $\kappa_\gamma(u)\ne-\varepsilon\kappa_\beta(v)$, then $\Psi_{(\gamma,\beta)}$ has a~$(2,3)$ cuspidal edge at~$(u,v)$.
\item If $\kappa_\gamma(u)=-\varepsilon\kappa_\beta(v)\ne0$ and $\frac{\dd\kappa_\gamma}{\dd s}(u)\ne\frac{\dd\kappa_\beta}{\dd t}(v)$, then $\Psi_{(\gamma,\beta)}$ has a~swallowtail at~$(u,v)$.
\end{enumerate}
\end{prop}
\begin{proof}
The~canonical lift is immersive by Proposition~\ref{prop:frontFromGenerators}. Let $\theta_\gamma,\theta_\beta$ be local tangent angles, and choose $k\in\mathbb Z$ so that $h=\theta_\gamma(s)-\theta_\beta(t)-k\uppi$ vanishes at the~given pair. The~signed area density is a~smooth nonvanishing multiple of $h$, since $\det(\gamma_s,\beta_t)=-\sin(h+k\uppi)$ and the~third component of the~canonical normal is nonzero. The~field $\eta=\partial_s-\varepsilon\partial_t$ spans the~null direction along $h=0$. We have
\begin{align*}
\eta h&=\kappa_\gamma+\varepsilon\kappa_\beta,&
\eta^2h&=\frac{\dd\kappa_\gamma}{\dd s}-\frac{\dd\kappa_\beta}{\dd t}.
\end{align*}
In both cases $\dd h\ne0$, so $\dd\Psi_{(\gamma,\beta)}(\eta)$ is divisible by $h$. Thus the~front criteria in~\cite[Theorems~3.9 and~3.14]{GooRecognition} give~\textup{(a)} and~\textup{(b)}.
\end{proof}

For a~generic pair of regular curves on open intervals these two cases exhaust the~singularities. Indeed, the~exceptional pairs satisfy $h=0$ and either both curvatures vanish or $\eta h=\eta^2h=0$. Each system defines a~codimension-three submanifold in the~space of pairs of regular $3$-jets. The~angle condition uses the~first derivatives, the~two curvatures vary independently with the~normal components of the~second derivatives, and $\eta^2h$ varies with the~normal component of the~third derivative of $\gamma$. Multijet transversality on the~disjoint union of the~parameter intervals~\cite[Chapter~II]{GolG} therefore excludes both systems for a~residual set of pairs in the~Whitney $C^\infty$ topology.

Next we consider a~pair consisting of an~ordinary cusp and a~regular point. The~relative positions of the~two tangent lines distinguish the~cases in Theorem~\ref{thm25ShchConditions}.

For a~smooth vector field $\eta$ on an~open set $U\subset\mathbb{R}^2$ and a~smooth map $\phi\colon U\to\mathbb{R}^n$, set $\eta\phi=\dd\phi(\eta)$ and $\eta^k\phi=\eta(\eta^{k-1}\phi)$ for $k\geqslant2$. The~\textit{vanishing order} of a~smooth function $f\colon U\to\mathbb{R}$ at $a\in U$ along $\eta$ is
\begin{align*}
\operatorname{ord}_a^\eta(f)&=\inf\left\{k\in\mathbb{N}\cup\{0\}\colon(\eta^kf)(a)\neq0\right\},
\end{align*}
where $\eta^0f=f$ and $\inf\varnothing=\infty$.

We use the~criterion of Honda, Koiso and Saji~\cite[Theorem~4.1]{52CuspEdgeSaji}.
\begin{thm}\label{thm25CuspCriterion}
Let $\phi\colon U\to\mathbb R^3$ be a~frontal with an~$A_2$-point $p$ and let $\sigma$ be a~regular parametrization of the~singular curve with $\sigma(0)=p$. Let $\xi$ and $\eta$ be smooth fields near~$p$ such that $\xi\circ\sigma=\sigma'$ and $\eta$ spans the~null direction along $\sigma$. Then $\phi$ has a~$(2,5)$ cuspidal edge at~$p$ if and only if
\begin{align}
\label{(2,5)cuspedge1}
\det\bigl(\xi\phi,\eta^2\phi,\eta^3\phi\bigr)\bigl(\sigma(t)\bigr)&=0
\qquad\text{for all sufficiently small $t$},\\
\label{(2,5)cuspedge2}
\det\bigl(\xi\phi,\widetilde{\eta}^2\phi,3\widetilde{\eta}^5\phi-10C\widetilde{\eta}^4\phi\bigr)(p)&\ne0.
\end{align}
Here $\widetilde{\eta}$ is a~smooth field spanning the~null direction along $\sigma$ and chosen so that
\begin{align}
\label{(2,5)cuspedge3}
\bigl(\xi\phi\cdot\widetilde{\eta}^2\phi\bigr)(p)
=\bigl(\xi\phi\cdot\widetilde{\eta}^3\phi\bigr)(p)=0.
\end{align}
Under~\eqref{(2,5)cuspedge1}, the~constant $C$ is determined by
\begin{align}
\label{(2,5)cuspedge4}
\widetilde{\eta}^3\phi(p)=C\,\widetilde{\eta}^2\phi(p).
\end{align}
\end{thm}

For example, consider the~Shcherbak normal form above. For $u\ne0$ the~point $(u,0)$ is an~$A_2$-point. There the~fields $\xi=\partial_u$ and $\eta=\widetilde{\eta}=\partial_v$ satisfy~\eqref{(2,5)cuspedge1} and~\eqref{(2,5)cuspedge3}, with $C=3/u$ in~\eqref{(2,5)cuspedge4}. The~determinant in~\eqref{(2,5)cuspedge2} is $-288u$, so the~punctured branch $v=0$ carries $(2,5)$ cuspidal edges. On the~other branch $3v+2u=0$ away from the~origin, the~normal field $(v^4/2,-v^2,1)$ has nonzero derivative in the~null direction $\partial_v$, and $\partial_v\bigl(v(3v+2u)\bigr)\ne0$. Thus the~map is a~front there with $(2,3)$ cuspidal edges by~\cite[Theorem~3.9]{GooRecognition}.

We also use Ishikawa's criterion~\cite[Theorem~3.19]{GooRecognition}. Recall that a~function germ is $\mathcal K$-equivalent to $uv$ if it is the~product of two local coordinates and a~smooth unit.
\begin{thm}\label{thmShcherbackCriterion}
Let $\phi\colon(U,p)\to(\mathbb R^3,\phi(p))$ be a~frontal germ of corank one with signed area density $\lambda$. Let $\eta$ be a~smooth kernel field, that is, $\eta(p)\ne0$ and each component of $\eta\phi$ is divisible by $\lambda$. Then $\phi$ has a~Shcherbak singularity at~$p$ if and only if $\lambda$ is $\mathcal K$-equivalent to $uv$, $\operatorname{ord}_p^\eta(\lambda)=2$, and there are coordinates $(x,y,z)$ centred at $\phi(p)$ in which the~limiting tangent plane is $z=0$ and
\begin{align*}
\operatorname{ord}_p^\eta(z\circ\phi)=5,\qquad
\operatorname{ord}_q^\eta(z\circ\phi)\geqslant4
\end{align*}
for every $q$ near $p$ on one of the~two smooth branches of $\lambda^{-1}(0)$.
\end{thm}

\begin{rem}
The~order condition includes the~zeroth derivative. In particular, the~same coordinate $z$ must vanish on the~image of the~entire distinguished branch near~$p$. In the~application below, $\eta$ annihilates the~first coordinate of the~map. On each plane of constant first coordinate we take the~third coordinate to be the~scalar product of the~conormal with the~displacement from the~corresponding point of that branch.
\end{rem}

\begin{thm}\label{thm25ShchConditions}
Let $\gamma,\beta$ be smooth planar curves.
\begin{enumerate}[(a)]
\item If $\gamma(u_0)$ is a~singular point of $\gamma$, then $(u_0,v)$ is a~singular point of $\Psi_{(\gamma,\beta)}$ for every $v$ in the~domain of $\beta$.
\item If $\gamma(u_0)$ is an~ordinary cusp of $\gamma$, $\beta(v_0)$ is a~regular point of $\beta$, and $\det\bigl(\gamma''(u_0),\beta'(v_0)\bigr)\ne0$, then $\Psi_{(\gamma,\beta)}$ has a~$(2,5)$ cuspidal edge singularity at the~point $(u_0,v_0)$.
\item Suppose that $\gamma$ has an~ordinary cusp at~$u_0$ and $\beta$ is regular with nonzero curvature at~$v_0$. If $\det\bigl(\gamma''(u_0),\beta'(v_0)\bigr)=0$, then $\Psi_{(\gamma,\beta)}$ has a~Shcherbak singularity at~$(u_0,v_0)$.
\end{enumerate}
\end{thm}
\begin{proof}
\begin{enumerate}[(a)]
\item This follows directly from Proposition~\ref{PropSingIAS}.

\item By Lemma~\ref{lem:generatorAffineChanges} we may send the~two points to the~origin and their tangent lines to the~coordinate axes. The~one-dimensional Morse lemma applied to the~first component of $\gamma$ and a~change of parameter on $\beta$ then give
\begin{align*}
\gamma(u)=(u^2,G(u)),\qquad \beta(v)=(B(v),v),
\qquad G(u)=cu^3+O(u^4),\quad B(v)=O(v^2),\quad c\neq0.
\end{align*}
Set $\phi=\Psi_{(\gamma,\beta)}$, with $\phi(0,0)=0$. The~determinant $\det(\gamma',\beta')=2u-G'(u)B'(v)$ is $u$ times a~unit. By~\eqref{eq:conormal}, the~signed area density for the~canonical normal is $\det(\gamma',\beta')\|\nu\|/4$. Thus $u=0$ is the~singular set near the~origin and its points are nondegenerate. The~fields $\xi=\partial_v$ and $\eta=\partial_u$ span the~singular and null directions, respectively, so the~origin is an~$A_2$-point.

Along $u=0$, both $\phi_u$ and $\nu_u$ vanish. Differentiating $\nu\cdot\phi_u=0$ once and twice shows that $\phi_{uu}$ and $\phi_{uuu}$ lie in $\nu^\perp$ there. Hence $\det(\phi_v,\phi_{uu},\phi_{uuu})(0,v)=0$, which is~\eqref{(2,5)cuspedge1}.

Take the~special null field
\begin{align*}
\widetilde{\eta}=\partial_u-3cu^2\partial_v.
\end{align*}
At the~origin,
\begin{align*}
\xi\phi=(0,1/2,0),\qquad
\widetilde{\eta}^2\phi=(1,0,0),\qquad
\widetilde{\eta}^3\phi=0.
\end{align*}
Thus~\eqref{(2,5)cuspedge3}--\eqref{(2,5)cuspedge4} hold with $C=0$. The~integral curve of $\widetilde{\eta}$ through $0$ is $(u,v)=(t,-ct^3)$, and~\eqref{eq:definitionf} gives
\begin{align*}
\phi_3(t,-ct^3)=\frac c5t^5+O(t^6).
\end{align*}
Consequently,
\begin{align*}
\det\bigl(\xi\phi,\widetilde{\eta}^2\phi,3\widetilde{\eta}^5\phi\bigr)(0)
=-36c\neq0.
\end{align*}
Theorem~\ref{thm25CuspCriterion} proves~(b).

\item Now the~tangent lines are parallel. Sending them to the~first coordinate axis and reparametrizing as in~\textup{(b)}, we obtain
\begin{align*}
\gamma(u)=(u^2,G(u)),\qquad \beta(v)=(v,B(v)),
\qquad G(u)=cu^3+O(u^4),\quad B(v)=bv^2+O(v^3),\quad bc\neq0.
\end{align*}
Set $\phi=\Psi_{(\gamma,\beta)}$, with $\phi(0,0)=0$. For the~conormal $\nu$ in~\eqref{eq:conormal}, the~signed area density is
\begin{align}\label{eq:lambdaShcherbakproof}
\lambda=\frac14\bigl(2uB'(v)-G'(u)\bigr)\|\nu\|.
\end{align}
Its quadratic part is $buv-3cu^2/4$, whose Hessian determinant is $-b^2<0$. The~Morse lemma therefore gives $\lambda\sim_{\mathcal K}uv$.

The~field $\eta=\partial_u-2u\partial_v$ annihilates $\phi_1=(u^2+v)/2$. Moreover, $\eta\phi_2=(G'(u)-2uB'(v))/2$ is divisible by $\lambda$, as is $\eta\phi_3$ by frontality. Thus $\eta$ is a~kernel field in the~sense of Theorem~\ref{thmShcherbackCriterion}. Since
\begin{align*}
\eta\lambda(0)=0,\qquad \eta^2\lambda(0)=-\frac32c\neq0,
\end{align*}
we have $\operatorname{ord}_0^\eta(\lambda)=2$.

For the~adapted target coordinate, put
\begin{align*}
Z(x,y,z)=\bigl((x,y,z)-\phi(0,w)\bigr)\cdot \nu(0,w),\qquad w=2x.
\end{align*}
Here $Z_z=1$ and $\dd Z(0)=\dd z$, so $(x,y,Z)$ is an~adapted coordinate system. The~integral curve of $\eta$ through $(0,w)$ is $(u,v)=(t,w-t^2)$. For $h_w(t)=Z\bigl(\phi(t,w-t^2)\bigr)$, frontality gives
\begin{align*}
h_w'(t)=t^3B'(w-t^2)-\frac{t^2}{2}G'(t),
\qquad h_w(0)=0.
\end{align*}
Hence, smoothly in $w$,
\begin{align*}
h_w(t)=\frac{B'(w)}4t^4-\frac{3c}{10}t^5+O(t^6).
\end{align*}
This has order at least four for every $w$, and exactly five for $w=0$ because $B'(0)=0$ and $c\neq0$. All conditions of Theorem~\ref{thmShcherbackCriterion} are satisfied, proving~(c).
\end{enumerate}
\end{proof}

When both generators have ordinary cusps with nonparallel tangent lines, $\Psi_{(\gamma,\beta)}$ has the~singularity described in Definition~\ref{defPseudoD4PSingularity} and Theorem~\ref{thm:PseudoD4PlusIAS}.

\begin{defn}
A~map-germ $\phi\colon \mathbb{R}^2\to\mathbb{R}^2$ has a~\textit{sharksfin singularity} at $p$ if it is $\mathcal{A}$-equivalent to the~map $(u,v)\mapsto (u^2+v^3,u^3+v^2)$ at the~origin.
\end{defn}

\begin{defn}
Following~\cite{Goo-opening}, a~smooth map-germ $\phi\colon (\mathbb{R}^2,0)\to\mathbb{R}^3$, written as $\phi=(q_1,q_2,z)$, is an~\textit{opening} of $q=(q_1,q_2)$ if there exist smooth function-germs $p_1,p_2$ such that $\dd z=p_1\,\dd q_1+p_2\,\dd q_2$. The~map-germ $q$ is called a~\textit{closing} of $\phi$.
\end{defn}

The~\textit{ramification module} $\mathcal R_q$ of $q$ consists of all heights $z$ satisfying this condition. It is a~module over the~ring of pullbacks of smooth function-germs by $q$.

\begin{defn}\label{defPseudoD4PSingularity}
A~frontal germ $\phi\colon (\mathbb{R}^2,0)\to(\mathbb{R}^3,0)$ has a~\textit{pseudo~$D_4^+$ singularity} at~$0$ if it is $\mathcal{A}$-equivalent to
\begin{align}\label{eq:pseudoD4plus6jet}
F_0(u,v)=\bigl(u^2+v^3,u^3+v^2,2u^5+5u^3v^3+2v^5\bigr).
\end{align}
\end{defn}

\begin{thm}\label{thm:pseudoD4PlusAsOpening}
Let $\phi\colon(\mathbb R^2,0)\to(\mathbb R^3,0)$ be a~smooth opening of a~sharksfin singularity. Assume that $\phi$ is not a~front at any point of its singular set in some neighbourhood of~$0$.
\begin{enumerate}[(i)]
\item The~map-germ $\phi$ is $\mathcal{A}$-equivalent to
\begin{align}
\label{eq:pre-normal-pseudo-D4plus}
(u,v)\mapsto
\Bigl(u^2+v^3,\ u^3+v^2,\ c\bigl(2u^5+5u^3v^3+2v^5\bigr)+h(u,v)\Bigr)
\end{align}
for some real $c$, with
\begin{align}
\label{eq:h-formula}
h(u,v)=u^2v^5A(v)+u^3v^5B(v)+u^5v^3C(u)+u^5v^2D(u)+u^4v^4E(u,v)+P(u)+Q(v),
\end{align}
where $A,B,C,D,P,Q$ are smooth one-variable germs, $E$ is a~smooth two-variable germ, and
\begin{align}\label{eq:diffEquationsPQ}
    P'(u)=2u^6C(u)+3u^7D(u),\qquad
Q'(v)=3v^7A(v)+2v^6B(v),\qquad P(0)=Q(0)=0.
\end{align}
In particular, $j^6h=0$.

\item\label{thm:MainTheoremii} If $c\neq0$ in~\eqref{eq:pre-normal-pseudo-D4plus}, then $\phi$ has a~pseudo~$D_4^+$ singularity. For the~fixed normalized closing $g(u,v)=(u^2+v^3,u^3+v^2)$, the~condition $c\ne0$ defines an~open dense subset of the~space of $5$-jets of heights $z$ realized by openings $(g,z)$ satisfying the~stated non-front hypothesis. Here the~jet space carries the~relative topology induced by the~finite-dimensional space of real-valued $5$-jets.
\end{enumerate}
\end{thm}

\begin{proof}
We prove~(i) and the~assertion about height jets in~(ii). The~smooth equivalence for $c\ne0$ is proved in Section~\ref{secAppendix}.

After changes of coordinates in the~source and the~first two target coordinates, we may assume that the~closing is
\begin{align*}
g(u,v)=\bigl(x(u,v),y(u,v)\bigr)=(u^2+v^3,u^3+v^2),
\end{align*}
and write $\phi=(x,y,z)$. Since
\begin{align*}
\dd x=2u\,\dd u+3v^2\,\dd v,\qquad
\dd y=3u^2\,\dd u+2v\,\dd v,
\end{align*}
we have
\begin{align*}
\dd x\wedge\dd y=uv(4-9uv)\,\dd u\wedge\dd v.
\end{align*}
Thus, near the~origin, the~singular set of $g$ is $S(g)=\{uv=0\}$. From $\dd z=a\,\dd x+b\,\dd y$ we obtain
\begin{align}\label{eq:zuzvabEquation}
    \partial_u z(u,v)=2u\, a(u,v)+3u^2b(u,v),\qquad
    \partial_v z(u,v)=3v^2 a(u,v)+2v\, b(u,v).
\end{align}

On $\{uv\neq0\}$, solving~\eqref{eq:zuzvabEquation} gives
\begin{align}
\label{eq:ab-formulas}
a=\frac{2v \partial_u z-3u^2\partial_v z}{uv(4-9uv)},\qquad
b=\frac{-3v^2\partial_u z+2u \partial_v z}{uv(4-9uv)}.
\end{align}
Consequently, $\phi$ is an~opening of $g$ if and only if
\begin{align}
\label{eq:opening-criterion}
\partial_u z\in(u),\qquad \partial_v z\in(v),
\end{align}
where $(u)$ and $(v)$ denote the~corresponding principal ideals of smooth germs. Indeed, necessity follows from $\dd z=a\,\dd x+b\,\dd y$, and sufficiency follows by cancelling $uv$ in~\eqref{eq:ab-formulas}. For an~opening, the~last row of $\dd\phi$ is a~smooth linear combination of the~first two rows, so $S(\phi)=S(g)$. The~regular locus $\{uv\ne0\}$ is dense. Consequently the~normal line on this set determines the~normal line of every smooth lift throughout a~neighbourhood of~$0$.

The~normal field $(-a,-b,1)$ gives the~projective lift $(\phi,[-a:-b:1])$. Along $u=0$ we have
\begin{align*}
\partial_u \phi(0,v)=0,\qquad
\partial_v \phi(0,v)=\bigl(3v^2,2v,\partial_v z(0,v)\bigr)\neq0
\quad\text{for }v\neq0.
\end{align*}
Hence the~lift is immersive at $(0,v)$, with $v\neq0$, if and only if $\bigl(\partial_u a(0,v),\partial_u b(0,v)\bigr)\neq(0,0)$. Similarly, along $v=0$, the~lift is immersive at $(u,0)$, with $u\neq0$, if and only if $\bigl(\partial_v a(u,0),\partial_v b(u,0)\bigr)\neq(0,0)$. Therefore, by smoothness, the~non-front condition on the~punctured singular branches is equivalent to
\begin{align}
\label{eq:not-front-criterion}
\partial_u a,\partial_u b\in(u),\qquad \partial_v a,\partial_v b\in(v).
\end{align}
These conditions also imply $\dd a(0)=\dd b(0)=0$. Together with $\dd\phi(0)=0$, this shows that the~lift is not immersive at the~origin either.

Under~\eqref{eq:opening-criterion}, condition~\eqref{eq:not-front-criterion} is equivalent to the~boundary identities
\begin{align*}
\partial_u z(u,0)&=\tfrac32u^2\partial_{vv} z(u,0)+\tfrac13u \partial_{vvv} z(u,0),\\
\partial_v z(0,v)&=\tfrac32v^2\partial_{uu} z(0,v)+\tfrac13v \partial_{uuu} z(0,v).
\end{align*}
Indeed, along $v=0$, differentiating~\eqref{eq:zuzvabEquation} and using $\partial_v z(u,0)=0$ gives
\begin{align*}
\partial_{vv}z=2b,\qquad \partial_{vvv}z=6a+4\partial_v b,\qquad 2\partial_v a+3u\partial_v b=0.
\end{align*}
The~difference between the~two sides of the~first boundary identity is therefore $-\tfrac43u\partial_v b(u,0)$. Its vanishing is equivalent to $\partial_v a(u,0)=\partial_v b(u,0)=0$ by continuity. The~other axis is treated in the~same way.

Write $z_{i,j}$ for the~coefficient of $u^iv^j$ in the~Taylor expansion of $z$. Comparing coefficients in the~boundary identities gives
\begin{align*}
z_{0,2}=z_{3,0},\quad z_{2,0}=z_{0,3},\quad
z_{3,2}=2z_{0,4},\quad z_{2,3}=2z_{4,0},\quad
5z_{0,5}=5z_{5,0}=3z_{2,2}+2z_{3,3}.
\end{align*}
Set
\begin{align*}
z_0(u,v)=2u^5+5u^3v^3+2v^5,\qquad
c=\frac{z_{3,3}-z_{2,2}}5,
\end{align*}
and define
\begin{align*}
\begin{aligned}
q(X,Y)={}&z_{0,0}+z_{2,0}X+z_{0,2}Y
+z_{4,0}X^2+z_{2,2}XY+z_{0,4}Y^2\\
&+(z_{6,0}-z_{0,4})X^3+z_{4,2}X^2Y
+z_{2,4}XY^2+(z_{0,6}-z_{4,0})Y^3.
\end{aligned}
\end{align*}
The~preceding relations give
\begin{align}
\label{eq:z6z33z22}
j^6z=j^6\bigl(q(x,y)+c z_0\bigr).
\end{align}

The~target coordinate change $(X,Y,Z)\mapsto\bigl(X,Y,Z-q(X,Y)\bigr)$ transforms $\phi$ into~\eqref{eq:pre-normal-pseudo-D4plus}, with
\begin{align*}
h(u,v)=z(u,v)-q\bigl(x(u,v),y(u,v)\bigr)-c z_0(u,v),
\qquad j^6h=0.
\end{align*}
Every smooth function of $x,y$ satisfies the~opening and non-front conditions. The~same holds for $z_0$, since
\begin{align*}
\dd z_0=5u^3\,\dd x+5v^3\,\dd y.
\end{align*}
For the~fixed closing $g$, the~coefficients $a,b$ in~\eqref{eq:ab-formulas} depend linearly on $z$, so the~opening and non-front conditions are linear in the~height. Thus $h$ satisfies both conditions. The~coefficient identities above give $c=(z_{5,0}-z_{2,2})/2$, a~linear functional on the~real vector space of $5$-jets of heights realized by this class. Adding $\varepsilon z_0$ to any such height preserves the~class and replaces $c$ by $c+\varepsilon$. Its zero set is therefore a~proper hyperplane. This proves the~relative openness and density in~(ii).

To recover the~exact expression for $h$, first observe that $\partial_u h(0,v)=\partial_v h(u,0)=0$. The~coefficients of $u^5$ and $v^5$ in its boundary identities satisfy
\begin{align}
\label{eq:ge7-jet}
6h_{6,0}=3h_{3,2}+2h_{4,3},\qquad 6h_{0,6}=3h_{2,3}+2h_{3,4}.
\end{align}
Since $j^6h=0$, we obtain $h_{4,3}=h_{3,4}=0$. Thus $\partial_{vv}h(u,0)$ and $\partial_{vvv}h(u,0)$ are divisible by $u^5$, and likewise $\partial_{uu}h(0,v)$ and $\partial_{uuu}h(0,v)$ by $v^5$. Subtracting the~Taylor polynomials of degree three transverse to the~two axes leaves a~smooth remainder divisible by $u^4v^4$, as $j^6h=0$ makes all mixed coefficients with both exponents at most three vanish. This gives~\eqref{eq:h-formula} with $P(u)=h(u,0)$ and $Q(v)=h(0,v)$. The~boundary identities now read
\begin{align}
P'(u)&=2u^6C(u)+3u^7D(u),
\label{eq:odeU}\\
Q'(v)&=3v^7A(v)+2v^6B(v).
\label{eq:odeV}
\end{align}
Together with $P(0)=Q(0)=0$, these are precisely~\eqref{eq:diffEquationsPQ}.
\end{proof}

We first give a~scalar criterion in normalized coordinates and an~explicit center-chord realization. Theorem~\ref{thm:PseudoD4PlusFrontalRecognition} below removes the~need to choose or normalize a~sharksfin closing. As in Ishikawa's criterion for Shcherbak singularities~\cite{GooRecognition}, a~condition along the~singular locus is essential.

\begin{cor}
\label{thm:PseudoD4PlusRecognitionRealization}
Let $\phi\colon(\mathbb R^2,0)\to(\mathbb R^3,0)$ be a~smooth opening of a~sharksfin singularity, and assume that $\phi$ is not a~front at any point of its singular set in some neighbourhood of $0$. Choose source coordinates and coordinates in the~first two target components for which
\begin{align*}
\phi(u,v)=\bigl(x(u,v),y(u,v),z(u,v)\bigr),\qquad
x(u,v)=u^2+v^3,\quad y(u,v)=u^3+v^2,
\end{align*}
and set
\begin{align*}
z_{i,j}:=\frac{1}{i!j!}\partial_u^i\partial_v^jz(0,0),
\qquad
c=\frac{z_{3,3}-z_{2,2}}5.
\end{align*}
The~three conditions below are equivalent.
\begin{enumerate}[(i)]
\item $\phi$ has a~pseudo~$D_4^+$ singularity.
\item $c\neq0$.
\item $z_{5,0}-z_{2,2}\neq0$.
\end{enumerate}
Moreover, every germ satisfying these conditions is smoothly $\mathcal A$-equivalent to the~center-chord improper affine sphere
\begin{align}
\label{eq:pseudoD4PolynomialRealization}
\Psi_0(u,v)=\left(u^2+v^3,u^3+v^2,
-u^2v^2+u^3v^3-\frac{u^5+v^5}{5}\right),
\end{align}
generated by $\gamma_0(u)=2(u^2,u^3)$ and $\beta_0(v)=2(v^3,v^2)$. Its singular set near~$0$ is $\{uv=0\}$. Its regular locus is dense, with affine normal~$e_3$.
\end{cor}

\begin{proof}
If $c\ne0$, Theorem~\ref{thm:pseudoD4PlusAsOpening}\textup{(ii)} gives smooth $\mathcal A$-equivalence to $F_0$ in~\eqref{eq:pseudoD4plus6jet}.

Conversely, if $c=0$, equation~\eqref{eq:z6z33z22} gives a~submersion $R(X,Y,Z)=Z-q(X,Y)$ with $j^5(R\circ\phi)=0$. The~existence of such a~submersion is invariant under smooth $\mathcal A$-equivalence because a~target diffeomorphism transports $R$ by composition with its inverse, and a~source diffeomorphism preserves the~vanishing jet. Suppose that $j^5(R\circ F_0)=0$ for a~submersion $R$. The~degree-two term $R_X(0)u^2+R_Y(0)v^2$ forces $R_X(0)=R_Y(0)=0$. The~degree-four terms then force the~quadratic part of $R(X,Y,0)$ to vanish, since $u^4,u^2v^2,v^4$ are linearly independent. The~degree-five term reduces to $2R_Z(0)(u^5+v^5)$, giving $R_Z(0)=0$. This contradicts submersivity and proves that~(i) is equivalent to (ii).

The~boundary identities used in~\eqref{eq:z6z33z22} give $5z_{5,0}=3z_{2,2}+2z_{3,3}$. Hence
\begin{align}
\label{eq:pseudoD4FifthJetCriterion}
c=\frac{z_{3,3}-z_{2,2}}5
=\frac{z_{5,0}-z_{2,2}}2.
\end{align}
This proves the~equivalence of~(ii) and~(iii).

For the~realization, substitute $\gamma_0$ and $\beta_0$ into~\eqref{eq:definitionf}, with base point $(0,0)$ and zero initial height. Since
\begin{align*}
\det\bigl(\beta_0(v),\gamma_0(u)\bigr)=4(u^3v^3-u^2v^2),\quad
\det\bigl(\gamma_0'(u),\gamma_0(u)\bigr)=-4u^4,\quad\text{and}\quad
\det\bigl(\beta_0'(v),\beta_0(v)\bigr)=4v^4,
\end{align*}
the~result is precisely~\eqref{eq:pseudoD4PolynomialRealization}. The~target diffeomorphism
\begin{align*}
T(X,Y,Z)=\left(X,Y,\frac52(Z+XY)\right)
\end{align*}
satisfies $T\circ\Psi_0=F_0$. Finally,
\begin{align*}
\det\bigl(\gamma_0'(u),\beta_0'(v)\bigr)=4uv(4-9uv).
\end{align*}
Proposition~\ref{PropSingIAS} identifies the~singular set near~$0$, and Theorem~\ref{thm:parameterizationIAS} gives the~claimed affine normal on the~regular locus.
\end{proof}

\begin{rem}
The~coefficient $c$ in~\eqref{eq:pseudoD4FifthJetCriterion} is independent of the~normalization of the~closing when the~height coordinate is fixed. Indeed, two normalizations differ by diffeomorphism germs $\sigma,\tau$ with $g\circ\sigma=\tau\circ g$. As $\sigma$ preserves the~union of the~singular axes, we may compose both $\sigma$ and $\tau$ on the~left with the~coordinate swap, if necessary, so that $\sigma$ preserves each axis. Then $\dd\sigma_0=\operatorname{diag}(a,b)$ and comparison of quadratic terms gives $\dd\tau_0=\operatorname{diag}(a^2,b^2)$. Comparing cubic terms in the~second component on $v=0$ and in the~first on $u=0$ gives $a^3=b^2$ and $b^3=a^2$. Thus $a=b=1$. In either ordering $j^5(z_0\circ\sigma)=j^5z_0$, while $q\circ g\circ\sigma$ is again a~function of $g$. Equation~\eqref{eq:z6z33z22} therefore gives the~same $c$. Rescaling the~height rescales $c$, and its nonvanishing is invariant under $\mathcal A$-equivalence by Corollary~\ref{thm:PseudoD4PlusRecognitionRealization}.

The~diffeomorphism $T$ in the~preceding proof is nonlinear. The~improper affine sphere realizing the~germ is~\eqref{eq:pseudoD4PolynomialRealization}. Theorem~\ref{thm:twoCuspCurvesPseudoD4} treats the~realization of two given singular-image curves.
\end{rem}

\begin{figure}[htbp]
\centering
\includegraphics[width=0.4\textwidth]{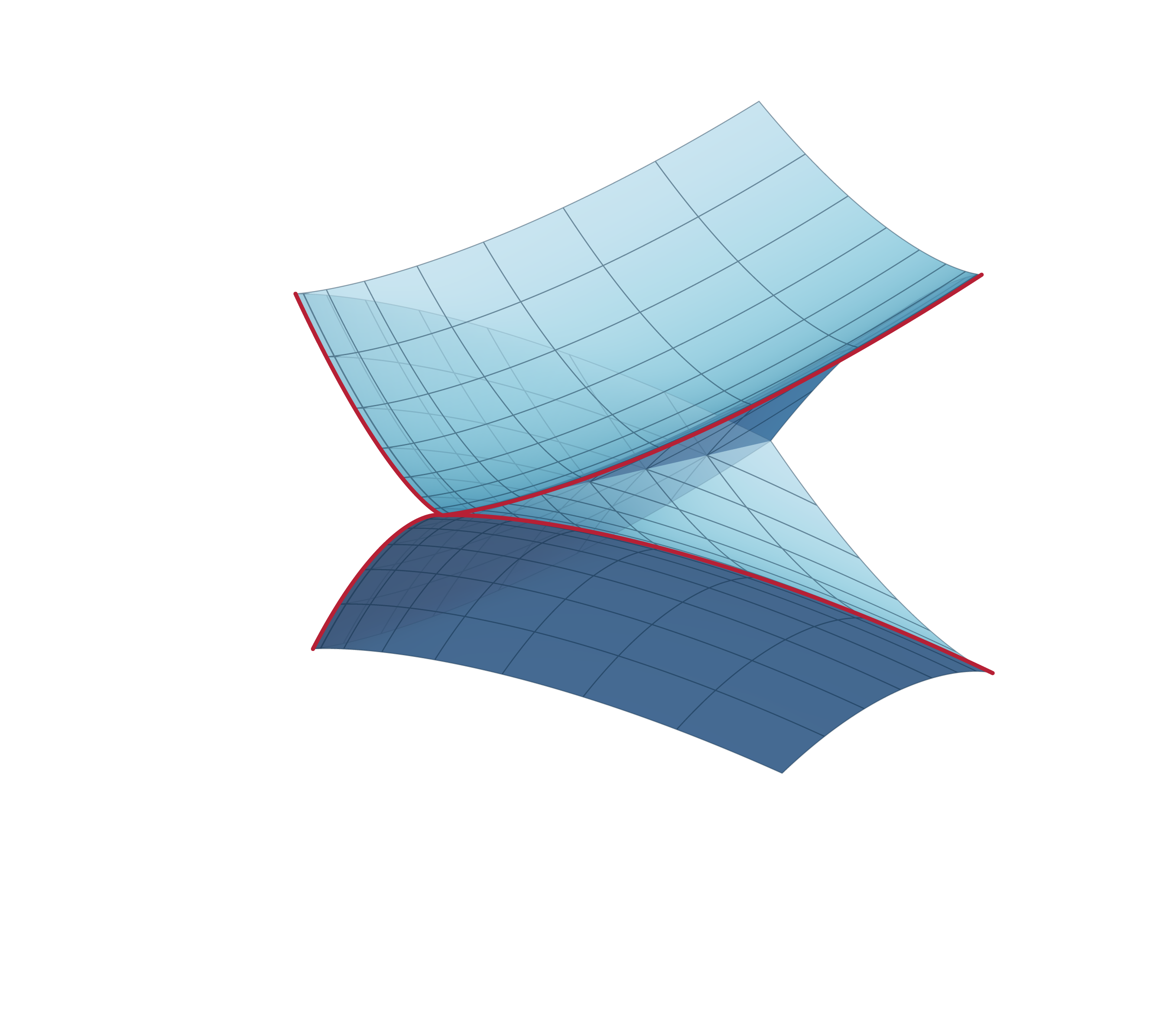}
\includegraphics[width=0.4\textwidth]{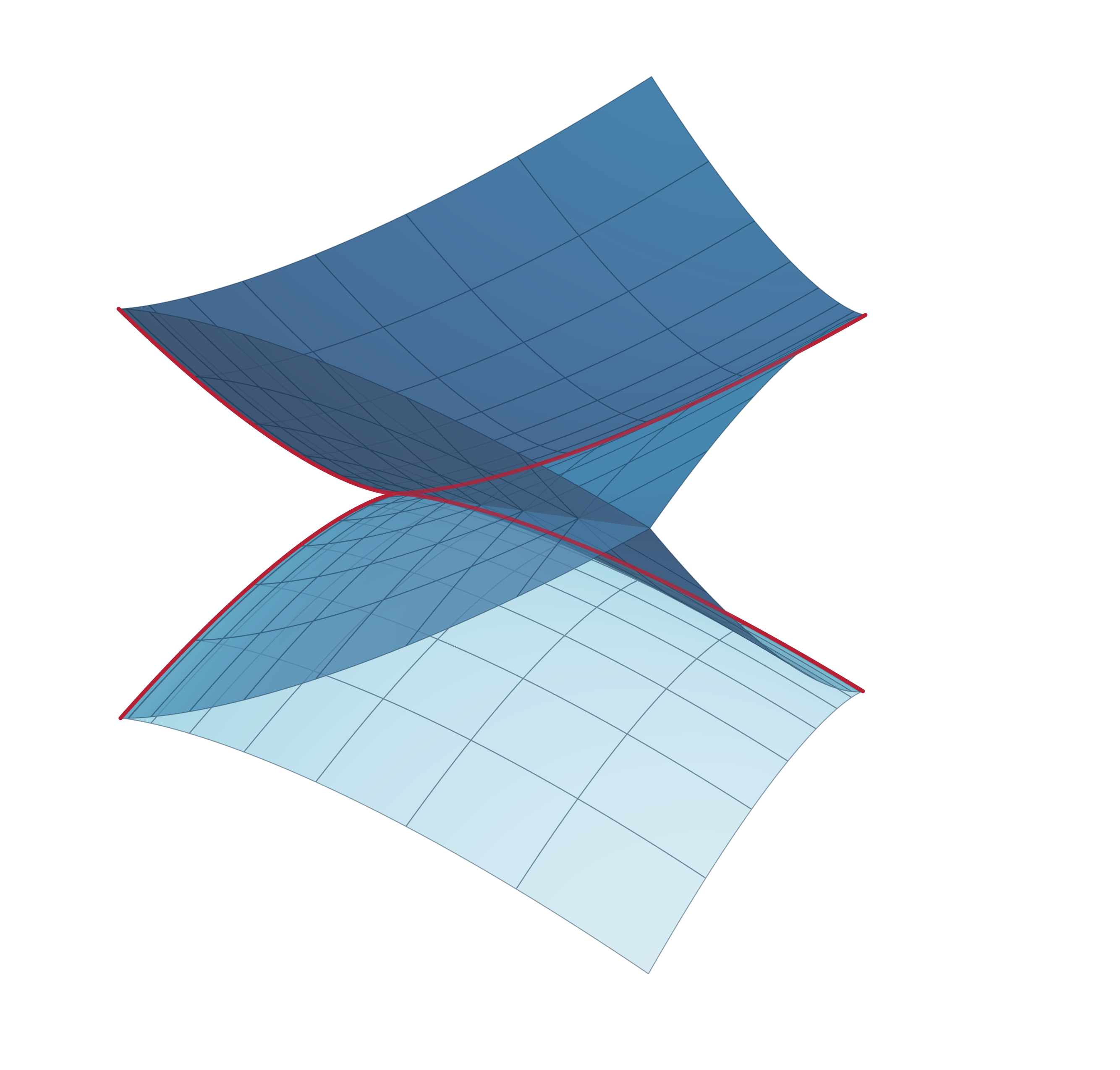}
\includegraphics[width=0.4\textwidth]{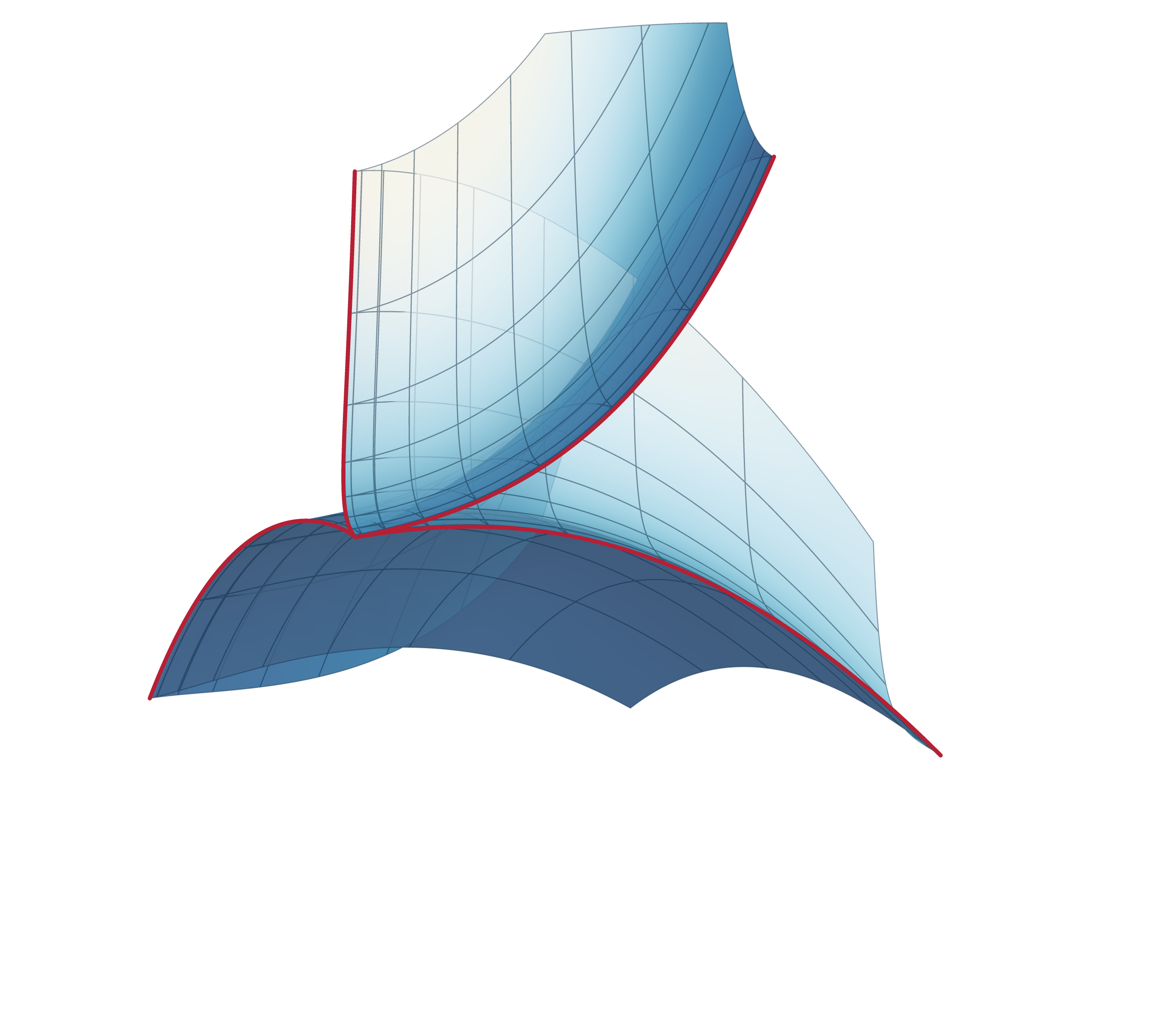}
\includegraphics[width=0.4\textwidth]{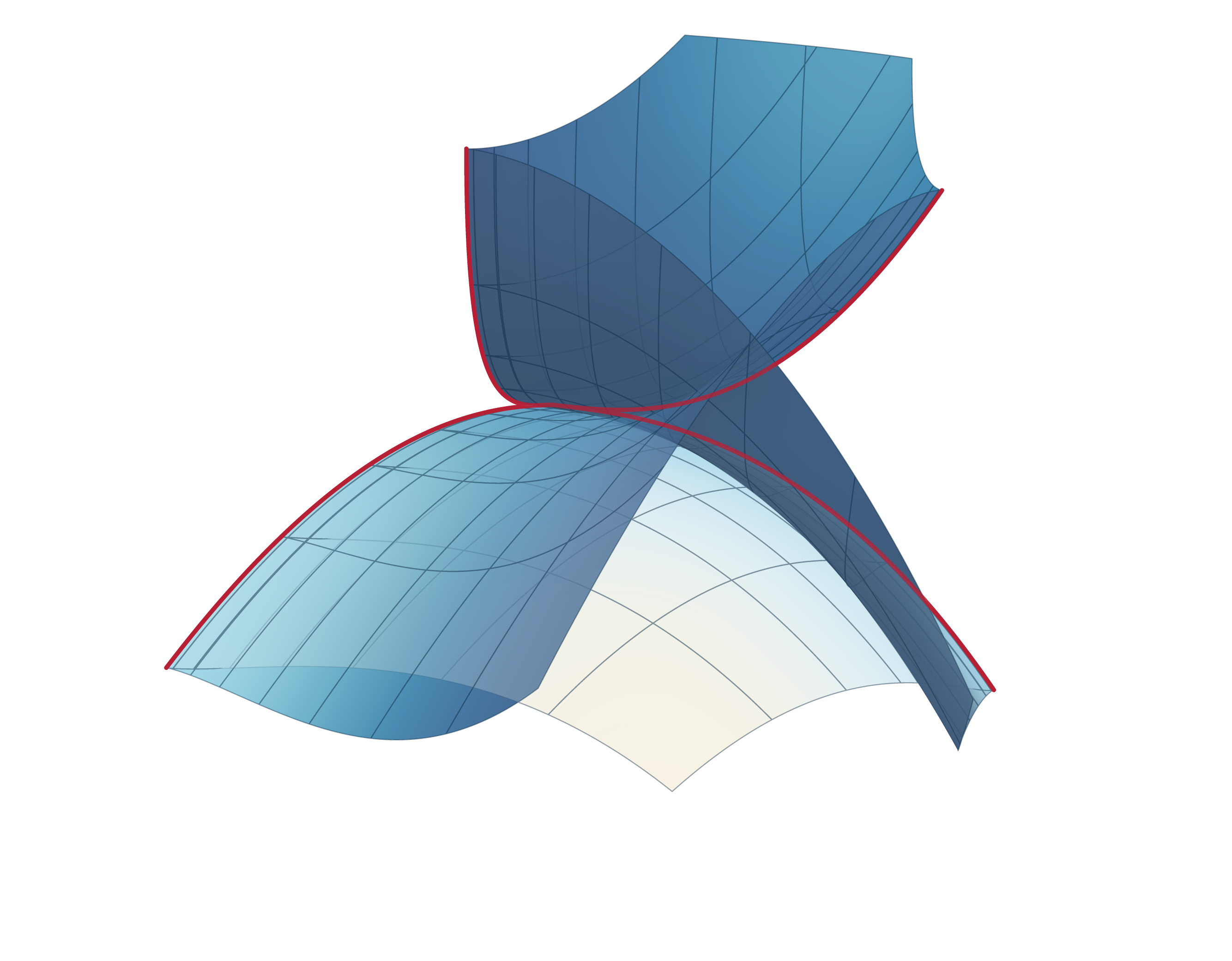}
\caption{$D_4^+$ singularities (top) and pseudo~$D_4^+$ singularities (bottom)}
\label{fig:d4pluspseudod4plus}
\end{figure}

\begin{rem}
To explain the~term \emph{pseudo~$D_4^+$}, compare~\eqref{eq:pseudoD4plus6jet} with the~$D_4^+$ germ~\cite{SajiCriteriaD4,SajiNormalFormD4} given by
\begin{align}\label{eq:D4plusSingNormalForm}
(u,v)\mapsto \bigl(u^2+v^3,\,u^3+v^2,\,u^3+v^3\bigr).
\end{align}
For an~arbitrary opening $(g,z)$ of the~normalized sharksfin, formula~\eqref{eq:ab-formulas} gives
\begin{align*}
\dd(a,b)_0=\tfrac32\operatorname{diag}\bigl(z_{3,0}-z_{0,2},z_{0,3}-z_{2,0}\bigr).
\end{align*}
Since $\dd(g,z)_0=0$, the~lift is immersive there precisely when both diagonal entries are nonzero. This is an~open dense condition on the~realizable height $3$-jets, as we can add arbitrary multiples of $u^3$ and $v^3$ to $z$. The~signed area density is $uv(4-9uv)\sqrt{1+a^2+b^2}$ for the~unit normal in the~direction $(-a,-b,1)$. Its Hessian has negative determinant at~$0$, so Saji's criterion~\cite[Theorem~1.1]{SajiCriteriaD4} gives type~$D_4^+$ whenever the~lift is immersive, in particular for~\eqref{eq:D4plusSingNormalForm}. Theorem~\ref{thm:pseudoD4PlusAsOpening}\textup{(ii)} gives the~corresponding genericity statement for the~class of openings that fail to be fronts along the~entire singular set.

In both models in Figure~\ref{fig:d4pluspseudod4plus}, the~images of the~two axes are ordinary cusps with independent limiting tangent directions. Their limiting osculating planes are spanned by the~second and third derivatives at the~origin. For~\eqref{eq:pseudoD4plus6jet} both planes coincide with the~limiting tangent plane $\{Z=0\}$, whereas for~\eqref{eq:D4plusSingNormalForm} the~two planes are distinct. The~punctured axes of~\eqref{eq:D4plusSingNormalForm} consist of nondegenerate singular points of a~front with transverse null direction, hence of $(2,3)$ cuspidal edges~\cite{SUY-Annals}. For~\eqref{eq:pseudoD4plus6jet} they carry $(2,5)$ cuspidal edges by~\eqref{eq:pseudoD4PolynomialRealization} and Theorem~\ref{thm25ShchConditions}.
\end{rem}

The~rank and Hessian conditions in Saji's criterion also hold for the~pseudo~$D_4^+$ model. Among frontals that fail to be fronts along their singular sets, these conditions alone cannot distinguish this model from the~planar opening $(u^2+v^3,u^3+v^2,0)$. For the~latter, $\lambda=uv(4-9uv)$ with normal $e_3$, but $c=0$.

We recall the~sharksfin criterion of Kabata and Saji~\cite{KSSharksfin}. An~\textit{identifier of singularities} of a~plane map $\phi$ is $\lambda=\rho\det\dd\phi$ with $\rho$ smooth and $\rho(0)\ne0$. At a~critical point~$0$ of $\lambda$, a~\textit{solution of the~Hesse quadric} is a~nonzero vector $w$ with $w^{\mathsf T}\operatorname{Hess}\lambda(0)\,w=0$.

\begin{thm}\label{thmSharksfinRecogn}
Let $\phi\colon (\mathbb{R}^2,0)\to(\mathbb{R}^2,0)$ be a~smooth map germ with $\dd\phi_0=0$ and let $\lambda$ be an~identifier of its singularities. Then $\phi$ has a~sharksfin singularity at~$0$ if and only if
\begin{align}\label{eq:sharksfinequations}
\det\operatorname{Hess}\lambda(0)<0,\qquad
\det\bigl(\eta_i^2\phi,\eta_i^3\phi\bigr)(0)\ne0\quad(i=1,2),
\end{align}
where $\eta_1(0)$ and $\eta_2(0)$ are any two linearly independent real solutions of the~Hesse quadric of $\lambda$, extended to smooth vector fields. The~first inequality ensures that these two directions exist.
\end{thm}

The~next theorem combines this criterion with Theorem~\ref{thm:pseudoD4PlusAsOpening}. The~sharksfin type of the~closing follows from the~first two conditions.

\begin{thm}
\label{thm:PseudoD4PlusFrontalRecognition}
Let $\phi\colon(\mathbb R^2,0)\to(\mathbb R^3,0)$ be a~smooth frontal with a~smooth unit normal field $\nu$. Assume that $\phi$ is not a~front at any point of its singular set in some neighbourhood of $0$. Choose positively oriented orthonormal target coordinates such that $\nu(0)=e_3$, write $\phi=(x,y,z)$, and set
\begin{align*}
\lambda(u,v)=\det\bigl(\partial_u \phi(u,v),\partial_v \phi(u,v),\nu(u,v)\bigr).
\end{align*}
Then $\phi$ has a~pseudo~$D_4^+$ singularity if and only if conditions~(i)--(iii) below hold.
\begin{enumerate}[(i)]
\item $\dd\phi_0=0$ and $\det\operatorname{Hess}\lambda(0)<0$.
\item For vector fields $\eta_1,\eta_2$ whose values at~$0$ are linearly independent solutions of the~Hesse quadric of $\lambda$ at~$0$, one has
\begin{align}
\label{eq:pseudoD4FrontalCuspTest}
\det\bigl(\eta_i^2\phi(0),\eta_i^3\phi(0),\nu(0)\bigr)\neq0,
\qquad i=1,2.
\end{align}
\item In the~real vector space of $5$-jets of functions on $(\mathbb R^2,0)$,
\begin{align}
\label{eq:pseudoD4FrontalJetTest}
j^5z\notin\operatorname{span}_{\mathbb R}
\bigl\{j^5(x^2),j^5(xy),j^5(y^2)\bigr\}.
\end{align}
\end{enumerate}
The~nonvanishing in~(ii) is independent of the~extensions of $\eta_i(0)$ to vector fields. In particular, constant fields in the~chosen source coordinates may be used. Under~(i)--(ii), condition~(iii) is equivalent to the~nonexistence of a~smooth germ $R\colon(\mathbb R^3,0)\to(\mathbb R,0)$ satisfying
\begin{align}
\label{eq:pseudoD4NoHypersurfaceJet}
\dd R(0)\neq0,\qquad j^5(R\circ\phi)=0.
\end{align}
Every germ satisfying~(i)--(iii) is smoothly $\mathcal A$-equivalent to~\eqref{eq:pseudoD4PolynomialRealization}.
\end{thm}

\begin{proof}
Since $\nu_3(0)=1$, we may restrict the~neighbourhood so that $\nu_3\neq0$. The~frontality condition gives
\begin{align}
\label{eq:pseudoD4ProjectionIdentities}
\dd z=-\frac{\nu_1}{\nu_3}\,\dd x-\frac{\nu_2}{\nu_3}\,\dd y,
\qquad
\det\dd g=\nu_3\lambda,\qquad g=(x,y).
\end{align}
Thus $\phi$ is an~opening of $g$. If~(i) holds, then $\lambda(0)=\dd\lambda(0)=0$ and
\begin{align*}
\operatorname{Hess}(\det\dd g)(0)=\operatorname{Hess}\lambda(0).
\end{align*}
Moreover, because $\nu(0)=e_3$ and the~projection to the~first two coordinates is linear,
\begin{align*}
\det\bigl(\eta_i^2g,\eta_i^3g\bigr)(0)
=\det\bigl(\eta_i^2\phi(0),\eta_i^3\phi(0),\nu(0)\bigr).
\end{align*}
Consequently,~(i)--(ii) imply that $g$ is a~sharksfin by Theorem~\ref{thmSharksfinRecogn}. Independence of the~extensions also follows directly. For $w=\eta_i(0)$ the~map $\dd^2g_0(w,\cdot)$ has determinant zero, since this determinant is the~coefficient of $t^2$ in $\det\dd g(tw)$. Changing the~extension changes $\eta_i^3g(0)$ by a~vector in its image, which also contains $\eta_i^2g(0)=\dd^2g_0(w,w)$. The~two-dimensional determinant is therefore unchanged.

We explain why the~test~(iii) can be checked before normalizing $g$. Source diffeomorphisms act invertibly on the~space of $5$-jets. For a~plane target diffeomorphism $h$ fixing $0$, write $h(X,Y)=L(X,Y)+O\bigl(\|(X,Y)\|^2\bigr)$, where $L$ is invertible. Since $x,y$ have source order at least two, the~quadratic products of the~components of $h(x,y)$ agree through source order five with the~corresponding products of the~components of $L(x,y)$. The~latter span the~same space as $j^5(x^2),j^5(xy),j^5(y^2)$. Hence~(iii) is unchanged by normalizing the~closing using source diffeomorphisms and target changes of the~form $(X,Y,Z)\mapsto(h(X,Y),Z)$.

For the~proof, we may therefore assume that $x(u,v)=u^2+v^3$ and $y(u,v)=u^3+v^2$. The~limiting tangent plane is still $\{Z=0\}$, so the~opening coefficients in~\eqref{eq:pseudoD4ProjectionIdentities} vanish at~$0$. In particular, $z_{2,0}=z_{0,2}=0$. The~boundary identities used in~\eqref{eq:z6z33z22}, together with the~non-front hypothesis, now give
\begin{align}
\label{eq:pseudoD4JetReduction}
j^5z=j^5\bigl(Ax^2+Bxy+Cy^2\bigr)+2c(u^5+v^5),
\qquad c=\frac{z_{5,0}-z_{2,2}}2,
\end{align}
for real constants $A,B,C$. The~degree-four parts of $x^2,xy,y^2$ are $u^4,u^2v^2,v^4$, respectively. These are linearly independent, and therefore~(iii) is equivalent to $c\neq0$. Corollary~\ref{thm:PseudoD4PlusRecognitionRealization} proves the~sufficiency of~(i)--(iii), including the~claimed smooth equivalence and realization.

We next verify the~intrinsic interpretation~\eqref{eq:pseudoD4NoHypersurfaceJet}. Under~(i)--(ii) and the~non-front hypothesis, the~normalization above shows that $z$ has source order at least four and that $j^2x,j^2y$ are linearly independent. These properties hold in the~original adapted coordinates as well. If~(iii) fails, take $R=Z-AX^2-BXY-CY^2$ with suitable constants. Conversely, if~\eqref{eq:pseudoD4NoHypersurfaceJet} holds, its degree-two part forces $R_X(0)=R_Y(0)=0$, so $R_Z(0)\neq0$. Taylor expansion then gives
\begin{align*}
j^5(R\circ\phi)=R_Z(0)\,j^5z+j^5\bigl(Q_2(x,y)\bigr),
\end{align*}
where $Q_2$ is the~homogeneous quadratic part of $R(X,Y,0)$. Terms involving $XZ,YZ,Z^2$, or three horizontal factors have source order at least six. Thus~(iii) fails. Existence of such an~$R$ is invariant under smooth $\mathcal A$-equivalence, by composing with the~inverse target diffeomorphism and pulling back by the~source diffeomorphism.

For necessity, consider first the~model $F_0$ in~\eqref{eq:pseudoD4plus6jet}, with its unit normal obtained from $(-5u^3,-5v^3,1)$. Its signed area density has Hessian determinant $-16$ at~$0$. With $\eta_1=\partial_u$ and $\eta_2=\partial_v$, the~two determinants in~(ii) are $12$ and $-12$. Its height has $5$-jet $2(u^5+v^5)$, so the~independence of the~three degree-four monomials above verifies~(iii).

Now let $\phi$ be smoothly $\mathcal A$-equivalent to $F_0$. Rank zero is preserved by $\mathcal A$-equivalence. The~signed area density changes by a~nowhere-zero factor and a~source diffeomorphism, so its Hessian determinant remains negative at this critical point. The~source diffeomorphism also transports the~Hesse directions. Since $\dd F_0(0)=0$, a~target diffeomorphism acts on second and third directional derivatives at~$0$ by its invertible linear differential. For $F_0$ these derivative vectors lie in the~limiting tangent plane, so their independence, and thus the~nonvanishing in~(ii), is preserved. Once~(i) and~(ii) hold for $\phi$, the~intrinsic interpretation~\eqref{eq:pseudoD4NoHypersurfaceJet} transports~(iii) from $F_0$ to $\phi$. This establishes necessity.
\end{proof}

\begin{rem}
Under~(i)--(ii) and the~non-front hypothesis of Theorem~\ref{thm:PseudoD4PlusFrontalRecognition}, the~three jets $j^5(x^2)$, $j^5(xy)$, $j^5(y^2)$ are linearly independent. Condition~\eqref{eq:pseudoD4FrontalJetTest} therefore holds precisely when the~matrix whose columns are the~coefficient vectors of these three jets and $j^5z$ has rank four. The~coordinates need only be adapted to $\nu(0)$. Equivalently, no local defining function of a~smooth surface through $0$ vanishes through order five upon composition with $\phi$.
\end{rem}

\begin{rem}
The~order five is optimal for recognition based on the~jet of $\phi$ alone within this class. Indeed, $F_0$ and the~planar opening
\begin{align*}
F_{\mathrm{pl}}(u,v)=(u^2+v^3,u^3+v^2,0)
\end{align*}
have identical $4$-jets. Neither is a~front at any singular point, and both satisfy~(i)--(ii), but only $F_0$ has a~pseudo~$D_4^+$ singularity.

The~non-front hypothesis along the~singular set is essential and cannot be checked on any finite jet at~$0$. Indeed, for arbitrarily large integers $m\geqslant3$, replacing $z_0$ by $z_0+u^mv^3$ preserves the~opening condition and the~$(m+2)$-jet of $F_0$. Yet~\eqref{eq:ab-formulas} gives $\partial_v b(u,0)=\tfrac32u^m$, so the~perturbed opening is a~front at every nearby $(u,0)$ with $u\ne0$. It is therefore not $\mathcal A$-equivalent to $F_0$.
\end{rem}

We now apply the~criterion to center-chord improper affine spheres.

\begin{thm}\label{thm:PseudoD4PlusIAS}
Let $\gamma$ and $\beta$ be smooth planar curves with ordinary cusps at $u_0$ and $v_0$, respectively. If their limiting tangent lines are nonparallel, equivalently $\det\bigl(\gamma''(u_0),\beta''(v_0)\bigr)\neq0$, then $\Psi_{(\gamma,\beta)}$ has a~pseudo~$D_4^+$ singularity at $(u_0,v_0)$.
\end{thm}
\begin{proof}
Translate the~source point to $0$. By Lemma~\ref{lem:generatorAffineChanges} we may translate the~two ordinary cusps to $0$ and send their second derivatives to $(4,0)$ and $(0,4)$ by a~common linear isomorphism. The~one-dimensional Morse lemma applied separately to the~first component of $\gamma$ and the~second component of $\beta$ then gives
\begin{align*}
\gamma(u)=2\bigl(u^2,G(u)\bigr),\qquad \beta(v)=2\bigl(B(v),v^2\bigr),
\end{align*}
where $G(u)=pu^3+O(u^4)$, $B(v)=av^3+O(v^4)$, and $ap\neq0$. Choose the~initial height to be zero and write $\phi=\Psi_{(\gamma,\beta)}=(x,y,z)$. Its planar components and affine conormal are
\begin{align*}
x(u,v)=u^2+B(v),\qquad y(u,v)=G(u)+v^2,\qquad
N=\bigl(v^2-G(u),u^2-B(v),1\bigr),
\end{align*}
respectively. We apply Theorem~\ref{thm:PseudoD4PlusFrontalRecognition} with $\nu=N/\|N\|$, so $\nu(0)=e_3$.

Since
\begin{align*}
\det\dd(x,y)=4uv-B'(v)G'(u)=uv\,U(u,v),\qquad U(0,0)=4,
\end{align*}
for a~smooth function $U$, the~singular set near~$0$ is $\{uv=0\}$ and the~regular locus is dense. On each singular axis one generator derivative vanishes, so Proposition~\ref{prop:frontFromGenerators} shows that $\phi$ fails to be a~front there. Moreover, $\dd\phi_0=0$ and
\begin{align*}
\lambda=\bigl(4uv-B'(v)G'(u)\bigr)\|N\|,
\qquad \det\operatorname{Hess}\lambda(0)=-16.
\end{align*}
The~Hesse directions are $\partial_u,\partial_v$, and
\begin{align*}
\det(\phi_{uu},\phi_{uuu},e_3)(0)=12p\neq0,
\qquad
\det(\phi_{vv},\phi_{vvv},e_3)(0)=-12a\neq0.
\end{align*}
Thus conditions~(i)--(ii) of Theorem~\ref{thm:PseudoD4PlusFrontalRecognition} hold.

For condition~(iii), the~height formula~\eqref{eq:definitionf} gives directly
\begin{align}\label{eq:proofPseudoDPlusPsiEquation}
j^5z=-u^2v^2-\frac p5u^5-\frac a5v^5,
\qquad
j^5(xy)=u^2v^2+pu^5+av^5.
\end{align}
If $j^5z=A\,j^5(x^2)+C\,j^5(xy)+D\,j^5(y^2)$, comparison of the~degree-four terms forces $A=D=0$ and $C=-1$. This contradicts
\begin{align*}
j^5(z+xy)=\frac45(pu^5+av^5)\neq0.
\end{align*}
This proves~(iii), and the~claim follows from Theorem~\ref{thm:PseudoD4PlusFrontalRecognition}.
\end{proof}

\begin{figure}[!t]
\centering
\includegraphics[width=0.69\textwidth]{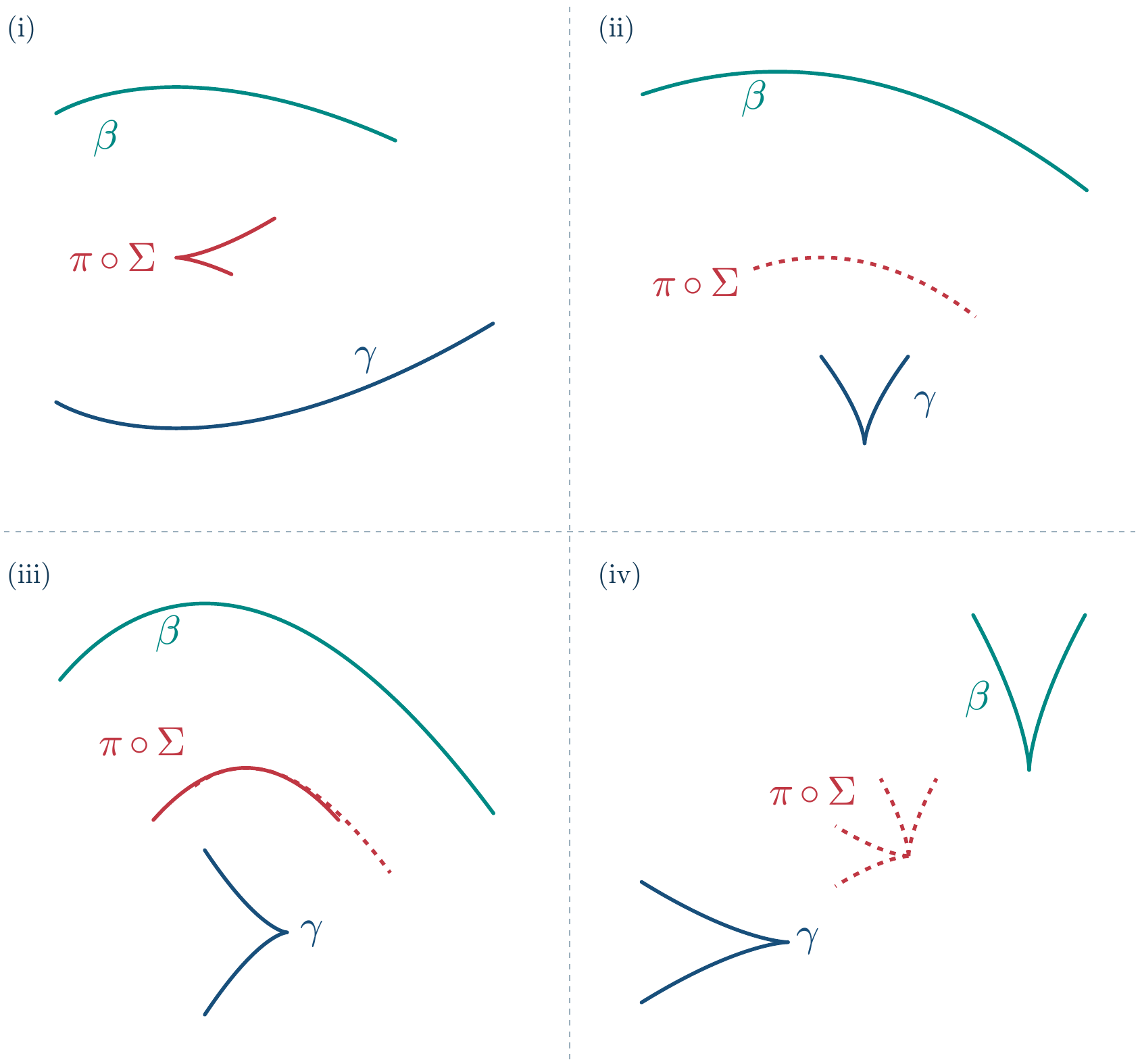}
\caption{The~generators $\gamma$ and $\beta$ and their Wigner caustic, the~planar projection of the~singular image}
\label{fig:singularitiesOfIASfromGenerators}
\end{figure}

We summarize the~classification in terms of the~generators. At an~ordinary cusp the~tangent line always means the~limiting tangent line.

\begin{thm}\label{thm:AllSingularitiesFromGenerators}
Let $\Psi_{(\gamma,\beta)}$ be a~center-chord improper affine sphere. The~following criteria at $(u_0,v_0)$ are necessary and sufficient. In~\textup{(ii)} and~\textup{(iii)} the~conditions on the~generators are understood up to interchange.
\begin{enumerate}[(i)]
\item For a~$(2,3)$ cuspidal edge or a~swallowtail, both generators must be regular with parallel tangent lines and at least one nonzero curvature. Under these conditions, restrict the~midpoint map to the~local curve of parallel pairs. The~singularity is a~$(2,3)$ cuspidal edge if and only if this parametrized branch of the~Wigner caustic is regular, and a~swallowtail if and only if it has an~ordinary cusp.
\item The~singularity is a~$(2,5)$ cuspidal edge if and only if $\gamma$ has an~ordinary cusp, $\beta$ is regular, and their tangent lines are nonparallel.
\item The~singularity is a~Shcherbak singularity if and only if $\gamma$ has an~ordinary cusp, $\beta$ is regular with nonzero curvature, and their tangent lines are parallel.
\item The~singularity is a~pseudo~$D_4^+$ singularity if and only if both generators have ordinary cusps with nonparallel tangent lines.
\end{enumerate}
\end{thm}
\begin{proof}
By~\eqref{eq:definitionf}, interchanging the~generators swaps the~source coordinates and reverses the~height up to an~additive constant, preserving the~$\mathcal A$-class. Translate the~parameters to the~origin and put $D(u,v)=\det\bigl(\gamma'(u),\beta'(v)\bigr)$. The~signed area density is a~unit times $D$. A~target diffeomorphism $T$ transforms a~unit normal $\mathbf n$ by applying $(\dd T)^{-\mathsf T}$ and normalizing. This invertible change of the~lift preserves the~front property, and the~area density is multiplied by the~unit $\det(\dd T)\|(\dd T)^{-\mathsf T}\mathbf n\|$. Under a~source change the~density is pulled back and multiplied by the~Jacobian determinant. Thus we can test nondegeneracy and the~sign of the~Hessian determinant at a~critical zero using $D$.

For~\textup{(i)}, a~$(2,3)$ cuspidal edge and a~swallowtail are nondegenerate singularities of fronts. Thus both generators are regular by Proposition~\ref{prop:frontFromGenerators}. Parallelism follows from $D=0$, and $\dd D\ne0$ excludes simultaneous inflections. Suppose now that the~stated generator conditions hold, with $\kappa_\beta\ne0$ after interchanging the~generators if necessary. Then $\dd D\ne0$ and Proposition~\ref{prop:frontFromGenerators} gives a~front. Use arc lengths $s,t$ and put $\varepsilon=\sgn(\gamma_s\cdot\beta_t)$ at the~given pair. Along the~parallel-pair locus the~tangent angles differ by a~constant multiple of $\uppi$. Thus the~locus is a~graph $t=t(s)$ with $t'\kappa_\beta=\kappa_\gamma$. Its midpoint branch satisfies
\begin{align*}
m'&=a\gamma_s,\qquad a=\frac{1+\varepsilon t'}2,&
\det\bigl((1,t'),(1,-\varepsilon)\bigr)&=-2\varepsilon a.
\end{align*}
The~last determinant compares the~singular and null directions. By the~front criteria~\cite[Proposition~4.2]{MarcosIAS}, a~nonzero value characterizes a~$(2,3)$ cuspidal edge and a~simple zero characterizes a~swallowtail. At a~zero of $a$ we have $t'=-\varepsilon$, so $\kappa_\gamma\ne0$ and $\det(m'',m''')=2(a')^2\kappa_\gamma$. This proves both equivalences.

Sufficiency in~\textup{(ii)--(iv)} follows from Theorems~\ref{thm25ShchConditions} and~\ref{thm:PseudoD4PlusIAS}. For necessity in~\textup{(ii)} and~\textup{(iii)}, the~map has rank one and is not a~front at the~origin. Hence we may assume $\gamma'(0)=0$ and $\beta'(0)\ne0$ by Proposition~\ref{prop:frontFromGenerators}.

At a~$(2,5)$ cuspidal edge, $\dd D\ne0$ and $D_v=0$, so $D_u=\det(\gamma'',\beta')\ne0$ at the~origin. The~normalization in the~proof of Theorem~\ref{thm25ShchConditions}\textup{(b)} therefore applies with $G(u)=cu^3+O(u^4)$, now allowing $c=0$. The~same choice of $\widetilde{\eta}$ gives $-36c$ in~\eqref{(2,5)cuspedge2}. By necessity in Theorem~\ref{thm25CuspCriterion}, $c\ne0$, so $\gamma$ has an~ordinary cusp.

At a~Shcherbak singularity, $\dd D=0$ and $\det\operatorname{Hess}D<0$ by the~normal form. Since $D_{vv}=0$, we have $D_{uv}=\det(\gamma'',\beta'')\ne0$. Together with $D_u=0$ this gives $\gamma''\ne0$ parallel to $\beta'$ and $\kappa_\beta\ne0$. In the~normal form the~kernel line is transverse to both singular branches. This property is preserved by $\mathcal A$-equivalence. Here the~kernel is spanned by $\partial_u$, so the~quadratic part of $D$ does not vanish on $\partial_u$. Hence $D_{uu}=\det(\gamma''',\beta')\ne0$, proving that $\gamma$ has an~ordinary cusp.

Finally, at a~pseudo~$D_4^+$ singularity both generator derivatives vanish by rank zero. Since $D_{uu}=D_{vv}=0$, the~negative Hessian determinant implies $D_{uv}=\det(\gamma'',\beta'')\ne0$. The~singular branches are the~axes, as $D$ is $uv$ times a~unit. On each axis the~second and third derivatives of the~restricted map at zero are independent, as in~\eqref{eq:pseudoD4plus6jet}. This property is invariant under reparametrizations and target diffeomorphisms because the~first derivative vanishes. Both vectors lie in $\nu(0)^\perp$ by differentiation of the~normality identity, since $\dd\nu(0)=0$ by~\eqref{eq:conormal}. Horizontal projection is injective on this plane because $\nu_3=1$, so both generators have ordinary cusps.
\end{proof}

Figure~\ref{fig:singularitiesOfIASfromGenerators} illustrates cases~(i)--(iv) in order, with an~ordinary cusp of the~Wigner caustic in panel~(i). Here $\Sigma$ parametrizes the~singular image and $\pi\circ\Sigma$ traces its planar projection. The~dashed portions of the~projected branches correspond to $(2,5)$ cuspidal edges.

\section{Reconstruction from a Singular Curve}\label{sec:construction}

\subsection{Generic Singularities for Admissible Curves}

Throughout this section, $I$ is an~interval with nonempty interior. At an~endpoint, smoothness and derivatives are understood via local smooth extensions. For $\alpha\in C^\infty(I,\mathbb R^3)$, recall that $\pi\circ\alpha=(\alpha_1,\alpha_2)$ and
\begin{align*}
\Delta_\alpha&=\det\bigl(\alpha',\alpha'',e_3\bigr)
=\det\bigl((\pi\circ\alpha)',(\pi\circ\alpha)''\bigr),\\
\tau_\alpha&=\det\bigl(\alpha',\alpha'',\alpha'''\bigr).
\end{align*}

\begin{defn}
A~smooth curve $\alpha\colon I\to\mathbb R^3$ is \textit{admissible} if $\Delta_\alpha$ is nowhere zero on~$I$. We denote the~set of such curves by $\mathcal A$.
\end{defn}

To locate the~singularities of the~two generators, we shall use the~functions
\begin{align*}
\sigma_{\alpha,\gamma}(t)&=\Delta_\alpha(t)^2-\tau_\alpha(t),\qquad
\sigma_{\alpha,\beta}(t)=\Delta_\alpha(t)^2+\tau_\alpha(t).
\end{align*}

\begin{prop}\label{prop:BetaGammaCondDependentAlpha}
Let $\alpha\in C^{\infty}(I,\mathbb R^3)$ be admissible. There is a~unique ordered pair of smooth planar generators $(\gamma,\beta)$ on $I$ for which the~center-chord map $\Psi^\alpha=\Psi_{(\gamma,\beta)}$, written in the~variables $(u,v)$, has $(t,t)$ in its singular set for every $t\in I$ and satisfies $\Psi^\alpha(t,t)=\alpha(t)$ after height normalization at one point of the~diagonal. The~generators are
\begin{align}
\label{eq:gammaequation}\gamma(t)&=(\pi\circ\alpha)(t)-\frac{\Bigl(-\det\bigl(\alpha'(t),\alpha''(t),e_2\bigr),\det\bigl(\alpha'(t),\alpha''(t),e_1\bigr)\Bigr)}{\Delta_\alpha(t)},\\
\label{eq:betaequation}\beta(t)&=(\pi\circ\alpha)(t)+\frac{\Bigl(-\det\bigl(\alpha'(t),\alpha''(t),e_2\bigr),\det\bigl(\alpha'(t),\alpha''(t),e_1\bigr)\Bigr)}{\Delta_\alpha(t)}.
\end{align}
More generally, suppose that $\alpha(t)=\Psi_{(\gamma_*,\beta_*)}(u(t),v(t))$ for a~smooth curve in the~singular set of a~center-chord map. Then~\eqref{eq:gammaequation}--\eqref{eq:betaequation} recover $\gamma_*\circ u$ and $\beta_*\circ v$. If $t_0\in I^\circ$ and $u'(t_0)v'(t_0)\ne0$, these traces determine both generator germs up to separate local reparametrizations. At an~endpoint, the~same conclusion holds for the~one-sided germs on the~sides visited by the~trace.

For each $t_0\in I$ we have the~following criteria.
\begin{itemize}
\item The~generator $\gamma$ is singular at $t_0$ if and only if
\begin{align}
\label{eq:gammaSingularCondition}\sigma_{\alpha,\gamma}(t_0)=0.
\end{align}
At such a~point, $\gamma$ has an~ordinary cusp if and only if $\sigma'_{\alpha,\gamma}(t_0)\ne0$. At a~regular point its signed curvature is
\begin{align}
\label{eq:kappaForGamma}\kappa_\gamma(t_0)=\frac{\Delta_\alpha(t_0)^3}{\bigl|(\pi\circ\alpha)'(t_0)\bigr|^3\,|\sigma_{\alpha,\gamma}(t_0)|}.
\end{align}
\item The~generator $\beta$ is singular at $t_0$ if and only if
\begin{align}
\label{eq:betaSingularCondition}\sigma_{\alpha,\beta}(t_0)=0.
\end{align}
At such a~point, $\beta$ has an~ordinary cusp if and only if $\sigma'_{\alpha,\beta}(t_0)\ne0$. At a~regular point its signed curvature is
\begin{align}
\label{eq:kappaForBeta}\kappa_\beta(t_0)=\frac{\Delta_\alpha(t_0)^3}{\bigl|(\pi\circ\alpha)'(t_0)\bigr|^3\,|\sigma_{\alpha,\beta}(t_0)|}.
\end{align}
\end{itemize}
\end{prop}
\begin{proof}
Put $W=\alpha'\times\alpha''$, write $W/\Delta_\alpha=(n,1)$, and let $J(a,b)=(-b,a)$. The~formulas for the~proposed generators read $\gamma=\pi\circ\alpha-Jn$ and $\beta=\pi\circ\alpha+Jn$. Since $W'=\alpha'\times\alpha'''$, the~vector triple product gives $W\times W'=\tau_\alpha\alpha'$. Also $W\times W'=\Delta_\alpha^2(n,1)\times(n',0)$, so its horizontal projection is $\Delta_\alpha^2Jn'$. Hence
\begin{align}
\label{eq:dbetadgammaEquations}
\gamma'(t)=\frac{\sigma_{\alpha,\gamma}(t)}{\Delta_\alpha(t)^2}(\pi\circ\alpha)'(t),\qquad
\beta'(t)=\frac{\sigma_{\alpha,\beta}(t)}{\Delta_\alpha(t)^2}(\pi\circ\alpha)'(t).
\end{align}
Thus $\det(\gamma'(t),\beta'(t))=0$, so the~entire diagonal is singular. Its horizontal projection is $\pi\circ\alpha$. By~\eqref{eq:dfdu}, the~height along it has derivative $\det\bigl((\pi\circ\alpha)',-Jn\bigr)=-(\pi\circ\alpha)'\cdot n=\alpha_3'$, since $W\cdot\alpha'=0$. Matching the~height at one point therefore gives $\Psi^\alpha(t,t)=\alpha(t)$ throughout $I$.

To prove uniqueness, consider any singular trace as in the~statement and set $g=\gamma_*\circ u$, $b=\beta_*\circ v$, and $Q=(g-b)/2$. Then $\pi\circ\alpha=(g+b)/2$, and the~canonical conormal along the~trace is $N=(JQ,1)$ by~\eqref{eq:conormal}. The~singularity condition gives $\det(g',b')=0$. Hence $\alpha'\cdot N'=-\det\bigl((\pi\circ\alpha)',Q'\bigr)=\det(g',b')/2=0$. Differentiating $\alpha'\cdot N=0$ gives $\alpha''\cdot N=0$. As $\Delta_\alpha\ne0$ and $N_3=1$, these two equations force $N=W/\Delta_\alpha$. Thus $Q=-Jn$, $g=\pi\circ\alpha-Jn$, and $b=\pi\circ\alpha+Jn$. Taking $u(t)=v(t)=t$ proves uniqueness in the~fixed center-chord coordinates. The~reparametrization assertion follows from the~inverse function theorem, restricted at an~endpoint to the~side covered by the~trace.

Finally $\Delta_\alpha=\det\bigl((\pi\circ\alpha)',(\pi\circ\alpha)''\bigr)\ne0$. Writing $\gamma'=a(\pi\circ\alpha)'$ in~\eqref{eq:dbetadgammaEquations}, we have $\det(\gamma',\gamma'')=a^2\Delta_\alpha$. At a~zero of $a$, we have $\det(\gamma'',\gamma''')=2(a')^2\Delta_\alpha$, so the~ordinary cusp condition is precisely $a'\ne0$ there. At a~regular point, division by $|\gamma'|^3$ gives~\eqref{eq:kappaForGamma}. The~same calculations for $\beta$ give~\eqref{eq:betaSingularCondition} and~\eqref{eq:kappaForBeta}.
\end{proof}

\begin{cor}
If $\alpha$ is admissible, then its horizontal projection has nowhere vanishing curvature, $\alpha$ has no inflection points, and neither generator has an~inflection point on its regular locus.
\end{cor}

\begin{rem}\label{rem:reconstructionWithoutShcherbak}
Consider the~analytic closed curve
\begin{align}
\label{eq:remReconstrWithoutShcherbakAlfa}\alpha(t)=\left(\cos t,\sin t,\frac17\sin 2t\right),
\qquad t\in\mathbb{R}.
\end{align}
We have
\begin{align*}
\det\bigl(\alpha'(t),\alpha''(t),e_3\bigr)=1,\qquad
\det\bigl(\alpha'(t),\alpha''(t),\alpha'''(t)\bigr)=-\frac67\cos 2t.
\end{align*}
Hence Mil\'an's cuspidal-edge criterion in Theorem~\ref{thm:MilanIntro}\textup{(i)} holds along the~entire prescribed curve. The~generators obtained from Proposition~\ref{prop:BetaGammaCondDependentAlpha} are
\begin{align*}
\gamma(t)=\frac{1}{7}\bigl(4\cos t+\cos 3t,\;10\sin t+\sin 3t\bigr)\quad\text{and}\quad
\beta(t)=\frac{1}{7}\bigl(10\cos t-\cos 3t,\;4\sin t-\sin 3t\bigr).
\end{align*}
They are shown in Figure~\ref{fig:exampleWithoutShcherbak}, together with the~projection $\pi\circ\alpha$. Their derivatives satisfy
\begin{align*}
\gamma'(t)=\left(1+\frac67\cos 2t\right)(-\sin t,\cos t),\qquad
\beta'(t)=\left(1-\frac67\cos 2t\right)(-\sin t,\cos t).
\end{align*}
The~generators are everywhere regular. Their tangents are nonparallel on a~dense subset of the~parameter plane. The~reconstructed improper affine sphere has no $(2,5)$ cuspidal edges, Shcherbak singularities, or pseudo~$D_4^+$ singularities anywhere in its parameter domain.

\begin{figure}[htbp]
\centering
\includegraphics[width=0.4\textwidth]{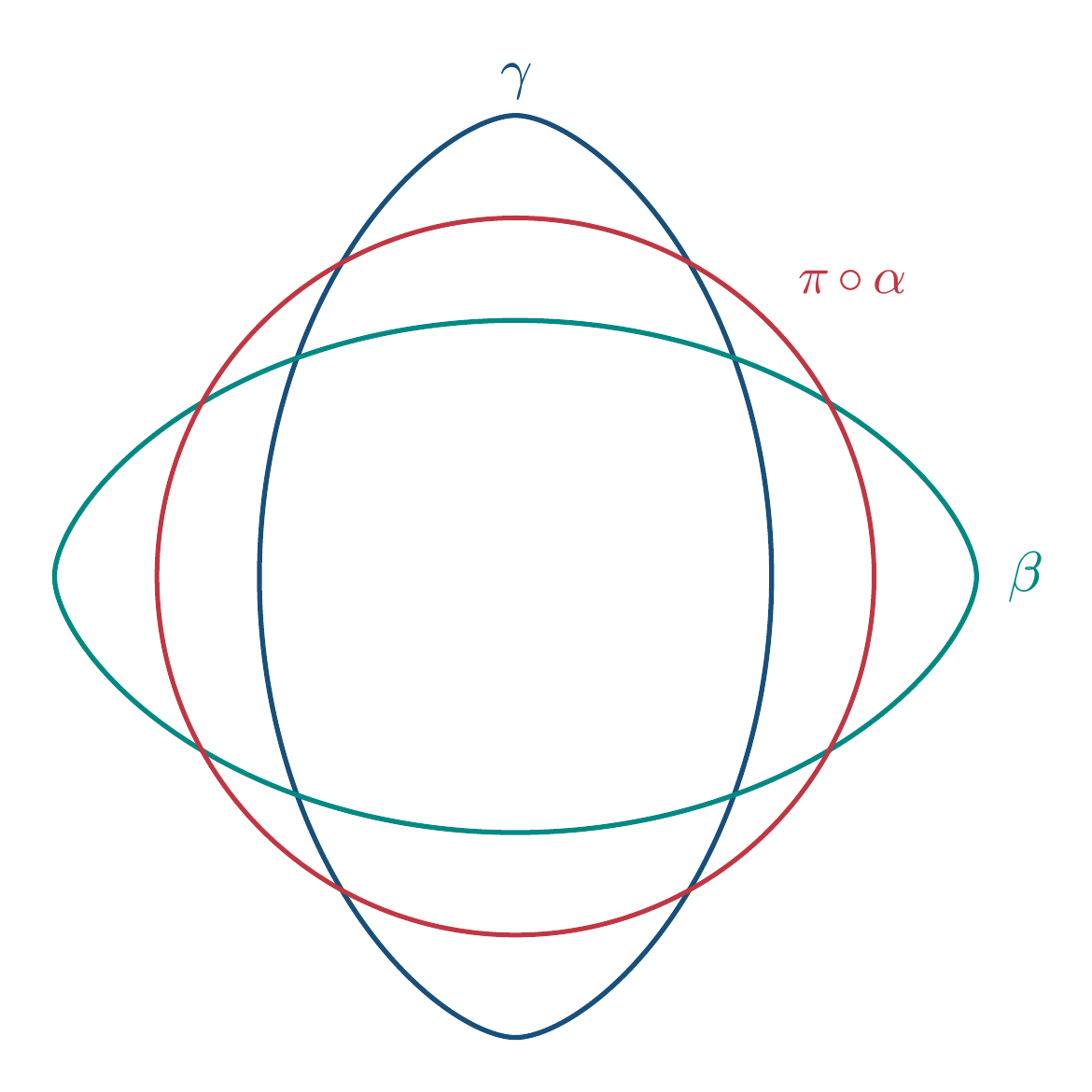}
\caption{The~planar generators $\gamma$ and $\beta$ associated with $\alpha$ in~\eqref{eq:remReconstrWithoutShcherbakAlfa}, together with the~projection $\pi\circ\alpha$ of the~given singular curve}
\label{fig:exampleWithoutShcherbak}
\end{figure}

More precisely, the~singular locus is given by $v-u\in\uppi\mathbb{Z}$. The~components $v=u+2k\uppi$ map to vertical translates of $\alpha$, whereas the~components $v=u+(2k+1)\uppi$ map to the~curves
\begin{align*}
C_k(t)=\left(\frac{\cos 3t-3\cos t}{7},\;\frac{\sin 3t+3\sin t}{7},\;\frac{43(2k+1)\uppi}{196}-\frac37\sin 2t\right),
\qquad k\in\mathbb{Z}.
\end{align*}
The~planar projection of $C_k$ has derivative $\frac67\cos 2t\,(-\sin t,\cos t)$. Its scalar factor has simple zeros and its tangent direction turns at unit speed, so these zeros give ordinary cusps of the~projection. By Theorem~\ref{thm:AllSingularitiesFromGenerators}\textup{(i)}, the~surface has four swallowtails along each $C_k$ in one period, at $t=\uppi/4+j\uppi/2$, where $j=0,1,2,3$. All remaining singular points are $(2,3)$ cuspidal edges. Figure~\ref{fig:IASWithoutShcherbak} shows the~reconstructed sphere, with the~prescribed curve $\alpha$ drawn as a~dashed black line and the~other singular curve drawn as a~solid black line. The~latter contains swallowtails but no Shcherbak points.

\begin{figure}[htbp]
\centering
\includegraphics[width=0.69\textwidth]{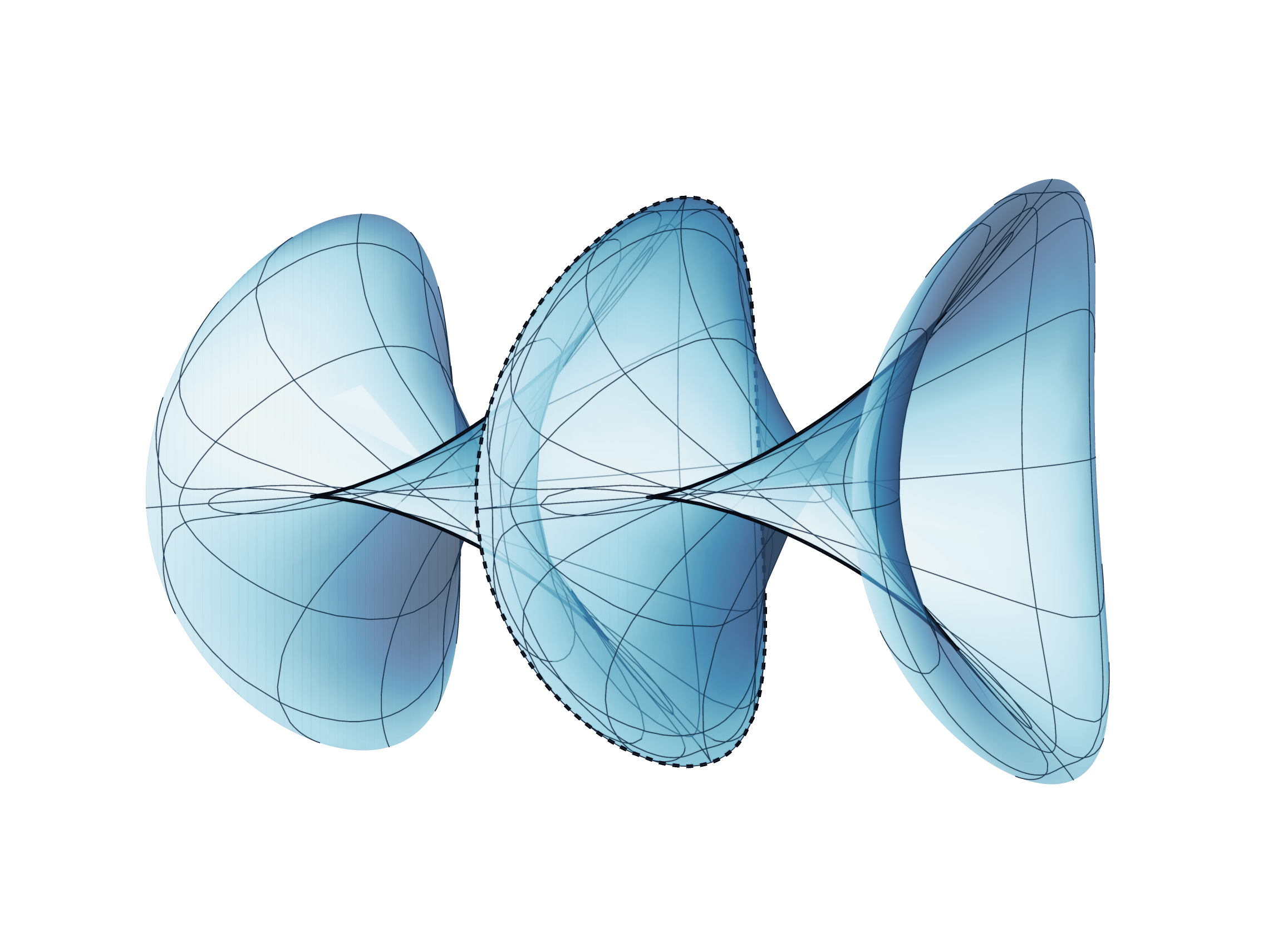}
\caption{The~sphere reconstructed from $\alpha$ in~\eqref{eq:remReconstrWithoutShcherbakAlfa}. In this view the~$e_3$-direction is horizontal}
\label{fig:IASWithoutShcherbak}
\end{figure}
\end{rem}

\begin{thm}\label{thm:iasGenericPD4Shch}
For each $\alpha\in\mathcal A$, let $\gamma,\beta$ be its reconstructed generators. Let $\mathcal G$ consist of the~curves $\alpha\in\mathcal A$ satisfying the~following conditions.
\begin{enumerate}[(i)]
\item\label{cuspconditiont1} For every $t_1\in I$, if $\sigma_{\alpha,\gamma}(t_1)=0$, then $\sigma'_{\alpha,\gamma}(t_1)\neq 0$.
\item\label{cuspconditiont2} For every $t_2\in I$, if $\sigma_{\alpha,\beta}(t_2)=0$, then $\sigma'_{\alpha,\beta}(t_2)\neq 0$.
\item For all $t_1,t_2\in I$, if $\sigma_{\alpha,\gamma}(t_1)=\sigma_{\alpha,\beta}(t_2)=0$, then $\det\left(\alpha'(t_1),\alpha'(t_2),e_3\right)\neq 0$.
\item For all $t_1,t_2\in I$, if $\sigma_{\alpha,\gamma}(t_1)\neq 0$, $\sigma_{\alpha,\beta}(t_2)\neq 0$, $\det\left(\alpha'(t_1),\alpha'(t_2),e_3\right)= 0$, and
\begin{align*}
\kappa_\gamma(t_1)=-
\sgn\bigl(\gamma'(t_1)\cdot\beta'(t_2)\bigr)\kappa_\beta(t_2),
\end{align*}
then $\left|\beta'(t_2)\right|\kappa_\gamma'(t_1)\neq\left|\gamma'(t_1)\right|\kappa_\beta'(t_2)$, where the~curvature derivatives are taken with respect to the~original parameter of $\alpha$.
\end{enumerate}
Then $\mathcal{G}$ is residual in $\mathcal{A}$ with the~relative Whitney $C^\infty$ topology.
\end{thm}
\begin{proof}
We use jet and multijet transversality~\cite[Chapter~II, Theorems~4.9 and~4.13]{GolG}. Throughout, we restrict the~jet spaces to the~open set on which $\Delta_\alpha\ne0$ at each base point. Our aim is to exclude sets of codimension two for one parameter and of codimension three for two distinct parameters.

For~\textup{(i)} and~\textup{(ii)}, the~two equations $\sigma_{\alpha,\gamma}=\sigma'_{\alpha,\gamma}=0$ and their counterparts for $\beta$ define submanifolds of codimension two in $J^4(I,\mathbb R^3)$. Indeed,
\begin{align*}
\frac{\partial\sigma_{\alpha,\gamma}}{\partial\alpha_3'''}
=\frac{\partial\sigma'_{\alpha,\gamma}}{\partial\alpha_3^{(4)}}
&=-\Delta_\alpha,
&
\frac{\partial\sigma_{\alpha,\beta}}{\partial\alpha_3'''}
=\frac{\partial\sigma'_{\alpha,\beta}}{\partial\alpha_3^{(4)}}
&=\Delta_\alpha,
\end{align*}
and neither undifferentiated function depends on $\alpha_3^{(4)}$.

For distinct $t_1,t_2$, the~two $4$-jets can be varied independently. The~parallelism equation
\begin{align*}
\det\bigl(\alpha'(t_1),\alpha'(t_2),e_3\bigr)=0
\end{align*}
has nonzero differential in the~horizontal components of $\alpha'(t_2)$, since $(\pi\circ\alpha)'(t_1)\ne0$. It is independent of the~vertical derivatives. Hence adding $\sigma_{\alpha,\gamma}(t_1)=\sigma_{\alpha,\beta}(t_2)=0$ gives three independent equations in $J_2^4(I,\mathbb R^3)$ by the~preceding calculation. Their common zero set is exactly the~set to be avoided in~\textup{(iii)} off the~diagonal.

For~\textup{(iv)}, restrict to regular pairs satisfying the~parallelism equation. Here $\varepsilon=\sgn\bigl(\gamma'(t_1)\cdot\beta'(t_2)\bigr)$ is locally constant. Failure of~\textup{(iv)} requires two further equations,
\begin{align*}
\kappa_\gamma(t_1)+\varepsilon\kappa_\beta(t_2)&=0,\\
|\beta'(t_2)|\kappa'_\gamma(t_1)-|\gamma'(t_1)|\kappa'_\beta(t_2)&=0.
\end{align*}
By~\eqref{eq:kappaForGamma} and the~chain rule,
\begin{align*}
\frac{\partial\kappa_\gamma(t_1)}{\partial\alpha_3'''(t_1)}
=\frac{\partial\kappa'_\gamma(t_1)}{\partial\alpha_3^{(4)}(t_1)}
=\frac{\Delta_\alpha(t_1)\kappa_\gamma(t_1)}{\sigma_{\alpha,\gamma}(t_1)}\ne0.
\end{align*}
The~curvatures and speeds depend only on $3$-jets. Thus varying $\alpha_3'''(t_1)$ and $\alpha_3^{(4)}(t_1)$ gives a~triangular matrix of derivatives of the~two left-hand sides with nonzero diagonal entries, the~second being the~first multiplied by $|\beta'(t_2)|$. The~three equations again define a~submanifold of codimension three.

On the~diagonal we have $\sigma_{\alpha,\gamma}+\sigma_{\alpha,\beta}=2\Delta_\alpha^2\ne0$, which rules out simultaneous zeros. When both generators are regular, $\varepsilon=\sgn(\sigma_{\alpha,\gamma}\sigma_{\alpha,\beta})$ by~\eqref{eq:dbetadgammaEquations}. At the~common parameter, formulas~\eqref{eq:kappaForGamma} and~\eqref{eq:kappaForBeta} give
\begin{align*}
\kappa_\gamma+\varepsilon\kappa_\beta
=\frac{2\Delta_\alpha^5}{\bigl|(\pi\circ\alpha)'\bigr|^3\,|\sigma_{\alpha,\gamma}|\,\sigma_{\alpha,\beta}}\ne0.
\end{align*}
Hence both~\textup{(iii)} and~\textup{(iv)} hold automatically there.

In each case the~codimension exceeds the~dimension of the~parameter space, so transversality is equivalent to avoidance. For clarity, this argument includes endpoints of~$I$. Cover $I$ and the~space of distinct pairs by countably many compact intervals and products of disjoint compact intervals, respectively, and exhaust each excluded submanifold by compact subsets. Avoidance of one such compact subset over a~compact parameter set is open. For density, on a~neighbourhood of each interval in the~product perturb $\alpha$ independently by vector polynomials of degree at most four, using smooth cutoffs with disjoint compact supports in~$I$. For a~single interval use just one perturbation. Small coefficients preserve admissibility and give arbitrarily small Whitney perturbations. On each stratum, including endpoints, the~coefficients vary the~full jets freely. Since the~equations above have independent differentials in the~jet fibres, parametric transversality gives avoidance on every stratum for almost all small coefficients. Taking the~countable intersection proves the~claim.
\end{proof}

\begin{thm}\label{thm:genericAdmissibleClassification}
Let $\alpha$ belong to the~residual set $\mathcal G$ of Theorem~\ref{thm:iasGenericPD4Shch}. Its reconstructed map $\Psi^\alpha$ has a~dense regular locus and hence is a~center-chord improper affine sphere. Its possible singularities are $(2,3)$ and $(2,5)$ cuspidal edges, swallowtails, Shcherbak singularities, and pseudo~$D_4^+$ singularities.

Define
\begin{align*}
T_1&=\left\{t_1\in I\colon  \sigma_{\alpha,\gamma}(t_1)=0\right\},
\quad T_2=\left\{t_2\in I\colon  \sigma_{\alpha,\beta}(t_2)=0\right\},\\
P(t_0)&=\left\{t\in I\colon  \det\left(\alpha'(t),\alpha'(t_0),e_3\right)=0\right\}\quad\text{for}\quad t_0\in T_1\cup T_2.
\end{align*}
If $I$ has endpoints, singularity types at boundary points of $I^2$ refer to smooth extensions of the~data across these endpoints. The~following descriptions hold.
\begin{enumerate}[(a)]
\item The~map $\Psi^{\alpha}$ has a~$(2,3)$ cuspidal edge at $(t,t)$ if and only if $t\in I\setminus\left(T_1\cup T_2\right)$.
\item The~map $\Psi^{\alpha}$ has a~$(2,5)$ cuspidal edge at $(t_1,t_2)$ if and only if either $t_1\in T_1$ and $t_2\in I\setminus \left(T_2\cup P(t_1)\right)$ or $t_2\in T_2$ and $t_1\in I\setminus \left(T_1\cup P(t_2)\right)$.
\item The~map $\Psi^{\alpha}$ has a~Shcherbak singularity at $(t_1,t_2)$ if and only if either $t_1\in T_1$ and $t_2\in P(t_1)$ or $t_2\in T_2$ and $t_1\in P(t_2)$.
\item The~map $\Psi^{\alpha}$ has a~pseudo~$D_4^+$ singularity at $(t_1,t_2)$ if and only if $t_1\in T_1$ and $t_2\in T_2$.
\end{enumerate}

If $I$ is a~compact interval, the~number of pseudo~$D_4^+$ points is $|T_1|\cdot|T_2|$, and the~number of Shcherbak points is $\sum_{i=1}^2\sum_{t_i\in T_i}|P(t_i)|\geqslant |T_1|+|T_2|$. These counts are of parameter pairs in $I^2$.
\end{thm}
\begin{proof}
By~\eqref{eq:dbetadgammaEquations}, the~velocities of $\gamma$ and $\beta$ are scalar multiples of $(\pi\circ\alpha)'$. Both scalar factors have only simple zeros, and the~tangent angle of $\pi\circ\alpha$ has derivative $\Delta_\alpha/\bigl|(\pi\circ\alpha)'\bigr|^2\ne0$. Thus every open parameter rectangle contains a~pair of regular points with nonparallel tangents, proving density of the~regular locus.

At a~regular parallel pair both curvatures are nonzero. Condition~\textup{(iv)} of Theorem~\ref{thm:iasGenericPD4Shch} is precisely the~inequality of arc-length derivatives in Proposition~\ref{propCe23SWMarcos}\textup{(b)} whenever the~curvature equality there holds. Hence each such pair gives either a~$(2,3)$ cuspidal edge or a~swallowtail. On the~diagonal the~midpoint branch $\pi\circ\alpha$ is regular, so only the~first alternative occurs for regular pairs.

By Proposition~\ref{prop:BetaGammaCondDependentAlpha}, the~parameters in $T_1$ and $T_2$ give ordinary cusps of $\gamma$ and $\beta$, respectively. The~limiting tangent direction at each such parameter $t_0$ is spanned by $(\pi\circ\alpha)'(t_0)$. Thus $P(t_0)$ gives exactly the~parameters with parallel tangent direction on the~other generator. By condition~\textup{(iii)} none of them gives an~ordinary cusp of that generator. Theorem~\ref{thm:AllSingularitiesFromGenerators}\textup{(ii)--(iv)} now gives~\textup{(a)--(d)}. The~two alternatives in~\textup{(c)} are disjoint, and $t_0\in P(t_0)$ gives the~lower bound.

The~five types are pairwise distinct. Only the~pseudo~$D_4^+$ germ has rank zero. Among the~rank-one germs only the~Shcherbak singularity has a~crossing singular locus, and among the~remaining three only the~$(2,5)$ cuspidal edge fails to be a~front. The~null direction is tangent to the~singular locus at a~swallowtail and transverse to it at a~$(2,3)$ cuspidal edge.

For compact $I$, the~sets $T_1,T_2$ are finite because they are closed and their points are isolated. The~same holds for $P(t_0)$ since the~tangent angle of $\pi\circ\alpha$ has nowhere vanishing derivative.
\end{proof}

\begin{figure}[htbp]
    \centering
    \includegraphics[width=0.4\linewidth]{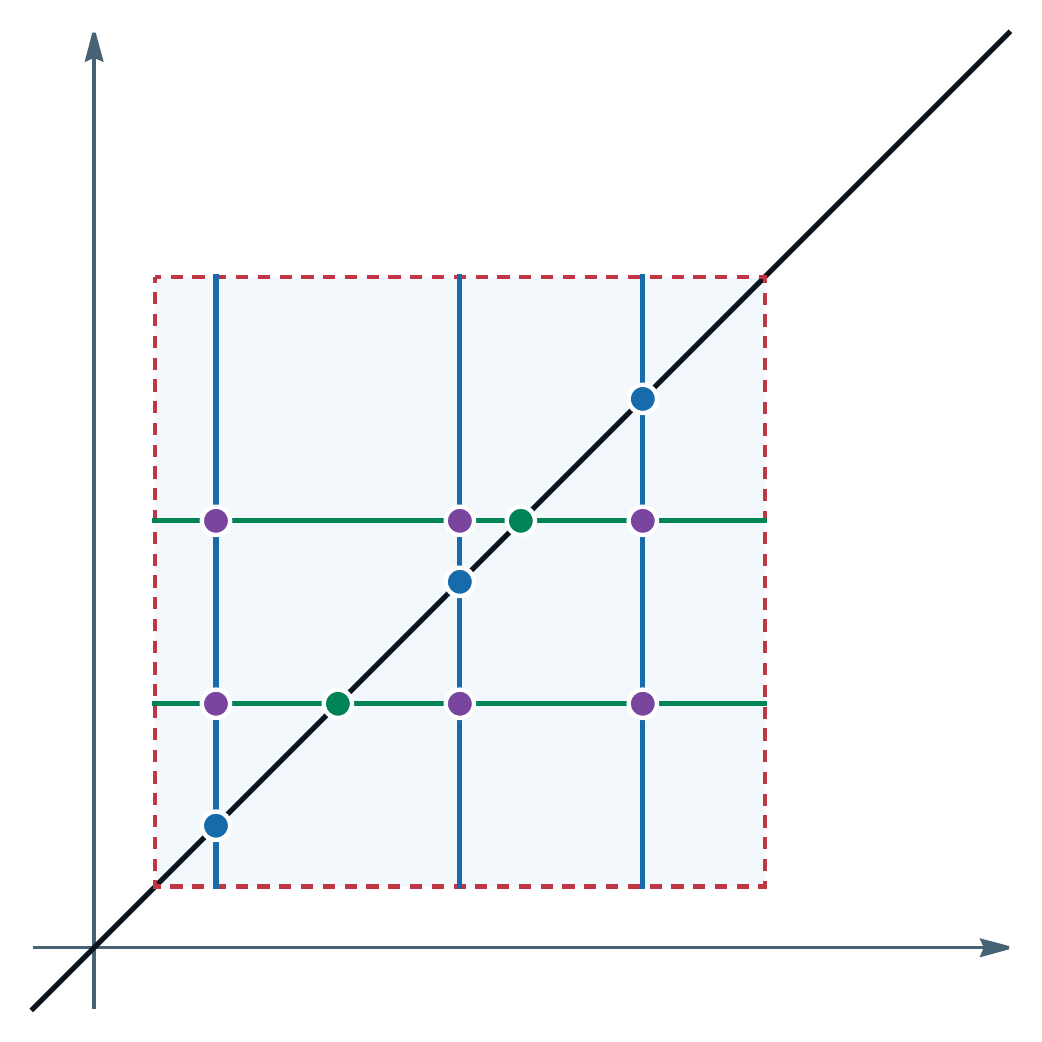}
\caption{Five Shcherbak points on the~diagonal (blue and green) and six pseudo~$D_4^+$ points (purple) in the~parameter domain $I^2$}
    \label{fig:oneSquareDomain}
\end{figure}

In Figure~\ref{fig:oneSquareDomain}, the~three vertical lines correspond to $T_1$ and the~two horizontal lines to $T_2$. They give six pseudo~$D_4^+$ points at their crossings and five Shcherbak points on the~diagonal. These are all the~Shcherbak points in $I^2$ precisely when $P(t_0)=\{t_0\}$ for every $t_0\in T_1\cup T_2$.

\begin{rem}\label{rem:MilanExampleCalculated}
Figure~\ref{fig:MilanOverview} in the~introduction shows the~improper affine map constructed by Mil\'an from the~curve $\alpha(t)=(\cos t,\sin t,\cos 2t)$ in~\eqref{eq:ExampleMilan}. We extend $\alpha$ and its generators periodically to $\mathbb R$ and consider the~map on $\mathbb R^2$. The~curve $\alpha$ is only one branch of its singular image. Here $\Delta_\alpha=1$ and $\tau_\alpha(t)=6\sin 2t$. The~reconstruction formula in~\cite[Theorem~6.1 and Example~6.2]{MilanAdv} therefore applies throughout, whereas the~hypothesis $\tau_\alpha^2\neq\Delta_\alpha^4$ of Theorem~\ref{thm:MilanIntro}\textup{(i)} excludes the~eight parameters in one period at which $6\sin 2t=\pm1$. The~planar generators explain both what happens at these points and how the~additional singular branches arise.

By Proposition~\ref{prop:BetaGammaCondDependentAlpha}, the~generators are
\begin{align*}
\gamma(t)=(\cos t+4\sin^3t,\sin t+4\cos^3t)
\quad\text{and}\quad
\beta(t)=(\cos t-4\sin^3t,\sin t-4\cos^3t).
\end{align*}
Figure~\ref{fig:MilanGeneratorsDomain} also shows the~unit circle $\pi\circ\alpha$, traced by the~midpoints of $\gamma(t)$ and $\beta(t)$. Differentiating gives
\begin{align*}
\gamma'(t)=(1-6\sin 2t)(-\sin t,\cos t)
\quad\text{and}\quad
\beta'(t)=(1+6\sin 2t)(-\sin t,\cos t).
\end{align*}
The~scalar factors have only simple zeros. Thus the~four parameters with $6\sin 2t=1$ give ordinary cusps of $\gamma$, and the~four with $6\sin 2t=-1$ give ordinary cusps of $\beta$. In both cases the~limiting tangent line is parallel to $(-\sin t,\cos t)$.

\begin{figure}[htbp]
\centering
\includegraphics[width=0.4\textwidth]{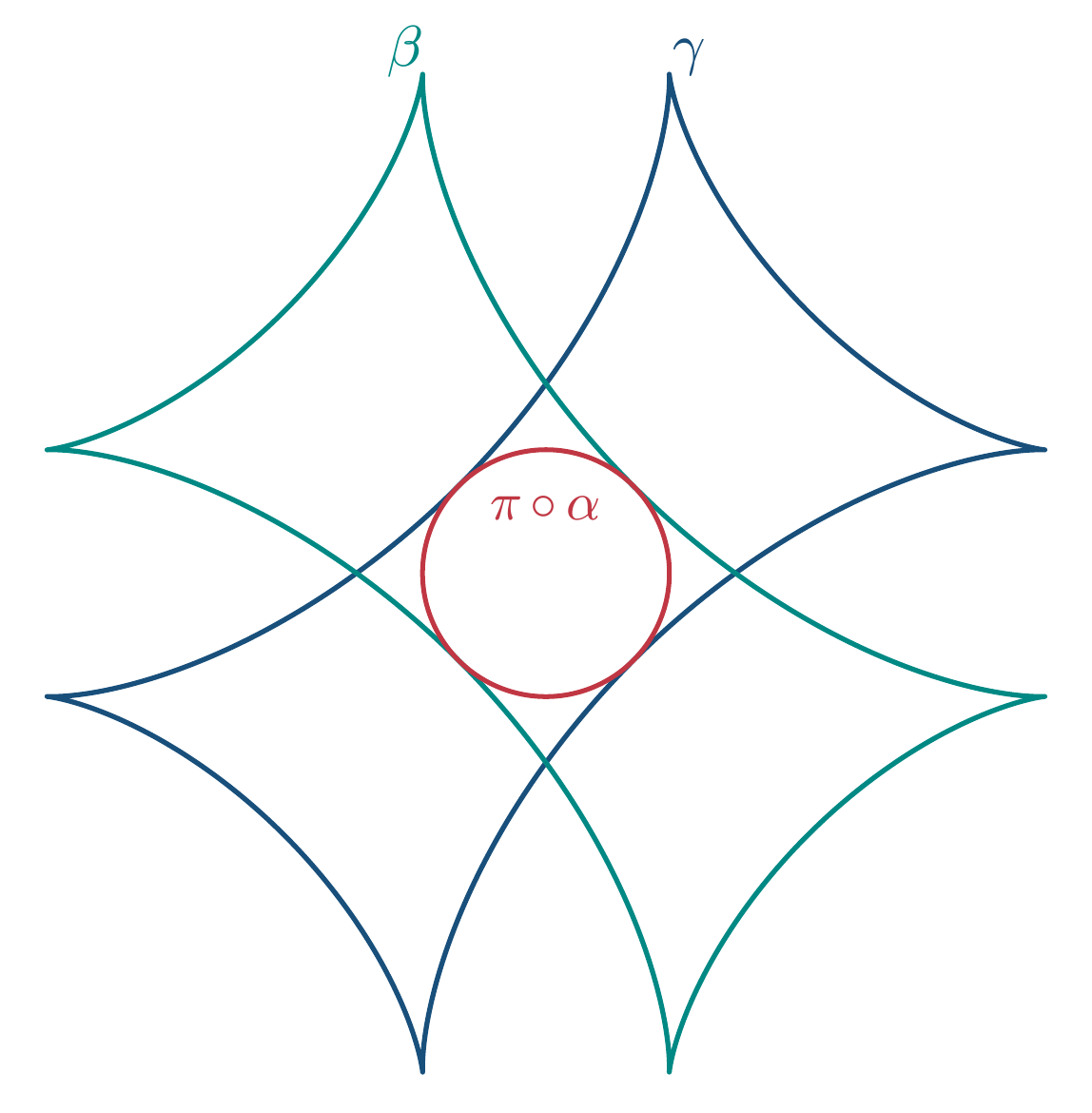}
\caption{The~planar generators $\gamma$ and $\beta$ of Mil\'an's example. The~midpoints of corresponding points on the~two generators trace the~unit circle $\pi\circ\alpha$}
\label{fig:MilanGeneratorsDomain}
\end{figure}

By Proposition~\ref{PropSingIAS}, the~singular set of $\Psi=\Psi_{(\gamma,\beta)}$ is given by
\begin{align*}
\det\bigl(\gamma'(u),\beta'(v)\bigr)=(1-6\sin 2u)(1+6\sin 2v)\sin(v-u)=0.
\end{align*}
In the~parameter plane, each ordinary cusp of $\gamma$ gives a~vertical line and each ordinary cusp of $\beta$ gives a~horizontal line. The~third factor gives the~diagonals $v-u\in\uppi\mathbb{Z}$, along which the~tangent lines of the~generators are parallel. Theorem~\ref{thm:AllSingularitiesFromGenerators} now identifies the~singularity type directly. Where a~vertical or horizontal line meets a~diagonal, an~ordinary cusp of one generator is paired with a~regular point of the~other with parallel tangent, giving a~Shcherbak point. Where a~vertical line meets a~horizontal line, two ordinary cusps with nonparallel tangents are paired, giving a~pseudo~$D_4^+$ point. Away from these intersections, the~vertical and horizontal lines carry $(2,5)$ cuspidal edges. In particular, each of the~eight parameters excluded by Mil\'an's criterion gives a~Shcherbak point on the~diagonal, with an~additional singular branch through it. In $[0,2\uppi)^2$, each of the~eight parameters of ordinary cusps has two parallel partners modulo $2\uppi$. Hence this parameter square contains 16~Shcherbak points, eight of them on the~diagonal, and $4\cdot4=16$ pseudo~$D_4^+$ points.

To identify the~images of the~diagonals, normalize $\Psi(0,0)=\alpha(0)$. The~height formula~\eqref{eq:definitionf} then gives
\begin{align*}
\Psi(t,t)=\alpha(t)
\quad\text{and}\quad
\Psi(t,t\mp\uppi)=C_\pm(t)=\left(4\sin^3t,4\cos^3t,\pm\frac{5\uppi}{4}-3\cos 2t\right).
\end{align*}
These are the~three curves highlighted in Figure~\ref{Fig-ExampleMilanAffine}(iii). Over a~full period of its parameter, each of the~three curves contains eight Shcherbak points, at $6\sin 2t=\pm1$. Each of the~curves $C_+$ and $C_-$ also has four ordinary cusps, at $t=k\uppi/2$ for $k=0,1,2,3$, which give swallowtails by Mil\'an's criterion in Theorem~\ref{thm:MilanIntro}\textup{(ii)}. Indeed, $C_\pm'(t)=6\sin 2t\,(\sin t,-\cos t,1)$, so $C_\pm'$ and $C_\pm'\times C_\pm''$ vanish to orders one and two, respectively. Moreover, $\Delta_{C_\pm}(t)=(6\sin 2t)^2$ and $\tau_{C_\pm}(t)=(6\sin 2t)^3$. Thus the~four orders are $1,2,2,3$, and the~inequalities hold on a~punctured neighbourhood of each of these parameters. At all remaining parameters on $\alpha$, $C_+$, and $C_-$, the~projected branch is regular, so the~surface has a~$(2,3)$ cuspidal edge by Theorem~\ref{thm:AllSingularitiesFromGenerators}\textup{(i)}. The~two boundary curves in panel~(ii) are $\Psi(t,t\mp2\uppi)=\alpha(t)\pm(5\uppi/2)e_3$. Thus the~height need not be periodic in the~individual parameters even when the~generators are periodic.

\begin{figure}[htbp]
\centering
\includegraphics[width=\textwidth]{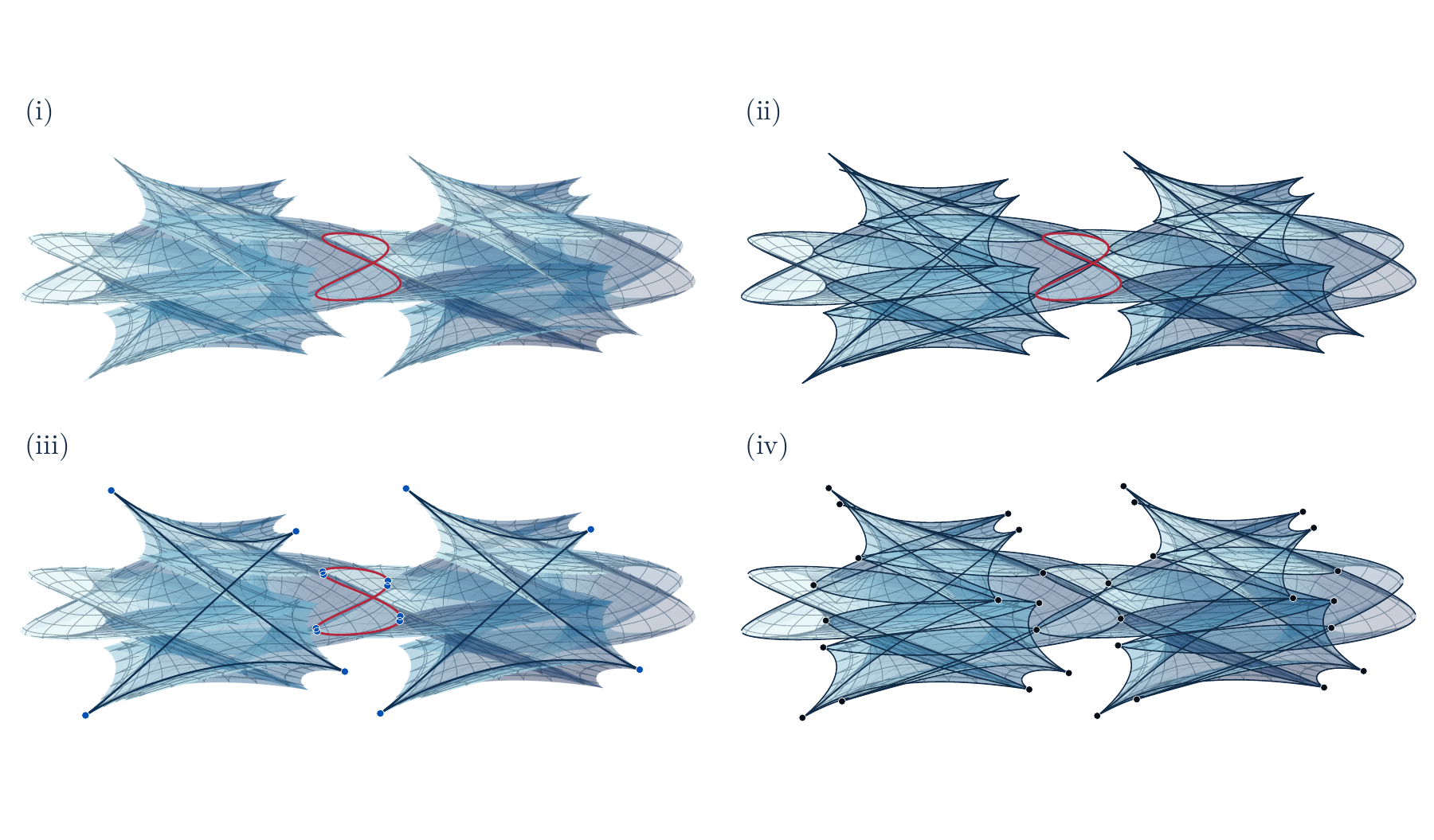}
\caption{Mil\'an's example. Panel~(i) shows the~surface with the~given singular curve $\alpha$, and panel~(ii) shows the~image of the~entire singular set in the~displayed parameter domain. Panel~(iii) shows $\alpha$, $C_+$, and $C_-$ with their Shcherbak points marked in blue. Panel~(iv) shows the~closures of the~$(2,5)$ cuspidal-edge loci with their pseudo~$D_4^+$ points marked in black}
\label{Fig-ExampleMilanAffine}
\end{figure}

Figure~\ref{Fig-ExampleMilanAffineZoom} shows how the~branches meet near the~swallowtail $p_{\mathrm{SW}}=\Psi(\uppi,0)=C_+(\uppi)=(0,-4,5\uppi/4-3)$. The~solid black curve is $C_+$, with its ordinary cusp at $p_{\mathrm{SW}}$. Each of the~two dotted branches meets $C_+$ at a~Shcherbak point, and the~two dotted branches meet each other at the~pseudo~$D_4^+$ point. In the~original Euclidean coordinates, the~distance from $p_{\mathrm{SW}}$ is approximately $0.05902$ to the~pseudo~$D_4^+$ point and $0.05933$ to either Shcherbak point. The~two Shcherbak points are only $0.00468$ apart. To compute these distances, put $a=\tfrac12\arcsin(1/6)$. The~two Shcherbak points correspond to $(\uppi+a,a)$ and $(\uppi-a,-a)$, and the~pseudo~$D_4^+$ point to $(\uppi+a,-a)$.

\begin{figure}[htbp]
\centering
\includegraphics[width=0.69\textwidth]{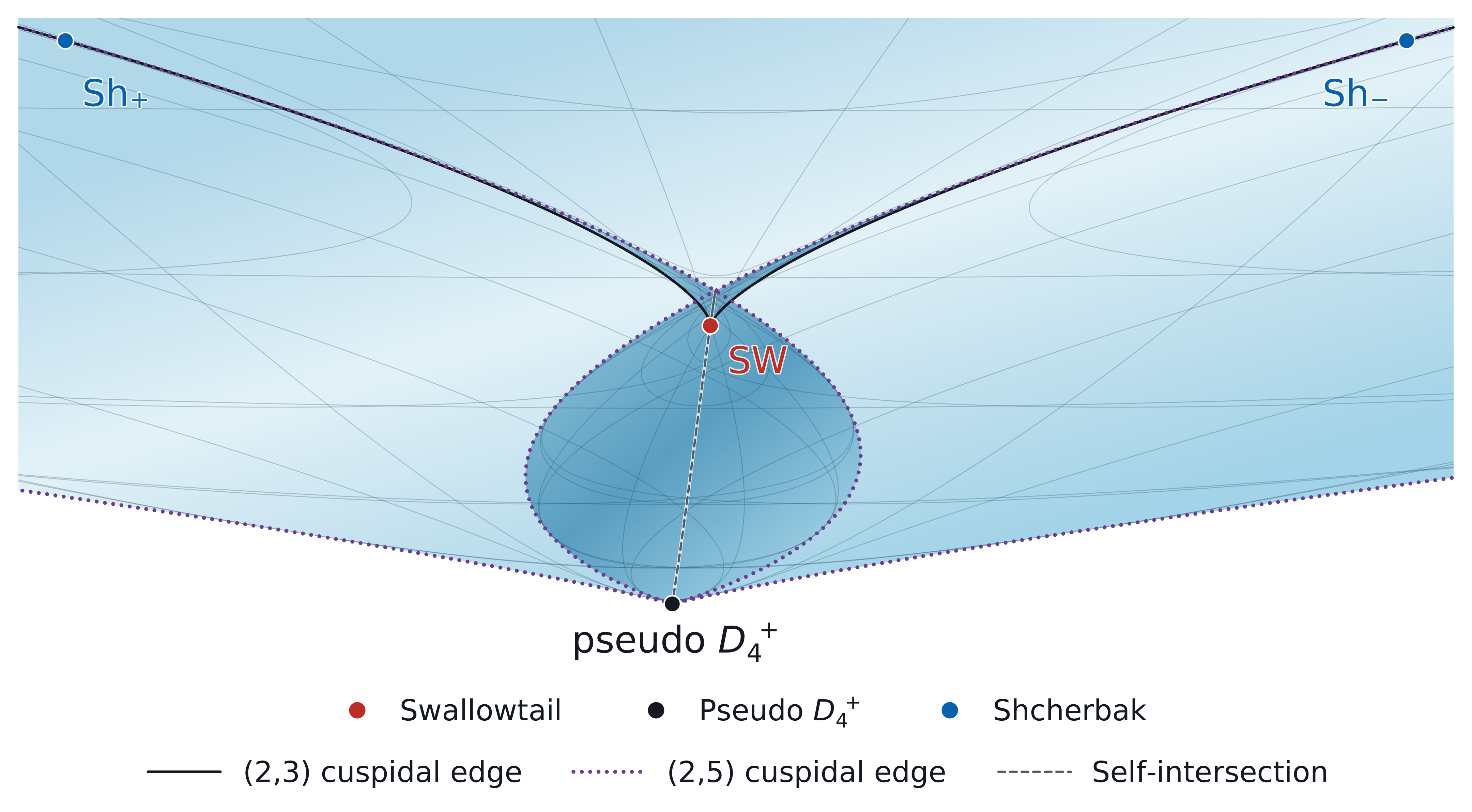}
\caption{The~swallowtail at $C_+(\uppi)$ (red), the~two nearby Shcherbak points (blue), and the~pseudo~$D_4^+$ point (black). Away from the~marked points, the~solid black curve carries $(2,3)$ cuspidal edges and the~dotted purple curves carry $(2,5)$ cuspidal edges. The~dashed grey curve traces the~self-intersection of the~surface. The~local coordinate directions are rescaled for visibility}
\label{Fig-ExampleMilanAffineZoom}
\end{figure}

The~two singularity types marked in black and red in Figure~\ref{Fig-ExampleMilanAffineZoom} also occur in a~different example. Nakajo~\cite[Example~5.1]{Nakajo} takes $(F,G)=(z^2,z^3)$. In the~asymptotic coordinates $s=u+v$, $t=u-v$, Craizer, Teixeira and da~Silva~\cite[Example~2]{MarcosIAS} give the~generators
\begin{align*}
\gamma(s)&=(s^2-s^3,s^2+s^3),&
\beta(t)&=(t^2-t^3,-t^2-t^3).
\end{align*}
After normalization at the~origin, the~two height conventions differ by reflection in the~horizontal plane. Since $\det\bigl(\gamma'(s),\beta'(t)\bigr)=2st(9st-4)$, the~singular locus consists of the~two axes and the~hyperbola $9st=4$. Both papers identify the~swallowtail at $s=t=-2/3$ on the~hyperbola. Nakajo also notes the~degeneracy at the~origin. There the~generators have ordinary cusps with tangent directions $(1,1)$ and $(1,-1)$. Thus Theorem~\ref{thm:AllSingularitiesFromGenerators}\textup{(iv)} identifies the~singularity at the~crossing of the~axes as a~pseudo~$D_4^+$ singularity. By part~\textup{(ii)}, the~punctured axes carry $(2,5)$ cuspidal edges.
\end{rem}

\subsection{Non-Admissible Curves}

We now allow $\Delta_\alpha$ to vanish. Along a~smooth singular trace, the~components of $\alpha'\times\alpha''$ must vanish to at least the~same order as $\Delta_\alpha$. At a~zero of finite order this condition is precisely what allows the~reconstruction formulas to extend smoothly.

\begin{thm}\label{thm:singularCurveCompatibility}
Let $\alpha(t)=\Psi_{(\gamma,\beta)}\bigl(u(t),v(t)\bigr)$, where $t\mapsto\bigl(u(t),v(t)\bigr)$ is a~smooth curve in the~singular locus of a~center-chord map. If $\Delta_\alpha^{(\ell)}(t_0)=0$ for $\ell=0,\ldots,k$, with $k$ a~nonnegative integer, then
\begin{align*}
\left.\frac{\dd^\ell}{\dd t^\ell}\bigl(\alpha'(t)\times\alpha''(t)\bigr)\right|_{t=t_0}=0
\qquad\text{for }\ell=0,\ldots,k.
\end{align*}
\end{thm}

\begin{proof}
Let $\nu$ be the~canonical conormal~\eqref{eq:conormal} along this trace. As in the~uniqueness proof of Proposition~\ref{prop:BetaGammaCondDependentAlpha},
\begin{align*}
\alpha'\cdot\nu'=\frac12\det\bigl((\gamma\circ u)',(\beta\circ v)'\bigr)=0,
\end{align*}
where the~last equality follows from the~singularity condition. Differentiating $\alpha'\cdot\nu=0$ gives $\alpha''\cdot\nu=0$. Thus $\alpha'\times\alpha''$ is a~multiple of $\nu$, and comparison of the~third components gives
\begin{align}\label{eq:singularCurveConormalIdentity}
\alpha'\times\alpha''=\Delta_\alpha\nu.
\end{align}
The~assertion follows by the~Leibniz rule.
\end{proof}

For zeros of finite order we obtain the~following converse in fixed asymptotic coordinates.

\begin{thm}\label{ThmIASSingularReconstruction}
Let $\alpha\colon I\to\mathbb{R}^3$ be a~smooth curve. Suppose that for each $t_0\in I$ satisfying
\begin{align}
\label{eq:isolatedassump}
\Delta_\alpha(t_0)=0,
\end{align}
there is an~integer $k\geqslant1$ such that
\begin{align}\label{eq:reconstructionKthDerivative}
\left.\frac{\dd^\ell}{\dd t^\ell}\bigl(\alpha'(t)\times\alpha''(t)\bigr)\right|_{t=t_0}=0
\quad\text{for }\ell=0,\ldots,k-1,\qquad
\Delta_\alpha^{(k)}(t_0)\neq0.
\end{align}
Then~\eqref{eq:gammaequation} and~\eqref{eq:betaequation} extend uniquely to smooth planar curves $\gamma$, $\beta$ on~$I$. Their center-chord map $\Psi^\alpha=\Psi_{(\gamma,\beta)}$, with height fixed by $\Psi^\alpha(t_*,t_*)=\alpha(t_*)$ at one $t_*\in I$, is the~unique center-chord map in the~fixed variables $(u,v)$ such that $(t,t)$ is singular and $\Psi^\alpha(t,t)=\alpha(t)$ for every~$t\in I$. On its regular locus, $\Psi^\alpha$ is an~indefinite improper affine sphere with affine normal~$e_3$.

The~regular locus is dense in~$I^2$ if and only if the~condition
\begin{align}
\label{eq:detdgdb}
\sigma_{\alpha,\gamma}(t)\sigma_{\alpha,\beta}(t)=0
\end{align}
does not hold identically on any open subinterval of~$I$. In that case $\Psi^\alpha$ is a~center-chord improper affine sphere. If $\alpha$ is analytic, the~empty-interior condition is equivalent to the~existence of $t\in I$ for which $\sigma_{\alpha,\gamma}(t)\sigma_{\alpha,\beta}(t)\neq0$.
\end{thm}
\begin{proof}
Condition~\eqref{eq:reconstructionKthDerivative} implies that $\Delta_\alpha$ has a~zero of order~$k$ at $t_0$. In particular, its zeros are isolated. By repeated use of Hadamard's lemma, every component of $\alpha'\times\alpha''$ is divisible by $(t-t_0)^k$, while
\begin{align*}
\Delta_\alpha(t)=(t-t_0)^k a(t),
\qquad a(t_0)\neq0.
\end{align*}
Thus the~quotients in~\eqref{eq:gammaequation} and~\eqref{eq:betaequation} extend smoothly through each $t_0$. Since the~complement of these isolated points is dense, the~extensions are unique.

Where $\Delta_\alpha\neq0$, Proposition~\ref{prop:BetaGammaCondDependentAlpha} gives
\begin{align}
\label{eq:gammaSingcondition}
\gamma'=\left(1-\frac{\tau_\alpha}{\Delta_\alpha^2}\right)(\pi\circ\alpha)',\qquad
\beta'=\left(1+\frac{\tau_\alpha}{\Delta_\alpha^2}\right)(\pi\circ\alpha)'.
\end{align}
The~same proposition shows that the~diagonal is singular and that the~derivative of $t\mapsto\Psi^\alpha(t,t)$ is $\alpha'(t)$ on each component of $\{\Delta_\alpha\ne0\}$, independently of the~additive height constant. Both assertions extend to all of $I$ by continuity, so the~normalization at $t_*$ gives $\Psi^\alpha(t,t)=\alpha(t)$ throughout $I$. Uniqueness follows because Proposition~\ref{prop:BetaGammaCondDependentAlpha} determines both generators on a~dense set and the~diagonal values fix the~height constant. Theorem~\ref{thm:parameterizationIAS} applies at every regular point.

Suppose first that the~zero set in~\eqref{eq:detdgdb} has empty interior. The~set on which $\Delta_\alpha\sigma_{\alpha,\gamma}\sigma_{\alpha,\beta}\ne0$ is open and dense in~$I$. In an~arbitrary open rectangle $A\times B\subset I^2$, choose $u\in A$ from this set and an~open subinterval $B_0\subset B$ contained in the~same set. On~$B_0$, the~local tangent angle of~$\pi\circ\alpha$ has derivative $\Delta_\alpha/\bigl|(\pi\circ\alpha)'\bigr|^2\ne0$. Some $v\in B_0$ therefore satisfies $\det\bigl((\pi\circ\alpha)'(u),(\pi\circ\alpha)'(v)\bigr)\ne0$. Equation~\eqref{eq:gammaSingcondition} gives $\det\bigl(\gamma'(u),\beta'(v)\bigr)\ne0$. Every open rectangle thus meets the~regular locus, which proves density.

Conversely, an~open interval of zeros of $\sigma_{\alpha,\gamma}\sigma_{\alpha,\beta}$ contains a~nonempty open subinterval $J$ on which $\Delta_\alpha\ne0$, because the~zeros of $\Delta_\alpha$ are isolated. On the~connected interval~$J$, the~continuous function $\tau_\alpha/\Delta_\alpha^2$ takes values in $\{-1,1\}$ and is constant. By~\eqref{eq:gammaSingcondition}, either $\gamma'\equiv0$ on~$J$ or $\beta'\equiv0$ on~$J$. The~singular locus then contains the~open strip $J\times I^\circ$ or $I^\circ\times J$, respectively. This proves necessity. The~last assertion follows from the~identity theorem for real analytic functions.
\end{proof}

\begin{rem}\label{rem:diagonalReconstructionUniqueness}
The~diagonal reconstruction can be everywhere singular. For example, $\alpha(t)=(\cos t,\sin t,-t)$ gives $\gamma(t)=2(\cos t,\sin t)$ and $\beta(t)=0$. This center-chord map has one-dimensional image. Replacing $\beta$ by either $\widetilde\beta_1(v)=(v^2,v^3)$ or $\widetilde\beta_2(v)=(v^3,v^2)$ gives a~center-chord improper affine sphere with dense regular locus near~$(0,0)$. In both cases the~height can be normalized so that $\Psi(t,0)=\alpha(t)$. At the~origin the~first replacement gives a~$(2,5)$ cuspidal edge and the~second gives a~Shcherbak singularity. Indeed, $\gamma'(0)=(0,2)$, the~limiting tangents at the~two ordinary cusps are horizontal and vertical, respectively, and $\gamma$ has nonzero curvature. Theorem~\ref{thm:AllSingularitiesFromGenerators} applies with the~generator roles interchanged, since swapping the~generators and parameters changes the~sign of the~height up to a~constant.

At a~generator inflection as in Theorem~\ref{thm:reconstructionAtGeneratorInflection}, an~odd value of~$m$ makes $v(t)$ cover only one side of~$0$. Smooth changes to the~unvisited side of the~second generator can preserve the~prescribed curve. For example, take $\gamma(u)=(u,u^3)$ and $\beta(v)=(v,v^2)$. The~singular locus of their center-chord map is $v=3u^2/2$. Replacing $\beta(v)$ by $(v,v^2+\chi(v))$, where $\chi(v)=\mathrm e^{-1/v^2}$ for $v<0$ and $\chi(v)=0$ for $v\geqslant0$, preserves the~singular trace $\Psi(t,3t^2/2)$ and changes the~extension of the~generator. The~two image germs are distinct. Indeed, both maps have a~$(2,3)$ cuspidal edge at the~origin by Proposition~\ref{propCe23SWMarcos}\textup{(a)}. By the~normal form, each image is a~smooth embedded surface away from its cuspidal edge. At each such regular point, the~tangent plane determines the~conormal $\nu$ with $\nu_3=1$. The~planar projection of the~point and~\eqref{eq:conormal} then recover both generator values. For $v<0$ sufficiently small the~modified map is regular at $(0,v)$, yet $(v,v^2+\chi(v))$ does not lie on the~original parabola. Thus density of the~regular locus alone does not ensure uniqueness of an~ambient surface containing a~given singular trace.
\end{rem}

The~finite-order compatibility conditions in Theorem~\ref{ThmIASSingularReconstruction} arise naturally when one generator has vanishing curvature and the~other has nonzero curvature.

\begin{thm}\label{thm:reconstructionAtGeneratorInflection}
Let $\gamma,\beta$ be smooth regular planar curves defined near~$0$, and suppose that
\begin{align*}
\det\bigl(\gamma'(0),\beta'(0)\bigr)=0,
\qquad
\det\bigl(\beta'(0),\beta''(0)\bigr)\neq0.
\end{align*}
Assume that $\det\bigl(\gamma'(t),\gamma''(t)\bigr)$ has a~zero of finite order $m\geqslant1$ at~$0$. Then the~singular locus of $\Psi_{(\gamma,\beta)}$ near $(0,0)$ is the~graph of a~smooth function $v=v(t)$ with $v(0)=v'(0)=0$. Its image
\begin{align*}
\alpha(t)=\Psi_{(\gamma,\beta)}\bigl(t,v(t)\bigr)
\end{align*}
is regular, and $\Delta_\alpha$ has a~zero of order~$m$ at~$0$. The~curve $\alpha$ satisfies~\eqref{eq:reconstructionKthDerivative} with $k=m$, and Theorem~\ref{ThmIASSingularReconstruction} recovers $\widetilde\gamma=\gamma$ and $\widetilde\beta=\beta\circ v$. The~reconstructed map has a~dense regular locus. If $m$ is even, it has the~same image germ as $\Psi_{(\gamma,\beta)}$.
\end{thm}

\begin{proof}
Since $\gamma'(0)$ and $\beta'(0)$ are nonzero and parallel, the~assumption $\det\bigl(\beta'(0),\beta''(0)\bigr)\neq0$ implies
\begin{align*}
\det\bigl(\gamma'(0),\beta''(0)\bigr)\neq0.
\end{align*}
The~implicit function theorem applied to $\det\bigl(\gamma'(u),\beta'(v)\bigr)=0$ therefore gives the~singular locus near $(0,0)$ as $(t,v(t))$, where $v(0)=0$. Along this locus, write
\begin{align*}
\beta'\bigl(v(t)\bigr)=\lambda(t)\gamma'(t),
\end{align*}
where $\lambda$ is smooth and nonzero. Differentiating this identity and taking the~determinant with $\gamma'(t)$ gives
\begin{align*}
v'(t)
=\frac{\lambda(t)^2\det\bigl(\gamma'(t),\gamma''(t)\bigr)}
{\det\Bigl(\beta'\bigl(v(t)\bigr),\beta''\bigl(v(t)\bigr)\Bigr)}.
\end{align*}
The~denominator is nonzero near~$0$, so $v'$ has a~zero of exactly order~$m$. In particular, $v'(0)=0$.

The~center-chord representation gives
\begin{align*}
(\pi\circ\alpha)'(t)&=\frac{1+\lambda(t)v'(t)}{2}\gamma'(t),\\
\Delta_\alpha(t)&=\frac{\bigl(1+\lambda(t)v'(t)\bigr)^2}{4}\det\bigl(\gamma'(t),\gamma''(t)\bigr).
\end{align*}
At~$0$ the~first coefficient is $1/2$ and the~second is $1/4$. Thus $\alpha$ is regular near~$0$, and $\Delta_\alpha$ vanishes to order~$m$ there. Theorem~\ref{thm:singularCurveCompatibility} gives~\eqref{eq:reconstructionKthDerivative}.

For $t\neq0$, the~reconstruction formulas~\eqref{eq:gammaequation} and~\eqref{eq:betaequation} recover $\gamma(t)$ and $\beta\bigl(v(t)\bigr)$. Their smooth extensions retain these identities at~$0$. With the~same choice of the~additive height constant, the~reconstructed map therefore satisfies
\begin{align*}
\Psi_{(\widetilde\gamma,\widetilde\beta)}(s,t)
=\Psi_{(\gamma,\beta)}\bigl(s,v(t)\bigr).
\end{align*}
Off $t=0$, the~change $(s,t)\mapsto\bigl(s,v(t)\bigr)$ is a~local diffeomorphism. The~original singular locus is a~smooth graph, so the~regular set of the~reconstructed map is dense there and hence throughout a~neighbourhood of~$(0,0)$. Finally, since $v'$ has a~zero of order~$m$,
\begin{align*}
v(t)=c\,t^{m+1}+O(t^{m+2}),
\qquad c\neq0.
\end{align*}
For even $m$, the~function $v$ is strictly monotone near~$0$ and maps a~neighbourhood of~$0$ onto a~neighbourhood of~$0$. Hence the~two image germs coincide.
\end{proof}

\begin{figure}[htbp]
\centering
\includegraphics[width=0.5\textwidth]{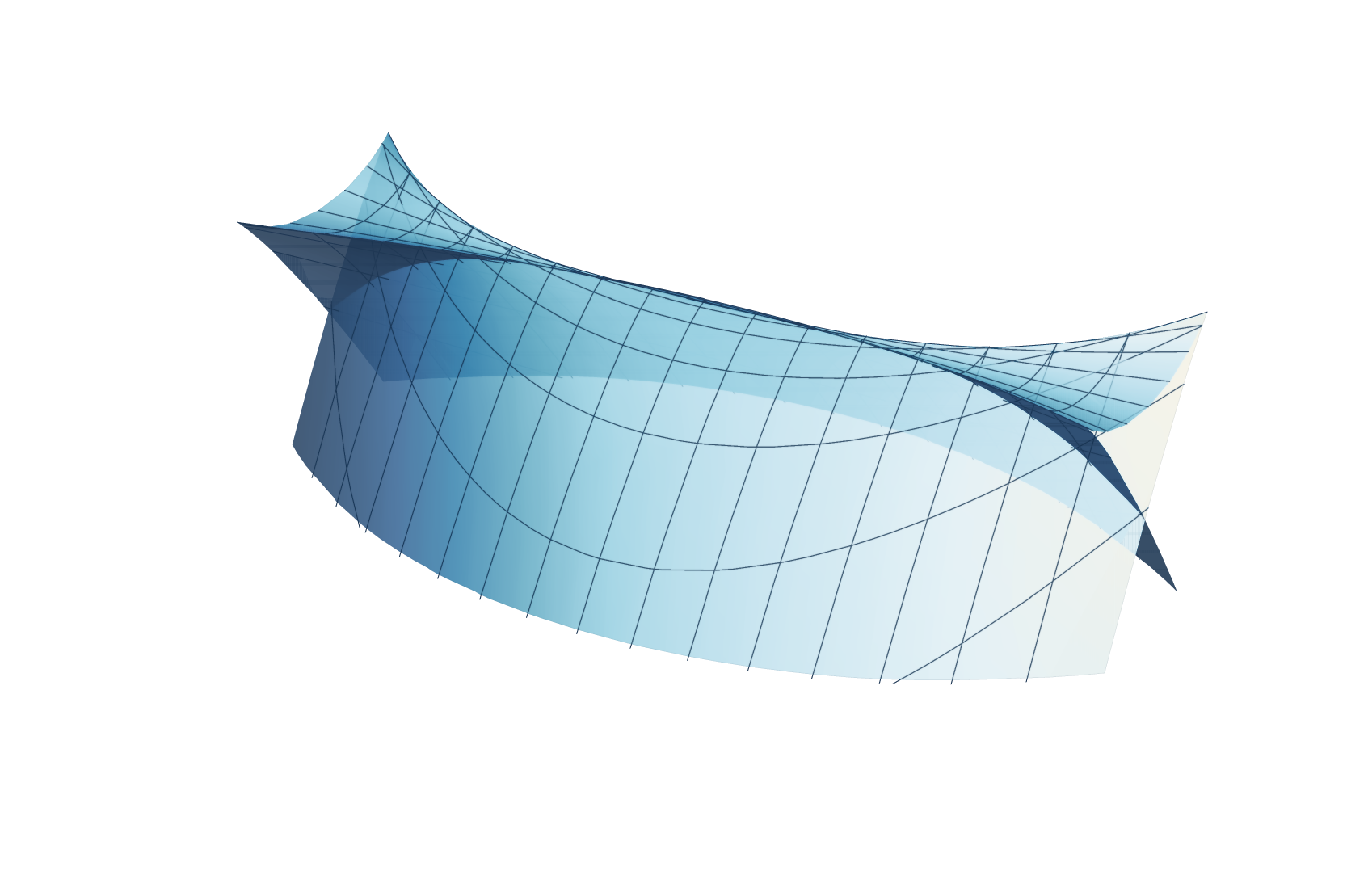}
\caption{A~cuspidal beaks singularity}
\label{fig:cuspidalBeaks}
\end{figure}

For a~reconstructible singular diagonal with a~simple zero of $\Delta_\alpha$, the~generic singularity in the~space of compatible $4$-jets is a~\textit{cuspidal beaks} singularity, also called a~\textit{double swallowtail}. Its normal form up to $\mathcal A$-equivalence is
\begin{align*}
(u,v)\mapsto
\bigl(u,\;u^2v-2v^3,\;3v^4-u^2v^2\bigr)
\end{align*}
at the~origin (see~\cite[p.~792 and Theorem~A.1]{IzumiyaSajiTakahashi2010}). A~cuspidal beaks singularity is illustrated in Figure~\ref{fig:cuspidalBeaks}.

\begin{prop}\label{prop:genericReconstructionAtSimpleInflection}
Let $\alpha\colon(-\varepsilon,\varepsilon)\to\mathbb{R}^3$ be a~smooth curve satisfying
\begin{align*}
\alpha'(0)\times\alpha''(0)=0\quad\text{and}\quad
\det\bigl(\alpha'(0),\alpha'''(0),e_3\bigr)\neq0.
\end{align*}
After shrinking the~interval, the~generators $\gamma$ and $\beta$ given by~\eqref{eq:gammaequation} and~\eqref{eq:betaequation} for $t\ne0$ extend smoothly through $0$. Set
\begin{align*}
c=
\frac{
\det\bigl(\alpha'(0),\alpha'''(0),\alpha^{(4)}(0)\bigr)
}{
2\Delta_\alpha'(0)^2
}.
\end{align*}
If $c\neq\pm1$, both generators are regular near~$0$ and have ordinary inflection points at~$0$, with parallel tangent lines. The~reconstructed map $\Psi_{(\gamma,\beta)}$ has a~cuspidal beaks singularity at~$(0,0)$ if and only if $c\notin\{-1,0,1\}$. This condition is open and dense in the~space of $4$-jets at~$0$ satisfying the~two hypotheses on $\alpha$.
\end{prop}

\begin{proof}
Since $\Delta_\alpha'(0)=\det\bigl(\alpha'(0),\alpha'''(0),e_3\bigr)\ne0$, Theorem~\ref{ThmIASSingularReconstruction} gives the~smooth extensions. Moreover, $\tau_\alpha(0)=\tau_\alpha'(0)=0$ and
\begin{align*}
\tau_\alpha''(0)&=\det\bigl(\alpha'(0),\alpha'''(0),\alpha^{(4)}(0)\bigr),
\end{align*}
because $\alpha'(0)\times\alpha''(0)=0$. Thus $\tau_\alpha/\Delta_\alpha^2$ extends smoothly with value~$c$ at~$0$. By~\eqref{eq:gammaSingcondition},
\begin{align*}
\gamma'(0)&=(1-c)(\pi\circ\alpha)'(0),&
\beta'(0)&=(1+c)(\pi\circ\alpha)'(0).
\end{align*}
For $c=\pm1$ one of these velocities vanishes. A~cuspidal beaks singularity is a~front with dense regular locus, so Proposition~\ref{prop:frontFromGenerators} excludes it in these cases.

Suppose $c\ne\pm1$. The~two generators are regular with parallel tangents at~$0$. By~\eqref{eq:gammaSingcondition}, their curvature determinants are $\Delta_\alpha$ multiplied by the~squares of the~respective velocity factors. Both determinants therefore have simple zeros at~$0$, giving ordinary inflections.

By Proposition~\ref{prop:frontFromGenerators} the~map is a~front, and it has rank one at~$(0,0)$. For a~front at a~point of rank one, the~criterion of Izumiya, Saji and Takahashi~\cite[Theorem~A.1]{IzumiyaSajiTakahashi2010} characterizes cuspidal beaks by
\begin{align*}
\dd\lambda=0,\qquad
\det\operatorname{Hess}\lambda<0,\qquad
\eta^2\lambda\ne0
\end{align*}
at the~point, where $\lambda$ is the~signed area density and $\eta$ spans the~kernel along the~singular set. These conditions are unchanged on multiplying $\lambda$ by a~smooth nonvanishing factor. By~\eqref{eq:dfdu} and~\eqref{eq:conormal}, we may therefore use
\begin{align*}
D(u,v)=\det\bigl(\gamma'(u),\beta'(v)\bigr).
\end{align*}
The~determinant $\det\bigl((\pi\circ\alpha)'(u),(\pi\circ\alpha)'(v)\bigr)$ and its first derivatives vanish at~$(0,0)$, since $(\pi\circ\alpha)''(0)$ is a~multiple of $(\pi\circ\alpha)'(0)$. Thus~\eqref{eq:gammaSingcondition} gives $\dd D(0,0)=0$, and differentiating twice gives
\begin{align*}
\operatorname{Hess}D(0,0)
=(1-c^2)\Delta_\alpha'(0)
\begin{pmatrix}-1&0\\0&1\end{pmatrix}.
\end{align*}
Its determinant is negative. Choose a~linear form $L$ with $L\bigl((\pi\circ\alpha)'(0)\bigr)=1$. Then $\eta=L\bigl(\beta'(v)\bigr)\partial_u-L\bigl(\gamma'(u)\bigr)\partial_v$ spans the~kernel along the~singular locus and
\begin{align*}
\eta(0,0)&=(1+c)\partial_u-(1-c)\partial_v,\\
\eta^2D(0,0)&=-4c(1-c^2)\Delta_\alpha'(0).
\end{align*}
The~criterion now gives the~claimed equivalence.

Finally, keeping the~$3$-jet fixed and varying $\alpha^{(4)}_3(0)$ preserves the~hypotheses and gives $\partial c/\partial\alpha^{(4)}_3(0)=1/\bigl(2\Delta_\alpha'(0)\bigr)\ne0$. Thus the~complement of the~three exceptional levels is relatively open and dense.
\end{proof}

We next consider the~opposite case in which $\Delta_\alpha$ has a~simple zero but $\tau_\alpha$ is nonzero there. Two elementary estimates will describe the~limits of the~reconstructed map.

\begin{lem}\label{lemTechnical1}
Let $b>0$ and let $h\colon(-b,b)^2\to\mathbb R$ be a~smooth function. Set
\begin{align*}
D=\left\{(u,v)\in(-b,b)^2\colon uv>0\right\}\cup\{(0,0)\},
\end{align*}
and define $H\colon D\to\mathbb R$ by $H(u,v)=(u-v)h(u,v)/(uv)$ for $(u,v)\neq(0,0)$ and $H(0,0)=0$. Then the~following statements hold.
\begin{enumerate}[(a)]
\item\label{lemLimitA} The~restriction $H|_{D'}$ is continuous at $(0,0)$, where
\begin{align}
D'=\left\{(u,v)\in D\colon |u-v|\leqslant C|u+v|^a\right\},
\qquad C>0,\quad a>2.
\label{eq:lemdprim}
\end{align}
\item\label{lemLimitB} If $h(0,0)\neq0$, then $|H(u,v)|\to+\infty$ as $(u,v)\to(0,0)$ through $D''\setminus\{(0,0)\}$, where
\begin{align}
D''=\left\{(u,v)\in D\colon |u-v|\geqslant C|u+v|^a\right\},
\qquad C>0,\quad 1<a<2.
\label{eq:lemdsecundo}
\end{align}
\item\label{lemLimitC} For every $C\in\mathbb R$,
\begin{align*}
\lim_{x\to0}H(x+Cx^2,x-Cx^2)=2C h(0,0).
\end{align*}
\item\label{lemLimitD} If $h(0,0)\neq0$, then, for every sufficiently small nonzero $u_0$ and $v_0$,
\begin{align*}
\lim_{\substack{(u,v)\to(0,v_0)\\(u,v)\in D}}|H(u,v)|
=\lim_{\substack{(u,v)\to(u_0,0)\\(u,v)\in D}}|H(u,v)|
=+\infty.
\end{align*}
\end{enumerate}
\end{lem}
\begin{proof}
Put $x=u+v$ and $y=u-v$, so $4uv=x^2-y^2>0$ away from the~origin. On $D'$ and for sufficiently small nonzero $x$,
\begin{align*}
|H(u,v)|\leqslant
\frac{4C|x|^{a-2}}{1-C^2|x|^{2a-2}}\,|h(u,v)|.
\end{align*}
This tends to zero when $a>2$, proving~(a). On $D''$ away from the~origin,
\begin{align*}
|H(u,v)|\geqslant\frac{4|y|}{x^2}|h(u,v)|
\geqslant 4C|x|^{a-2}|h(u,v)|.
\end{align*}
If $1<a<2$ and $h(0,0)\neq0$, this tends to infinity, proving~(b).

For~(c), direct substitution gives
\begin{align*}
H(x+Cx^2,x-Cx^2)
=\frac{2C}{1-C^2x^2}h(x+Cx^2,x-Cx^2).
\end{align*}
For~(d), continuity and $h(0,0)\neq0$ imply that $h$ is bounded away from zero in a~neighbourhood of the~origin. Near $(0,v_0)$, the~factor $|(u-v)/v|$ tends to $1$, while $1/|u|$ tends to infinity. The~argument near $(u_0,0)$ is analogous.
\end{proof}

\begin{lem}\label{lemTechnical2}
Let $D$ and $h$ be as in Lemma~\ref{lemTechnical1} and let $k\geqslant2$ be an~integer. Define $H,G\colon D\to\mathbb R$ by $H(u,v)=u^kh(u,v)/v$ and $G(u,v)=v^kh(u,v)/u$ off the~origin, and by $H(0,0)=G(0,0)=0$. Their restrictions to
\begin{align}
D'=\left\{(u,v)\in D\colon |u-v|\leqslant C|u+v|^a\right\}
\label{eq:lem2dprim}
\end{align}
are continuous at $(0,0)$ whenever either $C>0$ and $a>1$, or $0<C<1$ and $a=1$.
\end{lem}
\begin{proof}
In either case there is a~constant $0<c<1$ such that $|u-v|\leqslant c|u+v|$ near the~origin in $D'$. Thus both $|u/v|$ and $|v/u|$ are bounded by $(1+c)/(1-c)$ off the~origin. The~claim follows since $k\geqslant2$.
\end{proof}

\begin{thm}\label{thm:discontinuousIAS}
Let $\alpha\colon I\to\mathbb R^3$ be a~smooth curve on an~open interval. Suppose that at $t_0\in I$ we have
\begin{align*}
\Delta_\alpha(t_0)=0,\qquad
\Delta_\alpha'(t_0)\ne0,\qquad
\tau_\alpha(t_0)\ne0.
\end{align*}
After shrinking $I$ about $t_0$, set
\begin{align*}
D=\left\{(u,v)\in I^2\colon (u-t_0)(v-t_0)>0\right\}\cup\{(t_0,t_0)\},
\end{align*}
and fix the~value $\Psi(t_0,t_0)=\alpha(t_0)$. There is a~unique map $\Psi\colon D\to\mathbb R^3$ with this value which, on each component of $D\setminus\{(t_0,t_0)\}$, is a~center-chord map in the~given variables $(u,v)$ with singular diagonal $\Psi(t,t)=\alpha(t)$. Its regular locus is dense in each component and has affine normal~$e_3$.

Away from the~vertex, the~map has the~expansion
\begin{align*}
\Psi(u,v)
&=-\frac{\tau_\alpha(t_0)}{2\Delta_\alpha'(t_0)^2}
\left(\frac1{v-t_0}-\frac1{u-t_0}\right)\alpha'(t_0)
+\frac{\tau_\alpha(t_0)^2}{4\Delta_\alpha'(t_0)^3}
\ln\left(\frac{u-t_0}{v-t_0}\right)e_3\\
&\quad+\left(\frac{u-t_0}{v-t_0}K(u)-\frac{v-t_0}{u-t_0}K(v)\right)e_3\\
&\quad+\left(\frac{(v-t_0)^3}{u-t_0}F(v)+\frac{(u-t_0)^3}{v-t_0}F(u)\right)e_3+G(u,v),
\end{align*}
where $K,F\colon I\to\mathbb R$ and $G\colon I^2\to\mathbb R^3$ are smooth and $G(t_0,t_0)=\alpha(t_0)$. In particular, the~following assertions hold.
\begin{enumerate}[(a)]
\item The~set of finite limits of $\Psi(u_n,v_n)$ over all sequences $(u_n,v_n)\in D\setminus\{(t_0,t_0)\}$ converging to $(t_0,t_0)$ is the~entire tangent line $\alpha(t_0)+\mathbb R\alpha'(t_0)$. Thus $\Psi$ is discontinuous at the~vertex.
\item For every $a>2$ and $C>0$, its restriction to
\begin{align*}
D'=\left\{(u,v)\in D\colon |u-v|\leqslant C|u+v-2t_0|^a\right\}
\end{align*}
is continuous at $(t_0,t_0)$, with limiting value $\alpha(t_0)$.
\end{enumerate}
\end{thm}
\begin{proof}
Translate the~parameter and the~curve so that $t_0=0$ and $\alpha(0)=0$. Shrink $I$ so that $\Delta_\alpha$ vanishes only at~$0$ and $\sigma_{\alpha,\gamma}\sigma_{\alpha,\beta}=\Delta_\alpha^4-\tau_\alpha^2\ne0$ throughout~$I$. On each component of $I\setminus\{0\}$, Theorem~\ref{ThmIASSingularReconstruction} gives the~unique reconstruction with singular diagonal and a~dense regular locus. The~assigned value at the~vertex completes the~definition on~$D$.

Write $q=(\beta-\gamma)/2$. By~\eqref{eq:gammaequation}--\eqref{eq:betaequation}, $tq(t)$ extends smoothly through~$0$. Taylor's formula and~\eqref{eq:gammaSingcondition} give
\begin{align*}
q(t)&=\frac rt+s+t h(t),&
q'(t)&=\frac{\tau_\alpha(t)}{\Delta_\alpha(t)^2}(\pi\circ\alpha)'(t)
\end{align*}
for constant vectors $r,s\in\mathbb R^2$ and a~smooth planar map $h$. Multiplying the~second equality by $t^2$ and passing to the~limit gives
\begin{align*}
r=-\frac{\tau_\alpha(0)}{\Delta_\alpha'(0)^2}(\pi\circ\alpha)'(0)\ne0,
\end{align*}
since $\Delta_\alpha'(0)=\det\bigl((\pi\circ\alpha)'(0),(\pi\circ\alpha)'''(0)\bigr)\ne0$. Also $(\pi\circ\alpha)''(0)$ is parallel to $r$, so $\det\bigl(r,(\pi\circ\alpha)(t)\bigr)$ is smoothly divisible by $t^3$.

The~planar part of $\Psi$ is
\begin{align*}
\frac{\gamma(u)+\beta(v)}2
=\frac r2\left(\frac1v-\frac1u\right)
+\frac{(\pi\circ\alpha)(u)+(\pi\circ\alpha)(v)+v h(v)-u h(u)}2.
\end{align*}
The~second term is smooth. To compute the~height, use
\begin{align}
\label{eq:proof3rdCoordinatePsi}
\begin{aligned}
f(u,v)&=\alpha_3(\varepsilon)
+\frac14\Bigl(\det\bigl(\beta(v),\gamma(u)\bigr)-\det\bigl(\beta(\varepsilon),\gamma(\varepsilon)\bigr)\Bigr)\\
&\quad+\frac14\left(\int_\varepsilon^u\det\bigl(\gamma'(t),\gamma(t)\bigr)\,\dd t
-\int_\varepsilon^v\det\bigl(\beta'(t),\beta(t)\bigr)\,\dd t\right),
\end{aligned}
\end{align}
with $\varepsilon$ in the~same component as $u$ and~$v$.

Substitute $\gamma=\pi\circ\alpha-q$ and $\beta=\pi\circ\alpha+q$ in~\eqref{eq:proof3rdCoordinatePsi}. Modulo a~smooth function of $(u,v)$, the~mixed determinant is
\begin{align*}
\det\bigl(\beta(v),\gamma(u)\bigr)
&=\det(s,r)\left(\frac1v-\frac1u\right)
-\frac u v\det\bigl(r,h(u)\bigr)+\frac v u\det\bigl(r,h(v)\bigr)\\
&\quad+\frac{\det\bigl(r,(\pi\circ\alpha)(v)\bigr)}{u}
+\frac{\det\bigl(r,(\pi\circ\alpha)(u)\bigr)}{v}.
\end{align*}
In the~integrands, all terms involving $\pi\circ\alpha$ extend smoothly by the~divisibility just proved. The~remaining term is
\begin{align*}
\det\bigl(q'(t),q(t)\bigr)
=\frac{\det(s,r)}{t^2}-\frac{2\det\bigl(r,h(0)\bigr)}{t}
+\text{a smooth function of }t.
\end{align*}
Hence, up to smooth terms, the~difference of the~two integrals is
\begin{align*}
\det(s,r)\left(\frac1v-\frac1u\right)
-2\det\bigl(r,h(0)\bigr)\ln\left(\frac uv\right).
\end{align*}
Combining the~terms gives the~expansion with
\begin{align*}
K(t)&=-\frac14\det\bigl(r,h(t)\bigr),&
F(t)&=\frac{\det\bigl(r,(\pi\circ\alpha)(t)\bigr)}{4t^3},
\end{align*}
where $F$ extends smoothly to~$0$. To identify the~pole in the~height, note that $\alpha_3'=\det\bigl(q,(\pi\circ\alpha)'\bigr)$ off~$0$ by~\eqref{eq:dfdu}. Since $\det\bigl(r,(\pi\circ\alpha)'(t)\bigr)=O(t^2)$, we have
\begin{align*}
\alpha_3'(0)=\det\bigl(s,(\pi\circ\alpha)'(0)\bigr),\qquad
\frac12\det(s,r)=-\frac{\tau_\alpha(0)}{2\Delta_\alpha'(0)^2}\alpha_3'(0).
\end{align*}
For the~logarithmic coefficient, the~two expressions for $q'$ give
\begin{align*}
\det\bigl(r,h(0)\bigr)
&=\lim_{t\to0}\det\bigl(r,q'(t)\bigr)\\
&=\lim_{t\to0}\frac{\tau_\alpha(t)}{\Delta_\alpha(t)^2}
\det\bigl(r,(\pi\circ\alpha)'(t)\bigr)
=-\frac{\tau_\alpha(0)^2}{2\Delta_\alpha'(0)^3},
\end{align*}
using $\det\bigl((\pi\circ\alpha)'(0),(\pi\circ\alpha)'''(0)\bigr)=\Delta_\alpha'(0)$ in the~quadratic term. The~smooth remainders on the~two components come from the~same expressions up to additive height constants. These constants agree because on the~diagonal all displayed terms other than $G$ tend to zero and $\Psi(t,t)=\alpha(t)$. This also proves $G(0,0)=\alpha(0)$.

As $(u,v)$ tends to the~vertex through $uv>0$, the~identity $r\ne0$ shows that convergence of the~planar part is equivalent to convergence of $1/v-1/u$ to a~finite value. In that case $u/v=1+u(1/v-1/u)\to1$, so the~logarithmic and $K$ terms tend to zero, as do the~cubic quotients by Lemma~\ref{lemTechnical2} with $k=3$ and $a=1$. The~limit therefore lies on the~tangent line. Along $(u,v)=(x+Cx^2,x-Cx^2)$, Lemma~\ref{lemTechnical1}\textup{(c)} with $h=1$ gives $1/v-1/u\to2C$. Since $C$ is arbitrary and the~pole coefficient is nonzero, every point of the~line occurs. This proves~\textup{(a)}. On $D'$, Lemma~\ref{lemTechnical1}\textup{(a)} gives $1/v-1/u\to0$, proving~\textup{(b)}.
\end{proof}

The~singular-diagonal hypothesis in Theorem~\ref{thm:discontinuousIAS} is essential. For example, take $\alpha(t)=(t,t^3,t^2)$ near~$0$, so that $\Delta_\alpha=6t$ and $\tau_\alpha=-12$. For $b\in\mathbb R$, put
\begin{align*}
 Q_b(t)=(b,2t+3bt^2),\qquad \gamma_b=\pi\circ\alpha+Q_b,\qquad \beta_b=\pi\circ\alpha-Q_b.
\end{align*}
The~height normalized by $f_b(0,0)=0$ satisfies $\frac{\dd}{\dd t}f_b(t,t)=\det\bigl((\pi\circ\alpha)'(t),Q_b(t)\bigr)=2t$. Thus every map in this family has the~prescribed diagonal values. Moreover, $\det\bigl(\gamma_b'(t),\beta_b'(t)\bigr)=-4-12bt$, so each of these maps is regular near~$(0,0)$. For the~singular diagonal, formulas~\eqref{eq:gammaequation}--\eqref{eq:betaequation} give the~first coordinate
\begin{align*}
 \frac{u+v}{2}+\frac16\left(\frac1v-\frac1u\right).
\end{align*}
Along $(u,v)=(s+Cs^2,s-Cs^2)$ this coordinate tends to $C/3$, exhibiting the~discontinuity at the~vertex.

\begin{figure}[htbp]
    \centering
    \includegraphics[width=0.4\linewidth]{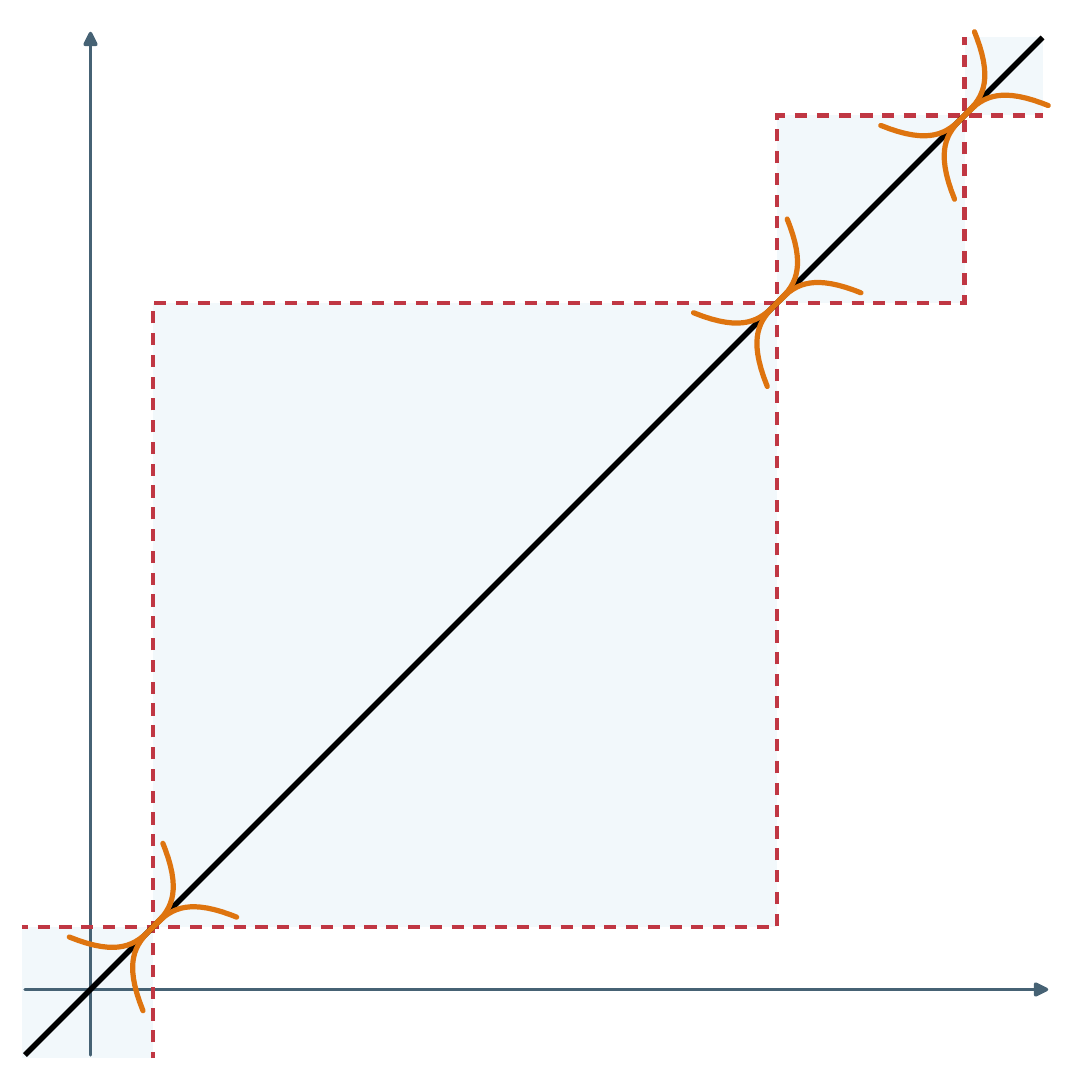}
\caption{Parameter squares and approach regions near the~singular diagonal}
    \label{fig:discontinuousIASDomain}
\end{figure}

Figure~\ref{fig:discontinuousIASDomain} illustrates the~square parameter domains $J\times J$ corresponding to consecutive components $J$ of $I\setminus\Delta_\alpha^{-1}(0)$. The~black line is the~diagonal $u=v$, on which $\Psi(t,t)=\alpha(t)$. Near a~common vertex $(t_0,t_0)$ satisfying the~hypotheses of Theorem~\ref{thm:discontinuousIAS}, the~two adjacent squares correspond locally to $(u-t_0)(v-t_0)>0$, and the~vertex itself is included in the~domain. The~orange curves illustrate the~boundaries of the~approach regions
\begin{align*}
\left\{(u,v)\in D\colon
|u-v|\leqslant C|u+v-2t_0|^a\right\},
\qquad C>0,\quad a>2,
\end{align*}
drawn here for $a=3$. In these regions the~map tends to $\alpha(t_0)$ at the~vertex. After shifting the~vertex to the~origin, Lemma~\ref{lemTechnical1}\textup{(b)} shows that the~norm of the~planar part tends to infinity on $D''$ as defined in~\eqref{eq:lemdsecundo}. By part~\textup{(d)}, the~same holds on approaching a~nearby point of either edge other than the~vertex.

\begin{prop}
Suppose that $0\in I$ and that $\alpha\colon I\to\mathbb R^3$ satisfies the~hypotheses of Theorem~\ref{ThmIASSingularReconstruction}. If the~image of $\alpha$ lies in the~plane $z=Ax+By+C$, then the~generators of $\Psi^\alpha$ are the~translates
\begin{align*}
\gamma&=\pi\circ\alpha+(-B,A),&
\beta&=\pi\circ\alpha-(-B,A),
\end{align*}
with $u_0=v_0=0$ and $z_0=\alpha_3(0)$ in~\eqref{eq:definitionf}.
\end{prop}

\begin{proof}
Since $\alpha_3=A\alpha_1+B\alpha_2+C$, direct differentiation gives
\begin{align*}
\alpha'(t)\times\alpha''(t)
=
\Delta_\alpha(t)(-A,-B,1).
\end{align*}
The~formulas follow from~\eqref{eq:gammaequation}--\eqref{eq:betaequation} wherever $\Delta_\alpha\ne0$, and elsewhere by continuity.
\end{proof}

\subsection{Pairs of Singular Curves and Uniqueness}

We now consider two singular curves meeting at a~pseudo~$D_4^+$ point or at a~Shcherbak point. Both reconstructions admit the~same explicit formula. Suppose that $\alpha(v)=\Psi(0,v)$ and $\delta(u)=\Psi\bigl(u,r(u)\bigr)$ for a~center-chord map $\Psi$, where $r(u)=0$ in the~first case and $r(u)=u$ in the~second. Then
\begin{align}\label{eq:tracePairReconstruction}
\Psi(u,v)&=\delta(u)+\alpha(v)-\alpha\bigl(r(u)\bigr)\notag\\
&\quad+\det\Bigl(\alpha(v)-\alpha\bigl(r(u)\bigr),\delta(u)-\alpha\bigl(r(u)\bigr),e_3\Bigr)e_3.
\end{align}
Indeed, the~horizontal projection follows from~\eqref{eq:iasparameterization}. By~\eqref{eq:dfdu},
\begin{align*}
\partial_v\Psi_3(u,v)-\alpha_3'(v)
&=\tfrac14\det\bigl(\beta'(v),\gamma(u)-\gamma(0)\bigr)\\
&=\det\Bigl(\alpha'(v),\delta(u)-\alpha\bigl(r(u)\bigr),e_3\Bigr).
\end{align*}
Integrating from $r(u)$ to $v$ gives the~formula. Thus the~parametrized traces determine the~map uniquely whenever a~realization exists.

\begin{thm}\label{thm:twoCuspCurvesPseudoD4}
Let $\alpha,\delta\colon I\to\mathbb R^3$ be smooth curves on an~open interval containing~$0$, with $p=\alpha(0)=\delta(0)$. Suppose that both curves have an~ordinary cusp at~$0$, that is,
\begin{align*}
\alpha'(0)=\delta'(0)=0,\qquad
\alpha''(0)\times\alpha'''(0)\ne0,\qquad
\delta''(0)\times\delta'''(0)\ne0.
\end{align*}
Assume that the~limiting tangent vectors $\alpha''(0)$ and $\delta''(0)$ are linearly independent and that the~limiting osculating planes $p+\operatorname{span}\bigl\{\eta''(0),\eta'''(0)\bigr\}$, $\eta\in\{\alpha,\delta\}$, coincide and are transverse to~$e_3$. Suppose further that, for $t\in I\setminus\{0\}$,
\begin{align}
\tau_\alpha(t)&=\Delta_\alpha(t)^2\ne0,\label{eq:twoCuspsAlpha}\\
\tau_\delta(t)&=-\Delta_\delta(t)^2\ne0.\label{eq:twoCuspsDelta}
\end{align}
Then, after shrinking $I$ if necessary, there exists a~unique germ of a~center-chord improper affine sphere $\Psi\colon I^2\to\mathbb R^3$ with affine normal~$e_3$ on its regular locus for which the~two axes are singular and
\begin{align*}
\alpha(t)=\Psi(0,t),\qquad \delta(t)=\Psi(t,0).
\end{align*}
The~singular locus consists precisely of these two axes. At~$(0,0)$ the~map $\Psi$ has a~pseudo~$D_4^+$ singularity with value~$p$.
\end{thm}
\begin{proof}
For $\eta\in\{\alpha,\delta\}$, Taylor expansion gives
\begin{align*}
\eta'(t)\times\eta''(t)
&=\frac{t^2}{2}\bigl(\eta''(0)\times\eta'''(0)\bigr)+O(t^3).
\end{align*}
By transversality, the~third component $\Delta_\eta$ has a~zero of order two. Thus Theorem~\ref{ThmIASSingularReconstruction} applies to both curves. Their normalized conormals extend smoothly to~$0$, where
\begin{align*}
\lim_{t\to0}\frac{\eta'(t)\times\eta''(t)}{\Delta_\eta(t)}
&=\frac{\eta''(0)\times\eta'''(0)}{\det\bigl(\eta''(0),\eta'''(0),e_3\bigr)}.
\end{align*}
The~right-hand side is the~same for both curves, since the~limiting osculating planes coincide.

Let $(\gamma_\eta,\beta_\eta)$ be the~generators reconstructed from $\eta$. By~\eqref{eq:gammaequation}--\eqref{eq:betaequation}, the~two pairs agree at~$0$. Equations~\eqref{eq:twoCuspsAlpha}--\eqref{eq:twoCuspsDelta} and~\eqref{eq:dbetadgammaEquations} give $\gamma_\alpha'=0$ and $\beta_\delta'=0$ away from~$0$, hence everywhere by continuity. Set $\gamma=\gamma_\delta$ and $\beta=\beta_\alpha$. The~reconstructed pairs are therefore
\begin{align*}
(\gamma_\alpha,\beta_\alpha)&=\bigl(\gamma(0),\beta\bigr),&
(\gamma_\delta,\beta_\delta)&=\bigl(\gamma,\beta(0)\bigr).
\end{align*}
Normalize $\Psi=\Psi_{(\gamma,\beta)}$ by $\Psi(0,0)=p$. Along $u=0$, formula~\eqref{eq:definitionf} uses only $\gamma(0)$ and $\beta$, so $\Psi(0,t)$ equals the~diagonal reconstruction of~$\alpha$ at~$t$. Similarly, $\Psi(t,0)=\delta(t)$.

Since $\gamma'=2(\pi\circ\delta)'$ and $\beta'=2(\pi\circ\alpha)'$, the~generators have ordinary cusps at~$0$. Indeed,
\begin{align*}
\det\bigl(\gamma''(0),\gamma'''(0)\bigr)&=4\det\bigl(\delta''(0),\delta'''(0),e_3\bigr)\ne0,\\
\det\bigl(\beta''(0),\beta'''(0)\bigr)&=4\det\bigl(\alpha''(0),\alpha'''(0),e_3\bigr)\ne0.
\end{align*}
The~projection $\pi$ restricts to an~affine isomorphism on the~common limiting osculating plane. Thus the~limiting tangents of the~generators are nonparallel. Writing $\gamma'(u)=uG(u)$ and $\beta'(v)=vB(v)$, we get
\begin{align*}
\det\bigl(\gamma'(u),\beta'(v)\bigr)&=uv\det\bigl(G(u),B(v)\bigr),&
\det\bigl(G(0),B(0)\bigr)&=\det\bigl(\gamma''(0),\beta''(0)\bigr)\ne0.
\end{align*}
The~singular locus is therefore the~union of the~axes near~$(0,0)$, and the~regular locus is dense. Theorem~\ref{thm:PseudoD4PlusIAS} gives the~pseudo~$D_4^+$ singularity.

Uniqueness follows from~\eqref{eq:tracePairReconstruction} with $r=0$. Separate reparametrizations of the~two curves simply reparametrize the~two asymptotic coordinates.
\end{proof}

We next reconstruct a~Shcherbak singularity from two regular space curves with a~common tangent. The~compatibility condition below matches points on the~two curves through a~shared planar generator.

\begin{thm}\label{thm:twoRegularCurvesShcherbak}
Let $\alpha,\delta\colon I\to\mathbb R^3$ be admissible curves on an~open interval containing~$0$, with $p=\alpha(0)=\delta(0)$. Write
\begin{align*}
\nu_\eta(t)&=\frac{\eta'(t)\times\eta''(t)}{\Delta_\eta(t)},
\qquad \eta\in\{\alpha,\delta\}.
\end{align*}
Assume that, for all $t\in I$,
\begin{align}
\tau_\alpha(t)&=\Delta_\alpha(t)^2,\label{eq:shcherbakRegularBranch}\\
\nu_\delta(t)-\nu_\alpha(t)&=e_3\times\bigl(\delta(t)-\alpha(t)\bigr),\label{eq:shcherbakCompatibility}
\end{align}
and that
\begin{align*}
\sigma_{\delta,\gamma}(0)=0,\qquad \sigma'_{\delta,\gamma}(0)\ne0.
\end{align*}
Then, after shrinking $I$ if necessary, there exists a~unique germ of a~center-chord improper affine sphere $\Psi\colon I^2\to\mathbb R^3$ with affine normal~$e_3$ on its regular locus, for which the~axis $u=0$ and the~diagonal $u=v$ are singular and
\begin{align*}
\alpha(t)=\Psi(0,t),\qquad \delta(t)=\Psi(t,t).
\end{align*}
These two branches exhaust the~singular set. The~map $\Psi$ has a~Shcherbak singularity at~$(0,0)$ with value~$p$.
\end{thm}
\begin{proof}
For $\eta\in\{\alpha,\delta\}$, let $(\gamma_\eta,\beta_\eta)$ be the~pair reconstructed by Proposition~\ref{prop:BetaGammaCondDependentAlpha}. By~\eqref{eq:betaequation},
\begin{align*}
\beta_\eta(t)&=(\pi\circ\eta)(t)+\bigl(-\nu_{\eta,2}(t),\nu_{\eta,1}(t)\bigr).
\end{align*}
Since both conormals have third component~$1$, equation~\eqref{eq:shcherbakCompatibility} is equivalent to $\beta_\delta=\beta_\alpha$. Also, $\gamma_\alpha$ is constant by~\eqref{eq:shcherbakRegularBranch} and~\eqref{eq:dbetadgammaEquations}. At $t=0$ the~planar midpoints agree, so $\gamma_\alpha\equiv\gamma_\delta(0)$.

Take $\gamma=\gamma_\delta$, $\beta=\beta_\delta$ and normalize $\Psi=\Psi_{(\gamma,\beta)}$ by $\Psi(0,0)=p$. Proposition~\ref{prop:BetaGammaCondDependentAlpha} gives $\Psi(t,t)=\delta(t)$. Since $(\gamma_\alpha,\beta_\alpha)=\bigl(\gamma(0),\beta\bigr)$, the~same height formula~\eqref{eq:definitionf} gives $\Psi(0,t)=\alpha(t)$. Uniqueness follows from~\eqref{eq:tracePairReconstruction} with $r(u)=u$.

To determine the~singular set, write $a=\sigma_{\delta,\gamma}/\Delta_\delta^2$. By~\eqref{eq:dbetadgammaEquations},
\begin{align*}
\gamma'&=a(\pi\circ\delta)',&
\beta'&=(2-a)(\pi\circ\delta)'.
\end{align*}
Thus
\begin{align*}
\det\bigl(\gamma'(u),\beta'(v)\bigr)
&=a(u)\bigl(2-a(v)\bigr)\det\bigl(\delta'(u),\delta'(v),e_3\bigr).
\end{align*}
The~first factor has a~simple zero at~$u=0$ and the~second is nonzero near~$0$. The~last determinant vanishes on the~diagonal and its $v$-derivative at~$(0,0)$ is $\Delta_\delta(0)\ne0$. By the~implicit function theorem it vanishes locally only on the~diagonal. Proposition~\ref{PropSingIAS} gives the~asserted singular set and hence density of the~regular locus.

Finally, by Proposition~\ref{prop:BetaGammaCondDependentAlpha}, $\gamma$ has an~ordinary cusp at~$0$ and $\beta$ is regular with nonzero curvature there. Since
\begin{align*}
\gamma''(0)&=a'(0)(\pi\circ\delta)'(0),&
\beta'(0)&=2(\pi\circ\delta)'(0),
\end{align*}
their tangent lines are parallel. Theorem~\ref{thm25ShchConditions}\textup{(c)} gives the~Shcherbak singularity.
\end{proof}

\begin{rem}
Condition~\eqref{eq:shcherbakCompatibility} is necessary for the~stated parametrizations. Indeed, along both singular curves Proposition~\ref{prop:BetaGammaCondDependentAlpha} recovers the~same point $\beta(t)$, paired with $\gamma(0)$ on $\alpha$ and with $\gamma(t)$ on $\delta$. If the~parameters have not been matched in advance, the~regularity of $\beta$ makes the~matching unique whenever it exists. More precisely, for a~local reparametrization $\varphi$ fixing~$0$, the~chain rule gives $\nu_{\alpha\circ\varphi}=\nu_\alpha\circ\varphi$. Thus $\beta_{\alpha\circ\varphi}=\beta_\alpha\circ\varphi$, and local injectivity of $\beta_\alpha$ determines $\varphi$ from $\beta_\alpha\circ\varphi=\beta_\delta$.
\end{rem}

\begin{rem}
There is a~symmetric version of Theorem~\ref{thm:twoRegularCurvesShcherbak}. Replace~\eqref{eq:shcherbakRegularBranch} and~\eqref{eq:shcherbakCompatibility} by
\begin{align*}
\tau_\alpha(t)&=-\Delta_\alpha(t)^2,\\
\nu_\delta(t)-\nu_\alpha(t)&=-e_3\times\bigl(\delta(t)-\alpha(t)\bigr),
\end{align*}
and require $\sigma_{\delta,\beta}$ to have a~simple zero at~$0$. Now $\beta_\alpha$ is constant and $\gamma_\alpha=\gamma_\delta$. The~same conclusions hold with $\alpha(t)=\Psi(t,0)$ and $\delta(t)=\Psi(t,t)$. The~singular set is the~union of $v=0$ and $u=v$. Indeed, reflection in the~horizontal plane reverses the~sign of $\tau_\eta$, preserves $\Delta_\eta$ and interchanges the~reconstructed generators. Applying the~theorem to the~reflected curves and interchanging $u$ and $v$ gives the~claim by~\eqref{eq:definitionf}.
\end{rem}

\begin{rem}
The~equalities $\tau_\alpha=\Delta_\alpha=0$ do not force a~regular space curve $\alpha$ to be a~straight line. They hold for every curve in an~affine plane parallel to~$e_3$. Conversely, on any subinterval where $\alpha'\times\alpha''\ne0$, vanishing torsion implies planarity, and $\Delta_\alpha=0$ makes the~plane parallel to~$e_3$.

If $\alpha$ is a~regular singular trace of a~center-chord map, the~condition $\Delta_\alpha\equiv0$ alone gives $\alpha'\times\alpha''\equiv0$ by~\eqref{eq:singularCurveConormalIdentity}. Thus $\alpha$ lies in an~affine line. The~line cannot be vertical, since $\nu\cdot\alpha'=0$ and $\nu\cdot e_3=1$.

Conversely, every nonvertical line admits distinct realizations as a~singular trace. Write it as $\alpha(t)=(x_0+td,z_0+th)$ with $d\in\mathbb R^2\setminus\{0\}$. Choose $b\in\mathbb R^2$ with $\det(d,x_0-b)=h$, and set
\begin{align*}
\gamma(t)&=2(x_0+td)-b,&
\beta(v)&=b+v^2w+v^3q,
\qquad \det(w,q)\ne0.
\end{align*}
Then $\Psi(t,0)=\alpha(t)$ by~\eqref{eq:dfdu} after normalizing the~initial height. The~determinant
\begin{align*}
\det\bigl(\gamma'(t),\beta'(v)\bigr)&=4v\det(d,w)+6v^2\det(d,q)
\end{align*}
has a~simple zero along $v=0$ if $w$ is transverse to $d$, and a~double zero if $w$ is parallel to $d$. Both choices give a~dense regular locus. The~germs are inequivalent. Indeed, by~\eqref{eq:conormal} the~ideal of the~$2\times2$ minors of $\dd\Psi$ is generated by this determinant, and the~chain rule makes its order invariant under source and target diffeomorphisms.
\end{rem}

\begin{rem}
If $\tau_\alpha^2=\Delta_\alpha^4\ne0$ throughout an~interval, the~continuous ratio $\tau_\alpha/\Delta_\alpha^2$ is constantly $1$ or $-1$. Thus exactly one of the~reconstructed generators is constant by~\eqref{eq:dbetadgammaEquations}. The~other is regular with nonzero curvature by Proposition~\ref{prop:BetaGammaCondDependentAlpha}.
\end{rem}

\begin{rem}
In the~preceding case, $\alpha$ still admits inequivalent realizations as a~singular trace of a~center-chord improper affine sphere. Suppose, for instance, that $\beta\equiv b$. Replace it by a~planar curve $\widetilde\beta$ with an~ordinary cusp at~$0$ and $\widetilde\beta(0)=b$. After height normalization, $\Psi_{(\gamma,\widetilde\beta)}(t,0)=\alpha(t)$ by~\eqref{eq:definitionf}. The~regular locus is dense near this trace because $\gamma$ has nonzero curvature and $\widetilde\beta$ is regular for small $v\ne0$. At any fixed $t_0$, choosing the~limiting tangent of $\widetilde\beta$ transverse or parallel to $\gamma'(t_0)$ gives, respectively, a~$(2,5)$ cuspidal edge or a~Shcherbak singularity by Theorem~\ref{thm:AllSingularitiesFromGenerators}. This generalizes the~example in Remark~\ref{rem:diagonalReconstructionUniqueness}. The~case of constant $\gamma$ is analogous.

More generally, if a~center-chord map has one-dimensional image, then $\det\bigl(\gamma'(u),\beta'(v)\bigr)=0$ for every $(u,v)$. If neither generator is constant, fixing a~nonzero derivative of each in turn shows that both generators lie in affine lines with a~common direction $d$. Writing $\gamma=c+g d$ and $\beta=b+h d$ with scalar functions $g,h$, we have
\begin{align*}
\Psi(u,v)-\Psi(u_0,v_0)
&=\bigl(g(u)-g(u_0)+h(v)-h(v_0)\bigr)
\left(\frac d2,\frac14\det(d,c-b)\right)
\end{align*}
by~\eqref{eq:dfdu}. Thus, if neither generator is constant, the~entire image lies in an~affine line.
\end{rem}

\begin{prop}
Let $\alpha\colon (-\varepsilon,\varepsilon)\to\mathbb{R}^3$ be an~analytic curve. Then
\begin{align*}
\alpha^{(k)}(0)\times\alpha^{(\ell)}(0)=0
\qquad\text{for all }k,\ell\geqslant1
\end{align*}
if and only if, after possibly shrinking $\varepsilon$, the~image of $\alpha$ is contained in an~affine line through $\alpha(0)$.
\end{prop}

\begin{proof}
Suppose first that all the~stated cross products vanish. If $\alpha^{(k)}(0)=0$ for every $k\geqslant1$, analyticity implies that $\alpha$ is constant near~$0$, and the~conclusion follows. Otherwise, choose $m\geqslant1$ such that $v:=\alpha^{(m)}(0)\neq0$. The~hypothesis implies that every $\alpha^{(k)}(0)$, $k\geqslant1$, is a~scalar multiple of~$v$. Hence the~convergent Taylor expansion
\begin{align*}
\alpha(t)
=
\alpha(0)+
\sum_{k=1}^{\infty}\frac{\alpha^{(k)}(0)}{k!}t^k
\end{align*}
shows that $\alpha(t)\in\alpha(0)+\mathbb{R}v$ for all sufficiently small $t$.

Conversely, if the~image of $\alpha$ is contained in an~affine line through $\alpha(0)$, then $\alpha(t)=\alpha(0)+g(t)v$ for some nonzero constant vector $v$ and an~analytic function $g$. Thus, all derivatives of positive order are scalar multiples of~$v$, and their pairwise cross products vanish.
\end{proof}

The~analyticity assumption is essential. Indeed, the~smooth regular curve
\begin{align*}
\alpha(t)=
\begin{cases}
\left(t,\mathrm{e}^{-1/t^2},0\right),&t\neq0,\\
(0,0,0),&t=0,
\end{cases}
\end{align*}
satisfies $\alpha'(0)=(1,0,0)$ and $\alpha^{(k)}(0)=0$ for every $k\geqslant2$. Thus, all the~cross products in the~preceding proposition vanish, although the~image of $\alpha$ is not contained in an~affine line in any neighbourhood of~$0$.

\section{Proof of Theorem~\ref{thm:pseudoD4PlusAsOpening}\texorpdfstring{\eqref{thm:MainTheoremii}}{(ii)}} \label{secAppendix}\label{sm:normal-form}

\begingroup
\setlength{\LTcapwidth}{\dimexpr\textwidth-4pt\relax}
\setlength{\LTpre}{6pt}
\setlength{\LTpost}{6pt}
\setlength{\tabcolsep}{5pt}
\allowdisplaybreaks

Suppose $c\ne0$ in~\eqref{eq:pre-normal-pseudo-D4plus}. The~target diffeomorphism $(X,Y,Z)\mapsto(X,Y,Z/c)$ reduces $c$ to~$1$. The~remainder $h/c$ still satisfies~\eqref{eq:h-formula} and~\eqref{eq:diffEquationsPQ}, since these conditions are linear.

Write $\OO_w$ for the~ring of real-valued smooth germs at the~origin in the~variables $w$, and set
\begin{align}
\label{sm:eq:model}
 x(u,v)=u^2+v^3,\qquad y(u,v)=u^3+v^2,\qquad
 z_0(u,v)=2u^5+5u^3v^3+2v^5,\qquad F_0=(x,y,z_0).
\end{align}
We call $h\in\OO_{u,v}$ \emph{smoothly admissible} if it satisfies~\eqref{eq:h-formula} and~\eqref{eq:diffEquationsPQ}. Thus the~remaining assertion of Theorem~\ref{thm:pseudoD4PlusAsOpening}\eqref{thm:MainTheoremii} follows from the~next theorem.

\begin{thm}\label{sm:thm:normal-form}
For every smoothly admissible $h$, the~germ $(x,y,z_0+h)\colon(\Real^2,0)\to(\Real^3,0)$ is smoothly $\mathcal A$-equivalent to $F_0$. More precisely, there exist $C^\infty$ diffeomorphism germs $\sigma\colon(\Real^2,0)\to(\Real^2,0)$ and $\tau\colon(\Real^3,0)\to(\Real^3,0)$, both fixing the~origin, such that
\begin{align*}
\tau\circ(x,y,z_0+h)=F_0\circ\sigma.
\end{align*}
\end{thm}

We join $F_0$ to $(x,y,z_0+h)$ by the~homotopy $F_{sh}=(x,y,z_0+sh)$, $0\leqslant s\leqslant1$. We first show that the~admissible remainders form a~finitely generated module, even with a~smooth parameter. Explicit polynomial vector fields solve the~tangent equation through degree ten in $u,v$. Every admissible error of order at least eleven lies in the~product of this module with the~maximal ideal of the~coefficient ring. Nakayama's lemma then gives an~exact smooth solution, which we integrate in \S\ref{sm:sec:equivalence}.

\subsection{The~smooth admissible module}
\label{sm:sec:smooth-module}

Near each $s_0\in[0,1]$ put $r=s-s_0$. We work with the~coefficient ring $\OO_{r,X,Y}$, source ring $\OO_{r,u,v}$, and target ring $\OO_{r,X,Y,Z}$, and write
\begin{align}
\label{sm:eq:smooth-rings}
 \mathfrak n=(r,X,Y)\OO_{r,X,Y},\qquad
 \mathfrak m=(u,v)\OO_{r,u,v}.
\end{align}
The~coefficient action is $a\cdot f=a(r,x,y)f$. The~ideal $\mathfrak n$ is maximal, while $\mathfrak m$ is the~ideal of the~parameter axis. By Taylor's formula with parameters, $f\in\mathfrak m^k$ if and only if all its derivatives in $u,v$ of total order less than $k$ vanish at $(r,0,0)$ for every sufficiently small $r$. Throughout this proof, \emph{source order} means $\ord_{u,v} f=\sup\{k\in\mathbb Z_{\geqslant0}\colon f\in\mathfrak m^k\}$, with the~minimum of the~component orders for a~vector.

\begin{defn}\label{sm:def:smooth-admissible-module}
Let $\W_r^\infty\subset\OO_{r,u,v}$ consist of the~germs $h$ that admit an~expression of the~form
\begin{align*}
h(r,u,v)&=u^2v^5A(r,v)+u^3v^5B(r,v)+u^5v^3C(r,u)+u^5v^2D(r,u)\\
&\quad+u^4v^4E(r,u,v)+P(r,u)+Q(r,v),
\end{align*}
where $A,B,C,D,P,Q\in\OO_{r,t}$ and $E\in\OO_{r,u,v}$. For every sufficiently small~$r$, the~coefficient functions must satisfy
\begin{align}
\label{sm:eq:balance}    P'(r,u)&=2u^6C(r,u)+3u^7D(r,u),\qquad P(r,0)=0,\\
\label{sm:eq:balanceQ} Q'(r,v)&=3v^7A(r,v)+2v^6B(r,v),\qquad Q(r,0)=0.
\end{align}
Here the~primes denote differentiation in~$u$ and~$v$, respectively.
\end{defn}

We divide by powers of the~coordinates using Taylor's formula with parameters. If $\partial_t^jb(r,0)=0$ for $j<k$, $k\geqslant 1$, then
\begin{align}
\label{sm:eq:hadamard-parameter}
 b(r,t)=\frac{t^k}{(k-1)!}
 \int_0^1(1-\theta)^{k-1}\partial_t^kb(r,\theta t)\,\dd\theta.
\end{align}
The~quotient by $t^k$ is therefore jointly smooth. In particular, if $f=u^4b$ is divisible by $v^4$, then $\partial_v^j b(r,u,0)=0$ for $j<4$, first for $u\ne0$ and then by continuity for all~$u$. Hence $(u^4)\OO_{r,u,v}\cap(v^4)\OO_{r,u,v}=u^4v^4\OO_{r,u,v}$. The~same continuity argument justifies cancellation of powers of a~coordinate.

For $\widetilde{g}(r,u,v)=(r,x,y)$ we use the~Jacobi module and the~ordinary and first restricted ramification modules of Ishikawa~\cite[Definitions~4.4.2--4.4.3 and \S4.6.4]{Ishikawa}, given by
\begin{align}
\label{sm:eq:ramification-definition}
\begin{aligned}
 \Jac_{\widetilde{g}}&=\OO_{r,u,v}\,\dd r+\OO_{r,u,v}\,\dd x+\OO_{r,u,v}\,\dd y,\\
 \Ram_{\widetilde{g}}&=\{f:\dd f\in\Jac_{\widetilde{g}}\},\\
 \Ram_{\widetilde{g}}^{(1)}&=\{f:\dd f\in
 \Ram_{\widetilde{g}}\,\dd r+\Ram_{\widetilde{g}}\,\dd x+\Ram_{\widetilde{g}}\,\dd y\}.
\end{aligned}
\end{align}
Here $f\in\OO_{r,u,v}$ and $\dd$ includes differentiation in~$r$. To compare coefficients along the~axes, write
\begin{align*}
f_j(r,u)=\frac1{j!}\partial_v^jf(r,u,0),\qquad
 \bar f_i(r,v)=\frac1{i!}\partial_u^if(r,0,v).
\end{align*}

\begin{lem}
\label{sm:lem:smooth-boundary}
One has $\Ram_{\widetilde{g}}=\{f:f_1=\bar f_1=0\}$ and
\begin{align}
\label{sm:eq:smooth-boundary-ramification}
 f\in\Ram_{\widetilde{g}}^{(1)}
 \quad\Leftrightarrow\quad
 f_1=\bar f_1=0,\quad
 f_0'=3u^2f_2+2uf_3,\quad
 \bar f_0'=3v^2\bar f_2+2v\bar f_3,
\end{align}
where the~prime denotes differentiation with respect to $u$ for $f_0$ and to $v$ for $\bar f_0$. Moreover,
\begin{align}
\label{sm:eq:smooth-boundary-W}
 f\in\W_r^\infty\quad\Leftrightarrow\quad
 \begin{cases}
 f\in\Ram_{\widetilde{g}}^{(1)},\quad f(r,0,0)=0,\\
 f_2,f_3\in u^5\OO_{r,u},\quad
 \bar f_2,\bar f_3\in v^5\OO_{r,v},
 \end{cases}
\end{align}
or, equivalently,
\begin{align}
\label{sm:eq:smooth-W-ramification-jet}
 \W_r^\infty=\Ram_{\widetilde{g}}^{(1)}\cap\mathfrak m^7.
\end{align}
The~algebra $\Ram_{\widetilde{g}}^{(1)}$ contains $r,x,y,z_0$ and is closed under smooth composition. The~set $\W_r^\infty$ is an~ideal in it, hence an~$\OO_{r,X,Y}$-module. If a~source field $\xi=\xi_1\partial_u+\xi_2\partial_v$ satisfies $\xi_1,\xi_2\in\mathfrak m$ and $\xi(x),\xi(y)\in\Ram_{\widetilde{g}}^{(1)}$, then $\xi(\W_r^\infty)\subseteq\W_r^\infty$.
\end{lem}

\begin{proof}
Since $\dd x=2u\,\dd u+3v^2\,\dd v$ and $\dd y=3u^2\,\dd u+2v\,\dd v$, the~unit $\delta=4-9uv$ gives
\begin{align*}
\Jac_{\widetilde{g}}=\OO_{r,u,v}\,\dd r\oplus\OO_{r,u,v}u\,\dd u
                  \oplus\OO_{r,u,v}v\,\dd v.
\end{align*}
This proves the~assertion about $\Ram_{\widetilde{g}}$, which is closed under smooth composition by the~chain rule. For $f\in\Ram_{\widetilde{g}}$ its unique differential coefficients are
\begin{align}
\label{sm:eq:smooth-differential-coefficients}
 \dd f=\partial_r f\,\dd r+\alpha\,\dd x+\beta\,\dd y,\qquad
 \alpha=\frac{2\partial_u f/u-3u \partial_v f/v}{\delta},\quad
 \beta=\frac{2\partial_v f/v-3v \partial_u f/u}{\delta}.
\end{align}
The~quotients are smooth by~\eqref{sm:eq:hadamard-parameter}, and $\partial_r f\in\Ram_{\widetilde{g}}$ by differentiation of the~boundary conditions. Comparing transverse coefficients in $\partial_u f=2u\alpha+3u^2\beta$ and $\partial_v f=3v^2\alpha+2v\beta$ gives
\begin{align*}
f_0'=2u\alpha_0+3u^2\beta_0,\quad
 2\alpha_1+3u\beta_1=0,\quad f_2=\beta_0,\quad
 3f_3=3\alpha_0+2\beta_1.
\end{align*}
Thus $f_0'-3u^2f_2-2uf_3=-\frac43u\beta_1$. Its vanishing is equivalent to $\alpha_1=\beta_1=0$. Interchanging $u,v$ and $\alpha,\beta$ gives the~corresponding identity for $\bar f_0'$. Together these say $\alpha,\beta\in\Ram_{\widetilde{g}}$ and prove~\eqref{sm:eq:smooth-boundary-ramification}.

For an~admissible expression,
\begin{align*}
(f_0,f_1,f_2,f_3)=(P,0,u^5D,u^5C),\qquad
 (\bar f_0,\bar f_1,\bar f_2,\bar f_3)=(Q,0,v^5A,v^5B).
\end{align*}
Conversely, the~conditions in~\eqref{sm:eq:smooth-boundary-W} recover these coefficients smoothly and give~\eqref{sm:eq:balance} and~\eqref{sm:eq:balanceQ}. Subtracting the~resulting boundary terms leaves a~germ with transverse derivatives of orders zero through three vanishing on both axes, hence an~element of $u^4v^4\OO_{r,u,v}$. This proves~\eqref{sm:eq:smooth-boundary-W}.

Admissibility implies source order at least seven. Conversely, for $f\in\Ram_{\widetilde{g}}^{(1)}\cap\mathfrak m^7$, one has $f_0\in u^7\OO_{r,u}$ and $f_2\in u^5\OO_{r,u}$. The~identity for $f_0'$ in~\eqref{sm:eq:smooth-boundary-ramification} gives
\begin{align*}
2uf_3=f_0'-3u^2f_2\in u^6\OO_{r,u},
\end{align*}
so $f_3\in u^5\OO_{r,u}$. The~other axis is identical, proving~\eqref{sm:eq:smooth-W-ramification-jet}.

If $h^i\in\Ram_{\widetilde{g}}^{(1)}$, the~chain rule expresses the~differential of $\Psi(r,h^1,\ldots,h^\ell)$ with coefficients in $\Ram_{\widetilde{g}}$, since that algebra is closed under smooth composition. Thus $\Ram_{\widetilde{g}}^{(1)}$ has the~same closure property. It contains $r,x,y$, and also $z_0$, because
\begin{align}
\label{sm:eq:opening-model}
 \dd z_0=5u^3\,\dd x+5v^3\,\dd y,\qquad
 u^3,v^3\in\Ram_{\widetilde{g}}.
\end{align}
The~ideal and module assertions now follow from~\eqref{sm:eq:smooth-W-ramification-jet}.

For $f\in\Ram_{\widetilde{g}}$ write $\dd f=c\,\dd r+\alpha\,\dd x+\beta\,\dd y$. Taking the~Lie derivative along the~source field $\xi$ and using $\xi(r)=0$ gives
\begin{align}
\label{sm:eq:derivation-differential}
 \dd(\xi f)=(\xi c)\,\dd r+(\xi \alpha)\,\dd x+(\xi \beta)\,\dd y
             +\alpha\,\dd(\xi x)+\beta\,\dd(\xi y).
\end{align}
Since $\xi(x),\xi(y)\in\Ram_{\widetilde{g}}^{(1)}$, the~right-hand side belongs to $\Jac_{\widetilde{g}}$, so $\xi$ preserves $\Ram_{\widetilde{g}}$. If $f\in\Ram_{\widetilde{g}}^{(1)}$, then $c,\alpha,\beta$ and their derivatives along $\xi$ belong to $\Ram_{\widetilde{g}}$. The~coefficients of $\dd(\xi x)$ and $\dd(\xi y)$ with respect to $\dd r,\dd x,\dd y$ also belong to this algebra. Thus $\xi$ preserves $\Ram_{\widetilde{g}}^{(1)}$. Since $\xi_1,\xi_2\in\mathfrak m$, it preserves $\mathfrak m^7$ and therefore $\W_r^\infty$.
\end{proof}

\subsection{Finite generation and terms of order at least eleven}
\label{sm:sec:finite-generation}

For $i,j,k\geqslant 0$ set
\begin{align}
\label{sm:eq:generators}
\begin{gathered}
 I_{ij}=u^{4+i}v^{4+j},\\[4pt]
 \begin{aligned}
 U_k&=u^2v^{k+5}+\frac3{k+8}v^{k+8},
 &\qquad \Ut_k&=u^{k+5}v^2+\frac3{k+8}u^{k+8},\\[4pt]
 V_k&=u^3v^{k+5}+\frac2{k+7}v^{k+7},
 &\qquad \Vt_k&=u^{k+5}v^3+\frac2{k+7}u^{k+7}.
 \end{aligned}
\end{gathered}
\end{align}
These polynomials satisfy both admissibility identities~\eqref{sm:eq:balance} and~\eqref{sm:eq:balanceQ}. A~tilde interchanges $u,v$. Write $\nu(G)=\ord_{u,v}G$. Then $\nu(I_{ij})=8+i+j$, and each boundary generator with index $k$ has order $k+7$ (for $V_k,\Vt_k$, this is the~degree of the~pure term). Define
\begin{align}
\label{sm:eq:finite-family}
 \mathcal G_0=\{U_0,U_1,\Ut_0,\Ut_1,V_0,V_1,
               \Vt_0,\Vt_1,I_{00},I_{01},I_{10},I_{11}\}.
\end{align}

We use the~following form of Malgrange's preparation theorem~\cite[Chapter~V, Corollary~4.4\textup{(iii)--(iv)}]{Malgrange}. Let $\phi\colon(\Real^n,0)\to(\Real^m,0)$ be a~smooth map germ with source variables $w$ and target variables $z$. If the~classes of $b_1,\ldots,b_N\in\OO_w$ span $\OO_w/(\phi_1,\ldots,\phi_m)\OO_w$ over $\Real$, then $\OO_w=\sum_j\phi^*(\OO_z)b_j$. We include $r$ as a~component of $\phi$ to obtain coefficients smooth in all variables.

\begin{prop}
\label{sm:prop:smooth-generators}
The~family $\mathcal G_0$ generates $\W_r^\infty$ over $\OO_{r,X,Y}$.
\end{prop}

\begin{proof}
Let $h\in\W_r^\infty$. Write $h=h^{(v)}+h^{(u)}+u^4v^4E$, where the~two contributions from the~axes are
\begin{align*}
 h^{(v)}(r,u,v)&=u^2v^5A(r,v)+u^3v^5B(r,v)+Q(r,v),\\
 h^{(u)}(r,u,v)&=u^5v^3C(r,u)+u^5v^2D(r,u)+P(r,u).
\end{align*}
The~functions $P$ and~$Q$ satisfy~\eqref{sm:eq:balance} and~\eqref{sm:eq:balanceQ}, respectively. The~identities
\begin{align}
\label{sm:eq:smooth-finite-source}
 u^2=\frac{x-vy}{1-uv},\qquad
 v^2=\frac{y-ux}{1-uv},\qquad
 (x,y)\OO_{r,u,v}=(u^2,v^2)\OO_{r,u,v}
\end{align}
show that $\OO_{r,u,v}/(r,x,y)\OO_{r,u,v}$ has basis $1,u,v,uv$. Malgrange's preparation theorem for $(r,u,v)\mapsto(r,x,y)$ therefore gives $\OO_{r,u,v} =\sum_{i,j=0}^1\OO_{r,X,Y}u^iv^j$. It implies
\begin{align}
\label{sm:eq:interior-module}
 J:=u^4v^4\OO_{r,u,v}
   =\sum_{i,j=0}^1\OO_{r,X,Y}I_{ij}\subseteq\W_r^\infty.
\end{align}

To treat $h^{(v)}$, write $Q=v^7q$, where~\eqref{sm:eq:balanceQ} gives the~smooth quotient
\begin{align*}
q(r,v)=\int_0^1\theta^6
       \bigl(2B(r,\theta v)+3\theta vA(r,\theta v)\bigr)\,\dd\theta.
\end{align*}
Then $B=\frac12\bigl(7q+v\partial_v q-3vA\bigr)$, so
\begin{align}
\label{sm:eq:boundary-parametrization}
 h^{(v)}
 =v^7q+u^2v^5A+\frac12u^3v^5\bigl(7q+v\partial_v q-3vA\bigr).
\end{align}
For $(r,v)\mapsto(r,v^2)$ the~classes of $1,v$ form a~basis of $\OO_{r,v}/(r,v^2)\OO_{r,v}$. Malgrange's preparation theorem therefore gives
\begin{align}
\label{sm:eq:even-odd}
 q=q_0(r,v^2)+vq_1(r,v^2),\qquad
 A=a_0(r,v^2)+va_1(r,v^2),\qquad q_i,a_i\in\OO_{r,t}.
\end{align}
With $q_i,a_i$ and $\partial_t q_i$ evaluated at $(r,v^2)$, substitution in~\eqref{sm:eq:boundary-parametrization} gives
\begin{align}
\label{sm:eq:boundary-expanded}
\begin{split}
 h^{(v)}&=\tfrac72q_0V_0+4q_1V_1+a_0\bigl(U_0-\tfrac32V_1\bigr)+a_1\bigl(U_1-\tfrac32V_2\bigr)\\
 &\quad+u^3v^7\partial_tq_0+u^3v^8\partial_tq_1.
\end{split}
\end{align}
For any smooth coefficient $\phi$, Taylor's formula gives
\begin{align}
\label{sm:eq:coefficient-shift}
 \phi(r,y)=\phi(r,v^2)+u^3\partial_t\phi(r,v^2)+u^6T_\phi(r,u,v),
 \qquad T_\phi\in\OO_{r,u,v}.
\end{align}

We use~\eqref{sm:eq:coefficient-shift} to replace the~arguments $(r,v^2)$ of $q_i,a_i$ by $(r,y)$ in~\eqref{sm:eq:boundary-expanded}, working modulo $J$. The~terms involving $u^6T_\phi$ belong to $J$ because all the~polynomials they multiply are divisible by~$v^5$. For $i=0,1$ we have
\begin{align*}
 \frac{7+i}{2}u^3V_i&\equiv u^3v^{7+i}\pmod J,\\
 u^3\bigl(U_i-\tfrac32V_{i+1}\bigr)&=u^5v^{i+5}-\tfrac32u^6v^{i+6}\equiv0\pmod J.
\end{align*}
Thus the~corrections from $q_i$ cancel the~last two terms of~\eqref{sm:eq:boundary-expanded}, and those from $a_i$ vanish modulo $J$. Using $yV_0=I_{21}+\frac97V_2$, we obtain
\begin{align}
\label{sm:eq:boundary-four-generators}
\begin{split}
 h^{(v)}&\equiv a_0(r,y)U_0+a_1(r,y)U_1+\Bigl(\tfrac72q_0(r,y)-\tfrac76ya_1(r,y)\Bigr)V_0\\
 &\quad+\Bigl(4q_1(r,y)-\tfrac32a_0(r,y)\Bigr)V_1\pmod J.
\end{split}
\end{align}
Interchanging $u,v$ and $x,y$ gives the~same conclusion for $h^{(u)}$ with $P,D,C$ in place of $Q,A,B$, respectively. Thus $h^{(u)}$ is generated modulo $J$ by $\Ut_0,\Ut_1,\Vt_0,\Vt_1$. Together with~\eqref{sm:eq:interior-module}, this proves the~assertion.
\end{proof}

\begin{lem}\label{sm:lem:order-eleven}
One has
\begin{align}
\label{sm:eq:order-eleven}
 \W_r^\infty\cap\mathfrak m^{11}
 \subseteq(X,Y)\W_r^\infty\subseteq\mathfrak n\W_r^\infty,
\end{align}
where $(X,Y)\W_r^\infty=x\W_r^\infty+y\W_r^\infty$ under the~coefficient action.
\end{lem}

\begin{proof}
For $f\in\W_r^\infty\cap\mathfrak m^{11}$ we have $Q(r,v)=v^7q(r,v)=f(r,0,v)\in v^{11}\OO_{r,v}$ and $v^5A=\bar f_2\in v^9\OO_{r,v}$, so $q,A\in v^4\OO_{r,v}$. Applying~\eqref{sm:eq:even-odd} to $q/v^4$ and $A/v^4$ allows us to choose $q_i,a_i\in t^2\OO_{r,t}$. Hence the~right-hand side $T^{(v)}$ of~\eqref{sm:eq:boundary-four-generators} belongs to $Y^2\W_r^\infty\subseteq\mathfrak m^{11}$, since $y$ has order two and every generator has order at least seven. The~same argument on the~other axis gives $T^{(u)}\in X^2\W_r^\infty\subseteq\mathfrak m^{11}$.

The~boundary congruences imply $f-T^{(u)}-T^{(v)}=u^4v^4E_1\in J\cap\mathfrak m^{11}$. Finite Taylor expansion then gives $E_1\in\mathfrak m^3$. Since every monomial of degree three is divisible by $u^2$ or $v^2$, \eqref{sm:eq:smooth-finite-source} gives
\begin{align*}
\mathfrak m^3\subseteq(u^2,v^2)\OO_{r,u,v}=(x,y)\OO_{r,u,v}.
\end{align*}
Hence $f-T^{(u)}-T^{(v)}\in(x,y)J\subseteq(X,Y)\W_r^\infty$, as are $T^{(u)},T^{(v)}$.
\end{proof}

\subsection{Polynomial tangent pairs and smooth preservation}
\label{sm:sec:tangent-pairs}

For $H\in\W_r^\infty$ set $F_H=(x,y,z_0+H)$. A~tangent pair $(\xi,\eta)$ consists of a~source field whose two components belong to $\mathfrak m$ and a~target field in $(X,Y,Z)\OO_{r,X,Y,Z}^3$. For a~smooth family $f$ of map germs we use Mather's notation~\cite[\S(3.4)]{MatherIII}
\begin{align*}
tf(\xi)=\dd_{u,v}f(\xi),\qquad
 \omega f(\eta)=\eta\bigl(r,f(r,u,v)\bigr).
\end{align*}
Define
\begin{align}
\label{sm:eq:tangent}
\begin{aligned}
 L_H(\xi,\eta)=tF_H(\xi)+\omega F_H(\eta)\qquad\text{and}\qquad
 \Delta_H(\xi,\eta)=L_H(\xi,\eta)-L_0(\xi,\eta).
\end{aligned}
\end{align}
For $\lambda\in\OO_{r,X,Y}$ the~action on pairs is
\begin{align}
\label{sm:eq:multiplication-pairs}
\begin{aligned}
 \lambda(\xi,\eta)=\bigl(\lambda(r,x,y)\xi,\lambda(r,X,Y)\eta\bigr),\qquad
 L_H\bigl(\lambda(\xi,\eta)\bigr)=\lambda(r,x,y)L_H(\xi,\eta).
\end{aligned}
\end{align}
This linearity uses the~fact that the~first two components of $F_H$ are $x,y$.

We construct thirty-six polynomial tangent pairs $(\xi_{c,G},\eta_{c,G})$, indexed by $c=1,2,3$ and $G\in\mathcal G_0$. Their images under $L_0$ will agree with $G e_c$ through order $\nu(G)$, where $e_c$ is the~$c$th coordinate vector. The~table entries follow by substitution in~\eqref{sm:eq:tangent}. Direct multiplication in~\eqref{sm:eq:generators} gives, for $i,j,k\geqslant0$,
\begin{align}
\label{sm:eq:multiplication-identities}
\begin{aligned}
 xU_k&=I_{0,k+1}+\frac{k+11}{k+8}U_{k+3},
 &\qquad yU_k&=I_{1,k+1}+U_{k+2}+\frac3{k+8}V_{k+3},\\[4pt]
 xV_k&=I_{1,k+1}+V_{k+3}+\frac2{k+7}U_{k+2},
 &\qquad yV_k&=I_{2,k+1}+\frac{k+9}{k+7}V_{k+2},\\[4pt]
 xI_{ij}&=I_{i+2,j}+I_{i,j+3},
 &\qquad yI_{ij}&=I_{i+3,j}+I_{i,j+2}.
\end{aligned}
\end{align}
The~tilded versions interchange $u,v$ and $x,y$.

For $G\in\{U_1,\Ut_1,V_1,\Vt_1,I_{00},I_{11}\}$, put
\begin{align*}
(\xi_{c,G},\eta_{c,G})=(0,T_Ge_c),\qquad c=1,2,3.
\end{align*}
Table~\ref{sm:tab:target} gives four target polynomials and their exact pullbacks. Set $T_{\Ut_1}(X,Y,Z)=T_{U_1}(Y,X,Z)$ and $T_{\Vt_1}(X,Y,Z)=T_{V_1}(Y,X,Z)$. These define eighteen pairs with images $T_G(F_0)e_c$.

\begingroup\small
\renewcommand{\arraystretch}{1.3}
\setlength{\extrarowheight}{3pt}
\begin{longtable}{@{}p{.09\textwidth}|p{.24\textwidth}|p{.59\textwidth}@{}}
\caption{Target polynomials and their pullbacks. Each pullback agrees with $G$ through order $\nu(G)$}
\label{sm:tab:target}\\
\hline $G$ & $T_G$ & $T_G(F_0)$\\\hline\endfirsthead
\hline $G$ & $T_G$ & $T_G(F_0)$\\\hline\endhead
$U_1$ & $XY^3$ & $U_1+3\Ut_3+3V_2+\Vt_4+3I_{10}+3I_{21}$\\*[4pt]
\hline
\noalign{\penalty0}
$V_1$ & $\tfrac14Y^4$ & $V_1+\Ut_4+\tfrac32I_{20}$\\*[4pt]
\hline
\noalign{\penalty0}
$I_{00}$ & $X^2Y^2$ & $I_{00}+4I_{11}+I_{22} +2(U_2+\Ut_2+V_3+\Vt_3)$\\*[4pt]
\hline
\noalign{\penalty0}
$I_{11}$ & $\tfrac18Z^2-\tfrac12(X^5+Y^5)$ &
$I_{11}-\tfrac52(U_7+\Ut_7)-5(I_{50}+I_{05})-\tfrac{55}{8}I_{22}$\\*[4pt]
\hline
\end{longtable}
\endgroup

The~third component requires six further pairs. Table~\ref{sm:tab:vertical-fields} gives $(\xi_{3,U_0},\eta_{3,U_0})$ and $(\xi_{3,V_0},\eta_{3,V_0})$ and their images. The~involution $\iota$ on pairs, written in components, is
\begin{align*}
\iota(\xi,\eta)
 =\Bigl(\bigl(\xi_2(v,u),\xi_1(v,u)\bigr),\bigl(\eta_2(Y,X,Z),\eta_1(Y,X,Z),\eta_3(Y,X,Z)\bigr)\Bigr).
\end{align*}
It intertwines $L_0$ with the~same exchanges in source and target, since $z_0$ is symmetric. Set
\begin{align}
\label{sm:eq:vertical-interior}
\begin{aligned}
 (\xi_{3,\Ut_0},\eta_{3,\Ut_0})&=\iota(\xi_{3,U_0},\eta_{3,U_0}),&
 (\xi_{3,\Vt_0},\eta_{3,\Vt_0})&=\iota(\xi_{3,V_0},\eta_{3,V_0}),\\
 (\xi_{3,I_{01}},\eta_{3,I_{01}})&=X(\xi_{3,U_0},\eta_{3,U_0}),&
 (\xi_{3,I_{10}},\eta_{3,I_{10}})&=Y(\xi_{3,\Ut_0},\eta_{3,\Ut_0}).
\end{aligned}
\end{align}
By~\eqref{sm:eq:multiplication-identities}, the~last two images have leading terms $I_{01}e_3$ and $I_{10}e_3$.

\begingroup\small
\renewcommand{\arraystretch}{1.25}
\setlength{\tabcolsep}{3pt}
\setlength{\extrarowheight}{3pt}
\begin{longtable}{@{}m{.04\textwidth}|m{.29\textwidth}|m{.235\textwidth}|m{.39\textwidth}@{}}
\caption{Tangent pairs for $c=3$ and their images under $L_0$. The~last column lists the~components from top to bottom. Each image agrees with $G e_3$ through order seven}
\label{sm:tab:vertical-fields}\label{sm:tab:vertical-images}\\
\hline $G$ & $(\xi_1,\xi_2)$ & $(\eta_1,\eta_2,\eta_3)$ & $L_0(\xi,\eta)$\\\hline\endfirsthead
\caption[]{Tangent pairs for $c=3$ and their images under $L_0$ (continued)}\\
\hline $G$ & $(\xi_1,\xi_2)$ & $(\eta_1,\eta_2,\eta_3)$ & $L_0(\xi,\eta)$\\\hline\endhead
$U_0$ & \acell{\xi_1&=\tfrac15u^3-\tfrac1{20}uv^3+\tfrac3{16}u^2v^4\\\xi_2&=\tfrac3{10}u^2v+\tfrac3{10}v^4+\tfrac38u^3v^2}
& \acell{\eta_1&=-\tfrac12Y^3-\tfrac25X^2\\\eta_2&=-\tfrac35XY\\\eta_3&=-XZ}
& \acell{&-\tfrac32\Ut_1\\[2pt]&\tfrac9{16}I_{00}\\[2pt]&U_0+\tfrac52V_1+\tfrac{15}{2}I_{20}+\tfrac{45}{16}I_{03}\rule[-10pt]{0pt}{0pt}}\\*[5pt]
\hline
\noalign{\penalty0}
$V_0$ & \acell{\xi_1&=-\tfrac3{35}uv^2-\tfrac3{35}u^4-\tfrac3{28}u^2v^3\\\xi_2&=-\tfrac2{35}v^3+\tfrac1{70}u^3v-\tfrac3{56}u^4v^2}
& \acell{\eta_1&=\tfrac6{35}XY\\\eta_2&=\tfrac4{35}Y^2+\tfrac17X^3\\\eta_3&=\tfrac37YZ}
& \acell{&-\tfrac9{56}I_{00}\\[2pt]&\tfrac37U_1\\[2pt]&V_0-\tfrac{15}{7}I_{02}-\tfrac{45}{56}I_{30}\rule[-10pt]{0pt}{0pt}}\\*[5pt]
\hline
\end{longtable}
\endgroup

Table~\ref{sm:tab:first-fields} gives the~six pairs $(\xi_{1,G},\eta_{1,G})$ for the~first component and their exact images. Here $G$ ranges over $U_0,V_0,\Ut_0,\Vt_0,I_{01},I_{10}$. The~six remaining pairs, for the~second component, are
\begin{align*}
(\xi_{2,G},\eta_{2,G})=\iota(\xi_{1,\iota(G)},\eta_{1,\iota(G)}),
\end{align*}
where $\iota(G)(u,v)=G(v,u)$. This completes the~thirty-six pairs. Their source and target fields vanish at the~respective origins.

\begingroup\small
\renewcommand{\arraystretch}{1.25}
\setlength{\tabcolsep}{3pt}
\setlength{\extrarowheight}{3pt}
\begin{longtable}{@{}m{.04\textwidth}|m{.29\textwidth}|m{.235\textwidth}|m{.39\textwidth}@{}}
\caption{Tangent pairs for $c=1$ and their images under $L_0$. In each row $\eta_3=0$. The~last column lists the~components from top to bottom. Each image agrees with $G e_1$ through order $\nu(G)$}
\label{sm:tab:first-fields}\label{sm:tab:first-images}\\
\hline $G$ & $(\xi_1,\xi_2)$ & $(\eta_1,\eta_2)$ & $L_0(\xi,\eta)$\\\hline\endfirsthead
\caption[]{Tangent pairs for $c=1$ and their images under $L_0$ (continued)}\\
\hline $G$ & $(\xi_1,\xi_2)$ & $(\eta_1,\eta_2)$ & $L_0(\xi,\eta)$\\\hline\endhead
$U_0$ & \acell{\xi_1&=-\tfrac{13}{5}u^3v^2+\tfrac{18}{25}uv^5-\tfrac{39}{50}u^6\\\xi_2&=-\tfrac{12}{5}u^2v^3-\tfrac{18}{25}v^6+\tfrac{39}{50}u^5v}
& \acell{\eta_1&=\tfrac{26}{5}X^2Y-\tfrac{91}{50}XZ\\\eta_2&=\tfrac{24}{5}XY^2-\tfrac{42}{25}YZ}
& \acell{&U_0-\tfrac{39}{10}V_1\\[2pt]&-\tfrac{18}{5}\Vt_1\\[2pt]&-24U_2-26\Ut_2-60I_{11}\rule[-10pt]{0pt}{0pt}}\\*[5pt]
\hline
\noalign{\penalty0}
$V_0$ & \acell{\xi_1&=-\tfrac27uv^4\\\xi_2&=\tfrac27v^5+\tfrac97u^3v^3}
& \acell{\eta_1&=\tfrac47XY^2-\tfrac47YZ\\\eta_2&=-\tfrac47Y^3}
& \acell{&V_0-\tfrac{16}{7}\Vt_1\\[2pt]&-\tfrac{12}{7}\Ut_1\\[2pt]&\tfrac{90}{7}V_2-\tfrac{20}{7}I_{10}+\tfrac{135}{7}I_{21}\rule[-10pt]{0pt}{0pt}}\\*[5pt]
\hline
\noalign{\penalty0}
$\Ut_0$ & \acell{\xi_1&=uv^4\\\xi_2&=-v^5-\tfrac92u^3v^3}
& \acell{\eta_1&=-2XY^2+\tfrac52YZ\\\eta_2&=2Y^3}
& \acell{&\Ut_0+\tfrac{21}{2}\Vt_1\\[2pt]&6\Ut_1\\[2pt]&-45V_2+10I_{10}-\tfrac{135}{2}I_{21}\rule[-10pt]{0pt}{0pt}}\\*[5pt]
\hline
\noalign{\penalty0}
$\Vt_0$ & \acell{\xi_1&=\tfrac{26}{35}u^3v^2-\tfrac{36}{175}uv^5+\tfrac{39}{175}u^6\\\xi_2&=\tfrac{24}{35}u^2v^3+\tfrac{36}{175}v^6-\tfrac{39}{175}u^5v}
& \acell{\eta_1&=-\tfrac{52}{35}X^2Y+\tfrac{116}{175}XZ\\\eta_2&=-\tfrac{48}{35}XY^2+\tfrac{12}{25}YZ}
& \acell{&\Vt_0+\tfrac{64}{35}V_1\\[2pt]&\tfrac{36}{35}\Vt_1\\[2pt]&\tfrac{48}{7}U_2+\tfrac{52}{7}\Ut_2+\tfrac{120}{7}I_{11}\rule[-10pt]{0pt}{0pt}}\\*[5pt]
\hline
\noalign{\penalty0}
$I_{01}$ & \acell{\xi_1&=0\\\xi_2&=\tfrac13u^4v^3}
& \acell{\eta_1&=0\\\eta_2&=-\tfrac23X^2Y^2+\tfrac23XYZ}
& \acell{&I_{01}\\[2pt]&\tfrac{10}{3}(V_3+\Vt_3+I_{11})+\tfrac83I_{22}\\[2pt]&\tfrac{10}{3}I_{03}+5I_{31}\rule[-10pt]{0pt}{0pt}}\\*[5pt]
\hline
\noalign{\penalty0}
$I_{10}$ & \acell{\xi_1&=\tfrac12u^4v^4\\\xi_2&=0} & \acell{\eta_1&=0\\\eta_2&=0}
& \acell{&I_{10}\\[2pt]&\tfrac32I_{20}\\[2pt]&5I_{40}+\tfrac{15}{2}I_{23}\rule[-10pt]{0pt}{0pt}}\\*[5pt]
\hline
\end{longtable}
\endgroup
\begin{lem}
\label{sm:lem:smooth-preservation}
For $H\in\W_r^\infty$, $c=1,2,3$, and $G\in\mathcal G_0$, the~pairs above satisfy
\begin{align}
\label{sm:eq:triangular}
 L_H(\xi_{c,G},\eta_{c,G})-G e_c
 \in\bigl(\W_r^\infty\cap\mathfrak m^{\nu(G)+1}\bigr)^3.
\end{align}
\end{lem}

\begin{proof}
Fix $c,G$ and write $(\xi,\eta)=(\xi_{c,G},\eta_{c,G})$. Tables~\ref{sm:tab:target}--\ref{sm:tab:first-fields} together with~\eqref{sm:eq:multiplication-identities} and~\eqref{sm:eq:vertical-interior} prove~\eqref{sm:eq:triangular} for $H=0$. Indeed, each component of the~difference is a~linear combination of admissible polynomials of order greater than $\nu(G)$. It remains to check the~same assertion for $\Delta_H(\xi,\eta)$.

The~first two components of $L_0(\xi,\eta)$ give
\begin{align*}
\xi(x)=\bigl(L_0(\xi,\eta)\bigr)_1-\eta_1(F_0),\qquad
 \xi(y)=\bigl(L_0(\xi,\eta)\bigr)_2-\eta_2(F_0).
\end{align*}
Both belong to $\Ram_{\widetilde{g}}^{(1)}$, since that algebra contains $x,y,z_0$ and $\W_r^\infty$. Lemma~\ref{sm:lem:smooth-boundary} therefore gives $\xi(H)\in\W_r^\infty$.

For a~polynomial $P(X,Y,Z)=\sum_{k=0}^mP_k(X,Y)Z^k$, the~finite identity
\begin{align}
\label{sm:eq:smooth-divided-difference}
 P(F_H)-P(F_0)=HP[H],\qquad
 P[H]=\sum_{k=1}^mP_k(x,y)\sum_{j=0}^{k-1}(z_0+H)^jz_0^{k-1-j}
\end{align}
has $P[H]\in\Ram_{\widetilde{g}}^{(1)}$, including at $H=0$. Its product with $H$ is admissible by the~ideal property. Consequently
\begin{align}
\label{sm:eq:perturbation}
 \Delta_H(\xi,\eta)=
 \bigl(H\eta_1[H],H\eta_2[H],\xi(H)+H\eta_3[H]\bigr)\in(\W_r^\infty)^3.
\end{align}

For the~order estimates, $H\in\mathfrak m^7$ and $\partial_u H,\partial_v H\in\mathfrak m^6$. When $\nu(G)=7$, the~source fields have order at least three, and every term involving $Z$ is a~multiple of $XZ$ or $YZ$. Thus~\eqref{sm:eq:perturbation} has order at least nine. The~last two pairs in~\eqref{sm:eq:vertical-interior} gain two orders by multiplication. Among the~pairs with zero source field, only $T_{I_{11}}$ depends on $Z$, and its increment is $\frac14z_0H+\frac18H^2\in\mathfrak m^{12}$. For $c=1$ and $G=I_{01}$ the~source field has order seven and the~only term involving $Z$ is $\tfrac23XYZ$, so the~increment has order at least $\min\{7+6,4+7\}=11$. For $G=I_{10}$ the~source field has order eight and the~target field is zero, giving the~bound $14$. Symmetry gives the~bounds for $c=2$. Table~\ref{sm:tab:orders} summarizes these estimates, all strictly greater than $\nu(G)$.
\end{proof}

\begingroup\small
\renewcommand{\arraystretch}{1.2}
\setlength{\extrarowheight}{3pt}
\begin{longtable}{@{}p{.14\textwidth}|p{.49\textwidth}|p{.25\textwidth}@{}}
\caption{Lower bounds for the~source order of $\Delta_H(\xi_{c,G},\eta_{c,G})$ for all $H\in\W_r^\infty$. The~symbol $\infty$ indicates an~identically zero difference}
\label{sm:tab:orders}\\
\hline Component & $G$ & Lower bound\\\hline\endfirsthead
\hline Component & $G$ & Lower bound\\\hline\endhead
$c=1,2,3$ & $U_1,\Ut_1,V_1,\Vt_1,I_{00}$ & $\infty$\\*[4pt]
\hline
\noalign{\penalty0}
$c=1,2,3$ & $I_{11}$ & $12$\\*[4pt]
\hline
\noalign{\penalty0}
$c=1,2,3$ & $U_0,\Ut_0,V_0,\Vt_0$ & $9$\\*[4pt]
\hline
\noalign{\penalty0}
$c=1$ & $I_{01},I_{10}$ & $11,\ 14$\\*[4pt]
\hline
\noalign{\penalty0}
$c=2$ & $I_{01},I_{10}$ & $14,\ 11$\\*[4pt]
\hline
\noalign{\penalty0}
$c=3$ & $I_{01},I_{10}$ & $11,\ 11$\\*[4pt]
\hline
\end{longtable}
\endgroup

\subsection{Finite jets and the~smooth tangent equation}
\label{sm:sec:smooth-tangent}

Extend $\mathcal G_0$ to
\begin{align}
\label{sm:eq:jet-generators}
 \mathcal G_{\leqslant 10}
 =\{U_k,\Ut_k,V_k,\Vt_k:0\leqslant k\leqslant 3\}
   \cup\{I_{ij}:i,j\geqslant 0,\ i+j\leqslant 2\}.
\end{align}

\begin{lem}\label{sm:lem:finite-jets}
The~twenty-two classes of the~elements of $\mathcal G_{\leqslant 10}$ form an~$\OO_r$-basis of $\W_r^\infty/(\W_r^\infty\cap\mathfrak m^{11})$. There are four, five, six, and seven elements of orders seven, eight, nine, and ten, respectively. A~class represented by a~germ of order at least $j$ uses only basis elements of order at least $j$.
\end{lem}

\begin{proof}
Let $f\in\W_r^\infty$. Expand the~coefficient $A$ as
\begin{align*}
    A(r,v)=\sum_{k=0}^3a_k(r)v^k+v^4A_4(r,v)
\end{align*}
and expand $B,C,D$ analogously, with respective coefficients $b_k,c_k,d_k$ and remainders $v^4B_4,u^4C_4,u^4D_4$. Integration of~\eqref{sm:eq:balanceQ} gives
\begin{equation}\label{eq:Q-expansion}
 \begin{split}
 Q(r,v)=\sum_{k=0}^3\left(
      \frac{3a_k(r)}{k+8}v^{k+8}
       +\frac{2b_k(r)}{k+7}v^{k+7}\right)+3\int_0^v t^{11}A_4(r,t)\,\dd t
       +2\int_0^v t^{10}B_4(r,t)\,\dd t.
 \end{split}
\end{equation}
Combining~\eqref{eq:Q-expansion} with the~mixed terms involving $A$ and~$B$ gives
\begin{align}\label{eq:v-boundary}
     u^2v^5A(r,v)+u^3v^5B(r,v)+Q(r,v)
    =\sum_{k=0}^3\bigl(a_k(r)U_k(u,v)+b_k(r)V_k(u,v)\bigr)+R_v(r,u,v),
\end{align}
where $R_v\in\mathfrak m^{11}$, since the~integrands have order at least ten in $t$. Similarly,~\eqref{sm:eq:balance} gives
\begin{align*}
     P(r,u)=\sum_{k=0}^3\left(
      \frac{2c_k(r)}{k+7}u^{k+7}
       +\frac{3d_k(r)}{k+8}u^{k+8}\right)+2\int_0^u t^{10}C_4(r,t)\,\dd t
       +3\int_0^u t^{11}D_4(r,t)\,\dd t.
\end{align*}
Consequently
\begin{align}\label{eq:u-boundary}
 u^5v^3C(r,u)+u^5v^2D(r,u)+P(r,u)
    =\sum_{k=0}^3\bigl(c_k(r)\Vt_k(u,v)+d_k(r)\Ut_k(u,v)\bigr)+R_u(r,u,v),
\end{align}
where $R_u\in\mathfrak m^{11}$.

Expanding $E$ through degree two in $u,v$ and multiplying by $u^4v^4$, we obtain
\begin{align}\label{eq:etaylor}
 u^4v^4E(r,u,v)=\sum_{i+j\leqslant 2}e_{ij}(r)I_{ij}(u,v)+u^4v^4R_E(r,u,v),
 \qquad u^4v^4R_E\in\mathfrak m^{11}.
\end{align}
Adding~\eqref{eq:etaylor}, \eqref{eq:v-boundary}, and~\eqref{eq:u-boundary} gives
\begin{equation}\label{eq:spanning-expression}
 f=\sum_{k=0}^3
   \bigl(a_kU_k+b_kV_k+c_k\Vt_k+d_k\Ut_k\bigr)
       +\sum_{i+j\leqslant 2}e_{ij}I_{ij}+R_f,\qquad
 R_f\in\mathfrak m^{11}.
\end{equation}

Each generator has a~single leading monomial. Up to nonzero factors, these are
\begin{align*}
u^2v^{k+5},\quad u^{k+5}v^2,\quad v^{k+7},\quad u^{k+7},
 \qquad u^{4+i}v^{4+j}.
\end{align*}
The~monomials are distinct. In any nonzero $\OO_r$-linear combination, the~terms of lowest degree therefore cannot cancel. This proves independence and the~assertion about source orders. Counting the~monomials in each degree gives the~stated numbers.
\end{proof}

For $c=1,2,3$ and $k=0,1$, define thirty additional pairs by
\begin{align}
\label{sm:eq:finite-extra-pairs}
\begin{aligned}
 (\xi_{c,U_{k+2}},\eta_{c,U_{k+2}})&=Y(\xi_{c,U_k},\eta_{c,U_k}),&
 (\xi_{c,V_{k+2}},\eta_{c,V_{k+2}})&=\frac{k+7}{k+9}Y(\xi_{c,V_k},\eta_{c,V_k}),\\
 (\xi_{c,\Ut_{k+2}},\eta_{c,\Ut_{k+2}})&=X(\xi_{c,\Ut_k},\eta_{c,\Ut_k}),&
 (\xi_{c,\Vt_{k+2}},\eta_{c,\Vt_{k+2}})&=\frac{k+7}{k+9}X(\xi_{c,\Vt_k},\eta_{c,\Vt_k}),\\
 (\xi_{c,I_{20}},\eta_{c,I_{20}})&=X(\xi_{c,I_{00}},\eta_{c,I_{00}}),&
 (\xi_{c,I_{02}},\eta_{c,I_{02}})&=Y(\xi_{c,I_{00}},\eta_{c,I_{00}}).
\end{aligned}
\end{align}
Estimate~\eqref{sm:eq:triangular} holds for them as well. Indeed, \eqref{sm:eq:multiplication-identities} gives
\begin{align}
\label{eq:beforeProp48}
\begin{aligned}
 yU_k&=U_{k+2}+I_{1,k+1}+\frac3{k+8}V_{k+3}, & xI_{00}&=I_{20}+I_{03},\\
 \frac{k+7}{k+9}yV_k&=V_{k+2}+\frac{k+7}{k+9}I_{2,k+1}, & yI_{00}&=I_{02}+I_{30}.
\end{aligned}
\end{align}
Each extra term has strictly higher order than the~designated generator, and multiplication by $x$ or $y$ raises the~previous error order by two. The~tilded cases are symmetric.

\begin{prop}
\label{sm:prop:smooth-tangent}
For $H\in\W_r^\infty$ and $K\in(\W_r^\infty)^3$ there exist $\alpha_{c,G}\in\OO_{r,X,Y}$ such that
\begin{align}
\label{sm:eq:smooth-finite-span}
 K=\sum_{c=1}^3\sum_{G\in\mathcal G_0}
       \alpha_{c,G}(r,x,y)L_H(\xi_{c,G},\eta_{c,G}).
\end{align}
Consequently $L_H(\xi,\eta)=K$ for jointly smooth fields vanishing at their spatial origins for every small $r$.
\end{prop}

\begin{proof}
Let $N_H$ be the~$\OO_{r,X,Y}$-submodule generated by the~thirty-six base images, so that
\begin{align*}
N_H=\sum_{c=1}^3\sum_{G\in\mathcal G_0}\OO_{r,X,Y} L_H(\xi_{c,G},\eta_{c,G})
       \subseteq(\W_r^\infty)^3.
\end{align*}
The~inclusion follows from Lemma~\ref{sm:lem:smooth-preservation}. By~\eqref{sm:eq:multiplication-pairs}, $N_H$ also contains the~images of all the~pairs in~\eqref{sm:eq:finite-extra-pairs}.

Fix $K\in(\W_r^\infty)^3$ and put $K_7=K$. We successively remove the~terms of degrees seven through ten. Suppose that $K_j\in(\W_r^\infty\cap\mathfrak m^j)^3$ for some $7\leqslant j\leqslant10$. By Lemma~\ref{sm:lem:finite-jets}, applied to each component, there are unique coefficient germs $a^{(j)}_{c,G}\in\OO_r$ such that
\begin{equation}\label{eq:jet-expansion}
 [K_j]=\sum_{c=1}^3\sum_{\substack{G\in\mathcal G_{\leqslant 10}\\\nu(G)\geqslant j}} a^{(j)}_{c,G}(r)[Ge_c]
 \quad\text{in }(\W_r^\infty)^3/(\W_r^\infty\cap\mathfrak m^{11})^3.
\end{equation}
Collect the~terms of order~$j$ before passing to the~quotient, setting
\[
 P_j=\sum_{c=1}^3\sum_{\substack{G\in\mathcal G_{\leqslant 10}\\\nu(G)=j}}a^{(j)}_{c,G}(r)G e_c.
\]
Then $K_j-P_j\in(\W_r^\infty\cap\mathfrak m^{j+1})^3$. In place of $P_j$ we subtract the~corresponding tangent images, setting
\begin{equation}\label{eq:correction}
 K_{j+1}=K_j-\sum_{c=1}^3\sum_{\substack{G\in\mathcal G_{\leqslant 10}\\\nu(G)=j}}a^{(j)}_{c,G}(r)L_H(\xi_{c,G},\eta_{c,G}).
\end{equation}
Since $\OO_r\subseteq\OO_{r,X,Y}$, we have $K_j-K_{j+1}\in N_H$. Moreover,
\begin{equation}\label{eq:next-remainder}
 K_{j+1}=(K_j-P_j)-\sum_{c=1}^3\sum_{\substack{G\in\mathcal G_{\leqslant 10}\\\nu(G)=j}}a^{(j)}_{c,G}(r)\bigl(L_H(\xi_{c,G},\eta_{c,G})-G e_c\bigr).
\end{equation}
By~\eqref{sm:eq:triangular} and its extension to the~additional pairs, every term on the~right belongs to $(\W_r^\infty\cap\mathfrak m^{j+1})^3$. This completes the~induction.

Summing the~four differences gives $K-K_{11}\in N_H$, where $K_{11}\in(\W_r^\infty\cap\mathfrak m^{11})^3$. Thus
\begin{equation}\label{eq:finite-jet-span}
 (\W_r^\infty)^3=N_H+(\W_r^\infty\cap\mathfrak m^{11})^3.
\end{equation}
Lemma~\ref{sm:lem:order-eleven} now gives $(\W_r^\infty)^3=N_H+\mathfrak n(\W_r^\infty)^3$. By Proposition~\ref{sm:prop:smooth-generators}, $(\W_r^\infty)^3$ is finitely generated over the~local ring $\OO_{r,X,Y}$ with maximal ideal $\mathfrak n$. Nakayama's lemma~\cite[Lemma~(1.5)]{MatherIII}, applied to the~inclusion $N_H\subseteq(\W_r^\infty)^3$, gives equality. In particular, this argument also accounts for smooth terms flat in $u,v$. Finally,~\eqref{sm:eq:multiplication-pairs} shows that the~same coefficient combination of the~polynomial pairs supplies the~required jointly smooth fields vanishing at the~spatial origins.
\end{proof}

\subsection{Integration over the~homotopy interval}
\label{sm:sec:equivalence}

\begin{proof}[Proof of Theorem~\ref{sm:thm:normal-form}]
For each $s_0\in[0,1]$, put $r=s-s_0$ and apply Proposition~\ref{sm:prop:smooth-tangent} to $H=(s_0+r)h$ and $K=(0,0,h)$. These satisfy its hypotheses because scalar multiplication by $s_0+r$ preserves admissibility. Recalling $F_{sh}=(x,y,z_0+sh)$, we obtain local fields satisfying
\begin{align}
\label{sm:eq:family-equation}
 \partial_sF_{sh}=tF_{sh}(\xi_s)+\omega F_{sh}(\eta_s),\qquad
 \xi_s(0)=0,\quad\eta_s(0)=0.
\end{align}
Choose representatives on product neighbourhoods and a~finite time cover of $[0,1]$. A~smooth partition of unity $\chi_j(s)$ with supports compactly contained in those intervals gives
\begin{align*}
\xi_s=\sum_j\chi_j(s)\xi_s^{(j)},\qquad
 \eta_s=\sum_j\chi_j(s)\eta_s^{(j)},
\end{align*}
with each product extended by zero. After restricting to common spatial neighbourhoods, compactness and $F_{sh}(0)=0$ make all compositions well defined. Equation~\eqref{sm:eq:family-equation} remains valid because it is linear in the~fields and involves no time derivatives of them. Thus the~fields are jointly smooth near the~entire interval and still vanish at the~origins.

Following the~homotopy method (see~\cite[Lemma~(4.2) and \S(4.3)]{MatherIII}), integrate
\begin{align}
\label{sm:eq:flows}
\begin{aligned}
 \partial_s\Phi_s(w)&=-\xi_s\bigl(\Phi_s(w)\bigr),&\quad\Phi_0(w)&=w,\\
 \partial_s\Theta_s(z)&=\eta_s\bigl(\Theta_s(z)\bigr),&\quad\Theta_0(z)&=z.
\end{aligned}
\end{align}
On fixed small source and target balls, bounded spatial derivatives and vanishing at zero give $|\xi_s(w)|\leqslant L_\xi|w|$ and $|\eta_s(z)|\leqslant L_\eta|z|$, uniformly in $s$. Gronwall's estimates
\begin{align*}
|\Phi_s(w)|\leqslant \mathrm{e}^{L_\xi s}|w|,\qquad
 |\Theta_s(z)|\leqslant \mathrm{e}^{L_\eta s}|z|
\end{align*}
keep trajectories with sufficiently small initial data inside these balls. The~continuation theorem therefore gives both flows for all $s\in[0,1]$. Smooth dependence and backward integration make them smooth diffeomorphism germs fixing zero.

After shrinking the~initial source neighbourhood, all compositions below are defined throughout $[0,1]$. The~negative sign in the~source flow gives
\begin{align*}
\partial_s(F_{sh}\circ\Phi_s)
 =\bigl(\partial_sF_{sh}-tF_{sh}(\xi_s)\bigr)\circ\Phi_s
 =\eta_s\circ F_{sh}\circ\Phi_s.
\end{align*}
Thus $F_{sh}\bigl(\Phi_s(w)\bigr)$ and $\Theta_s\bigl(F_0(w)\bigr)$ solve the~same initial-value problem, so
\begin{align*}
F_{sh}\circ\Phi_s=\Theta_s\circ F_0\qquad(0\leqslant s\leqslant 1).
\end{align*}
Setting $\sigma=\Phi_1^{-1}$ and $\tau=\Theta_1^{-1}$ gives $\tau\circ(x,y,z_0+h)=F_0\circ\sigma$, as claimed.
\end{proof}

\endgroup

\section*{Statements and Declarations}

\noindent\textbf{Funding.} The~authors received no financial support for the~research, authorship, or publication of this article.

\noindent\textbf{Competing interests.} The~authors declare that they have no competing interests.

\noindent\textbf{Data availability.} No datasets were generated or analysed in this theoretical study.

\noindent\textbf{Figures.} The~authors used Wolfram Mathematica to generate the~figures.

\noindent\textbf{Declaration of generative AI and AI-assisted technologies in the manuscript preparation process.} During the~preparation of this work, the~authors used OpenAI's ChatGPT to check mathematical statements and proofs, verify symbolic computations, and edit the~text and its \LaTeX{} source. Most of all, the~authors used ChatGPT in Section~\ref{secAppendix}, where it identified relations among the~generators and constructed the~polynomial tangent pairs described in Tables~\ref{sm:tab:target}--\ref{sm:tab:first-fields}. ChatGPT also simplified the~argument in this section by making use of Lemma~\ref{sm:lem:order-eleven}. After using this tool, the~authors reviewed and edited the~content as needed and take full responsibility for the~content of the~published article.

\section*{Acknowledgements}
The~authors thank Kentaro Saji for many discussions of their results at scientific conferences over the~years. They also thank Juan Jos\'e Nu\~no-Ballesteros, Ra\'ul Oset Sinha and Guillermo Pe\~nafort Sanchis for discussions in Valencia concerning frontals and their singularities.

\end{document}